\documentclass[10pt]{article}

\usepackage[margin={1.2in}]{geometry}
\usepackage[titletoc]{appendix}

\usepackage{amsmath,blkarray,booktabs,bigstrut}

\usepackage{enumerate}

\usepackage{tikz,eso-pic}
\usepackage{tikz-3dplot}
\usepackage{tikz-cd}
\usetikzlibrary{matrix}

\usepackage{eucal}
\usepackage{mathrsfs}

\usepackage{hyperref} %% pdflatex

\usepackage{rotating}

\usepackage{longtable}

\usepackage[sc]{mathpazo}
\usepackage{courier}

\usepackage[utf8]{inputenc}
\usepackage[T1]{fontenc}

\usepackage[english]{babel}
\usepackage{blindtext}

\usepackage{microtype}

\usepackage{amssymb}
\usepackage{amsthm}
\usepackage{color}
\usepackage{xcolor}

\usepackage{shuffle}

\usepackage[all]{xy}
\usepackage{xcolor}
\usepackage{graphicx}
\usepackage{subcaption}
\usepackage[stable,multiple]{footmisc}

\RequirePackage[font=small,format=plain,labelfont=bf,textfont=it]{caption}
\makeatletter
\newsavebox{\@brx}
\newcommand{\llangle}[1][]{\savebox{\@brx}{\(\m@th{#1\langle}\)}%
  \mathopen{\copy\@brx\kern-0.5\wd\@brx\usebox{\@brx}}}
\newcommand{\rrangle}[1][]{\savebox{\@brx}{\(\m@th{#1\rangle}\)}%
  \mathclose{\copy\@brx\kern-0.5\wd\@brx\usebox{\@brx}}}
\makeatother

\def\e#1\e{\begin{equation}#1\end{equation}}
\def\ea#1\ea{\begin{align}#1\end{align}}

\theoremstyle{plain}% default
\newtheorem{thm}{Theorem}[section]
\newtheorem{lem}[thm]{Lemma}
\newtheorem{prop}[thm]{Proposition}
\newtheorem{cor}[thm]{Corollary}
\theoremstyle{definition}
\newtheorem{dfn}[thm]{Definition}
\newtheorem{ex}[thm]{Example}
\newtheorem{rem}[thm]{Remark}

\newtheorem{conjecture}[thm]{Conjecture}

\newcommand{\op}{\operatorname}

\newcommand{\Q}{\mathbb{Q}}
\newcommand{\Z}{\mathbb{Z}}

\newcommand{\im}{\op{im}}

\def\XXint#1#2#3{{\setbox0=\hbox{$#1{#2#3}{\int}$}
\vcenter{\hbox{$#2#3$}}\kern-.5\wd0}}

\numberwithin{equation}{section}

\makeatletter
\newcommand{\subjclass}[2][2010]{%
  \let\@oldtitle\@title%
  \gdef\@title{\@oldtitle\footnotetext{#1 \emph{Mathematics Subject Classification.} #2}}%
}
\newcommand{\keywords}[1]{%
  \let\@@oldtitle\@title%
  \gdef\@title{\@@oldtitle\footnotetext{\emph{Key words and phrases.} #1.}}%
}
\makeatother
\makeatletter
\let\orig@afterheading\@afterheading
\def\@afterheading{%
   \@afterindenttrue
  \orig@afterheading}
\makeatother

\newcommand{\bF}{\mathbb{F}}

\newcommand{\cu}{\mathcal{U}}

\newcommand{\fu}{\mathfrak{u}}

\newcommand{\ev}{\op{ev}}

\newcommand{\vl}{\mathscr{L}}

\begin{document}
	%%%%%%%%%%%%%%%%%%%%%%%%%%%%%%%%%%%%%%%%%%%%%%%%%%%%%%%%%%%%%%%%%%%%%%%%
	%%%%%%%%%%%%%%%%%%%%%%%    Text of paper    %%%%%%%%%%%%%%%%%%%%%%%%%%%%
	%%%%%%%%%%%%%%%%%%%%%%%%%%%%%%%%%%%%%%%%%%%%%%%%%%%%%%%%%%%%%%%%%%%%%%%%
	%The following title can be changed according to needs.%
\title{\textbf{Length three $A$-elliptic multiple zeta values}}
\author{Jin Cao, Yizhou Li, and Jie Zhou}
\date{}
\maketitle

\begin{abstract}
We apply properties of the joint kernel spaces of linearized shuffle, reflection and linearized Fay relations, established by Cao--Li--Zhou, to study length three $A$-elliptic multiple zeta values.
We obtain the dimension formula for the space of length three even weight $A$-elliptic multiple zeta values. Together with Matthes's odd weight formula, this determines the Hilbert series of length three $A$-elliptic multiple zeta values. As a byproduct, we prove Enriquez's generation conjecture at length three. Finally, we prove that the shuffle, reflection and Fay relations generate all rational linear relations among $A$-elliptic multiple zeta values of length at most three. 
\end{abstract}

\setcounter{tocdepth}{1} 
\tableofcontents

\section{Introduction}

Elliptic multiple zeta values (eMZVs) are iterated integrals of Eisenstein--Kronecker forms on elliptic curves. They are elliptic analogues of the classical multiple zeta values and occur naturally in the study of the elliptic Knizhnik--Zamolodchikov--Bernard (KZB) connection, elliptic associators, and the unipotent fundamental groups of once-punctured elliptic curves; see for example, \cite{BL11,CEE09,Enr14,Enr16,Mat20}. 

In this work, we focus on \(A\)-cycle eMZVs. Our aim is to understand their dimensions and relations, based on their connections to the solution spaces \cite{CLZ26} of the linearized shuffle and linearized Fay relations.

Let \(e_m(z)\), \(m\geq0\), be the coefficients of the Eisenstein--Kronecker series
\[
 S_c(z)=\frac{\theta(z+c)\theta'(0)}{\theta(z)\theta(c)}
       =\sum_{m\geq0}c^{m-1}e_m(z)\,,
\]
where $\theta$ is the odd theta function on the elliptic curve $\mathbb{C}/(\mathbb{Z}\oplus \mathbb{Z}\tau)$.
For a tuple \(\mathrm m=(m_1,\ldots,m_N)\) of nonnegative integers, the corresponding \(A\)-cycle eMZV $Z_{\mathrm{m}}$ is the regularized version of the following divergent iterated integral
\[
 \int_{0<z_1<\cdots<z_N<1}
       e_{m_1}(z_1)\cdots e_{m_N}(z_N)\,
       dz_1\cdots dz_N\,.
\]
Under the regularization via  tangential endpoints, the resulting quantity  \(Z_{\mathrm m}(\tau)\) gives a holomorphic function in \(\tau\in\mathbb H\). 
Its length is defined by \(\ell(\mathrm m):=N\), and weight by \(w(\mathrm m):=m_1+\cdots+m_N\). 

Consider the following spaces
\[
\mathrm{Co}_{N}=\mathrm{span}_{\mathbb{Q}}\{Z_{\mathrm{m}} \mid \ell(\mathrm{m})=N\}\,,\quad 
L_{N}=\sum_{\ell\leq N}\mathrm{Co}_{\ell}\,,
\]
and the corresponding weight $d$ counterparts $\mathrm{Co}_{N,d}, L_{N,d}$. Note that it is not known yet whether weight  gives a grading on the space of eMZVs.
The shuffle, reflection, Fay relations satisfied by the $A$-cycle eMZVs can be conveniently described in terms of 
the generating series 
\[
Y_{N}=\sum_{\mathrm{m}:\ell(\mathrm{m})=N}Z_{\mathrm{m}}\prod_{i=1}^{N}t_{i}^{m_{i}-1}\in \mathcal{O}(\mathbb{H})\otimes \mathbb{Q}[[t_{1},\cdots, t_{N}]]\prod_{i=1}^{N}t_{i}^{-1}\,.
\]
In particular, the Fay relation (see 
Proposition \ref{propcorrectedFayrelation}) is nicely phrased  in terms of the random-to-top shuffle operator in the group algebra of $\mathfrak{S}_{N+1}$, which has been found in  \cite{CLZ26} to describe the linearized Fay relation.
The linearization procedure requires one to carefully 
analyze the full Fay relation and construct subspaces $P_{N}$
such that linearized equations are satisfied 
by $Y_{N}$ after passing to the quotient along the map $\pi_{N}: \mathrm{Co}_{N}\rightarrow \mathrm{Co}_{N}/(\mathrm{Co}_{N}\cap P_{N})$, see Section \ref{seclinearizationsofeqns} for details.

The joint kernel space $\mathsf{K}_{N}$ of the linearized shuffle, reflection, and linearized Fay relation has been studied in \cite{CLZ26}.
In particular, at length three, one has \cite[Lemma 4.3]{CLZ26}
\[
 \operatorname{Hilb}(\mathsf K_3;q)
 =\frac{2q^2+q^4}{(1-q^2)(1-q^4)(1-q^6)}\,.
\]
Applying standard facts from linear algebra, 
this immediately provides an upper bound for the Hilbert series of $L_{3,\mathrm{even}}/L_{2,\mathrm{even}}$, see  Lemma \ref{lemimphi*vsKN} and Lemma \ref{lemexplicitquotientforlinearizationsN=23}.
On the other hand, using the connection between \(\mathsf{K}_3\), spaces constructed via Tsunogai's derivations (Section \ref{sec:span}) and solutions to Enriquez's differential equation for elliptic associators (Section \ref{secEnriquezdePicarditeration}), we show that this also provides the lower bound.
\begin{thm}[Theorem \ref{thmlengththreeexactdimresult}]\label{thm1intro}
For length three even weight eMZVs, the following statements hold.
\begin{enumerate}[(i).] 
    \item 
    One has 
    \[
     \sum_{\substack{d\geq0\\
     d~\mathrm{even}}}\dim_{\mathbb Q}(L_{3,d}/L_{2,d})q^d=
 \operatorname{Hilb}(\mathsf K_3;q)
 =\frac{2q^2+q^4}{(1-q^2)(1-q^4)(1-q^6)}\,.
\]
\item 
One has the degreewise isomorphism $L_{3,\mathrm{even}}/L_{2,\mathrm{even}}\cong \mathsf{K}_{3}^{*}$.  Consequently, the linearized shuffle and Fay relations give all rational relations among length three even weight eMZVs, modulo shorter lengths.
\end{enumerate}
\end{thm}

Combining the result \(\dim_{\mathbb Q}L_{3,d}/L_{2,d}=\lfloor(d+1)/6\rfloor\) 
for the odd-weight part obtained by Matthes in \cite[Theorem~4.7.1]{Mat16},  we obtain the following Hilbert series of the full length graded quotient.
\begin{cor}[Corollary \ref{corintro:hilbertrecalled}]
\label{corintro:hilbert} One has 
\[
 \sum_{d\geq0}\dim_{\mathbb Q}(L_{3,d}/L_{2,d})q^d
 =
 \frac{2q^2+q^4}{(1-q^2)(1-q^4)(1-q^6)}
 +\frac{q^5}{(1-q^2)(1-q^6)}\,.
\]
\end{cor}

Following the notation in Section~\ref{sec:generationconj}, let $\mathfrak u$ be the Lie algebra generated by Tsunogai's derivations $\varepsilon_k$ for $k\geq 0$, $\mathfrak b_3$ the Lie algebra generated by $\mathfrak u$ and the standard copy of $\mathfrak{sl}_2$, and $\mathfrak r_{\mathrm{ell}}^{\mathrm{gr}}$ the kernel of the natural projection $\mathfrak{grt}_{\mathrm{ell}}\to\mathfrak{grt}$.  Enriquez's generation conjecture \cite[Conjecture 10.1]{Enr14} predicts that the inclusion $ \mathfrak b_3\subseteq \mathfrak r_{\mathrm{ell}}^{\mathrm{gr}}$ of bigraded Lie algebras is in fact an isomorphism.
Based on the previous results at length three, we prove the following result.

\begin{thm}[Theorem \ref{thmEnriquezgeneration}]
\label{intro:enriquez}
For every \(d\geq0\), one has 
\[
 (\mathfrak b_3)_{3,d-1}
   =(\mathfrak r_{\mathrm{ell}}^{\mathrm{gr}})_{3,d-1}\,.
\]
That is, Enriquez's generation conjecture holds at length three.
\end{thm}

Finally, we describe all rational linear relations among eMZVs of length at most three. Let \(\mathsf P\) be the polynomial algebra on formal symbols \(\mathsf I(\mathbf i)\) and \(\mathsf A(k),k\geq 2\), with the evaluation map \(\mathrm{ev}\) sending these symbols to the corresponding eMZVs and regularization constants. Let \(\mathsf J\) be the ideal generated by the normalizations, shuffle and reflection relations, and Fay relations (defined precisely in Definition~\ref{dfnevmap}).

\begin{thm}[Theorem \ref{rel:ideal-completeness}]
\label{intro:thmallrelations}
In the notation of Definition~\ref{dfnevmap}, one has
\[
 \ker\mathrm{ev}\cap\mathsf L_3
   =\mathsf J\cap\mathsf L_3\,.
\]
Thus every rational linear relation among \(A\)-cycle eMZVs of length at most three follows from the normalization, shuffle, reflection, and Fay relations.
\end{thm}

\subsection*{Organization of the work}
The paper is organized as follows. 
Section~\ref{sec:reg} develops the tangential and gapped regularizations and derives the Fay relations and their linearizations. 
Section~\ref{sec:General} studies the polynomial solution spaces, Tsunogai derivations, and the length-three case of Enriquez's generation conjecture. 
Section~\ref{secdimensions} computes the length graded pieces of eMZVs in lengths two and three. 
Section~\ref{sec:relations} establishes the completeness of the relations in length at most three.  
Appendix \ref{app:finite} contains the characteristic two rank calculation used in the spanning argument needed to prove the lower bound part in Theorem \ref{thm1intro}.

\subsection*{Acknowledgments}

We thank Hidekazu Furusho and Taichi Katayama for communications, and for informing us of the independent work of Taichi Katayama.

This work was supported by the National Key Research and Development	Program of China (No. 2022YFA1007100). The work of J. Cao was also supported by the following grants: the University of Science and Technology Beijing Foundation (Grant No. 00007886) and the Fundamental Research Funds for the Central Universities, FRF-BRA-26-007 (Grant No. 06108368). The work of Y. Li was also supported by the Qilin Competition of Qiuzhen College.

 \subsection*{AI disclosure}

AI tools were used to
assist sorting out the proofs of the lower bound and Enriquez's generation conjecture at length three; 
reviewing technical
details for consistency and accuracy; and proofreading earlier versions of this paper. The authors take full responsibility for the content and correctness of this paper.

\subsection*{Notation and conventions}
\begin{itemize}
\item 
We use the convention that $\mathbb{N}=\mathbb{Z}_{\geq 0}$.

\item Throughout this work, we set 
$\kappa=2\pi i$.

\item 
For convenience, we introduce the shorthand notation 
\begin{equation}
\mathrm{m}=(m_{1},\cdots, m_{N})\in \mathbb{N}^{N}\,,\quad 
\ell(\mathrm{m}):=N\,,\quad w(\mathrm{m}):=\sum_{i=1}^{N}m_{i}\,.
\end{equation}
We call $\ell(\mathrm{m}),w(\mathrm{m})$ the length and weight, respectively.

\item 
For each fixed $N\geq1$, let $t_1,\ldots,t_N$ be commuting variables, and let $X_m$ ($m\geq0$) be noncommuting letters.
We introduce the notation $t^{\mathrm{m}}=t_{1}^{m_{1}}\cdots t_{N}^{m_{N}}$ and $X_{\mathrm{m}}=X_{m_{1}}\cdots X_{m_{N}}$.

For a series $f$ in  the variables $X_{m},m\geq 0$ and a tuple $\mathrm{m}=(m_{1},\cdots, m_{N})\in \mathbb{N}^{N}$, we use the notation $[X_{\mathrm{m}}]f$ to denote the $X_{m_{1}}X_{m_{2}}\cdots X_{m_{N}}$ coefficient of $f$.

\item 
Let $\mathbb{L}(X)$ be the free Lie algebra generated by the letters $X_{m},m\geq 0$.
Then the corresponding universal enveloping algebra $\mathcal{U}(\mathbb{L}(X))\cong \mathbb{Q}\langle X\rangle$ is the free associative algebra generated by $X_{m},m\geq 0$. Let $\mathcal U_N(\mathbb L(X))$ denote the $\mathbb Q$-span of words of length\footnote{This length should not be confused with the one in PBW filtration, in which every element of
$\mathbb L(X)$ lies in the first filtration.} $N$ in the letters $X_m$.  %Let $\mathcal{U}_{N}(\mathbb{L}(X))$ is space of length\footnote{This should not be confused with the PBW filtration, induced by the degree of Lie polynomials.} $N$ words in $X$.

For $N\geq 1$, we define the vector space isomorphism 
	\begin{equation}
		\Phi_{N}: \mathbb{Q}[t_{1},\cdots, t_{N}]\rightarrow \mathcal{U}_{N}(\mathbb{L}(X))\,,
		\quad 
		t_{1}^{m_{1}}\cdots t_{N}^{m_{N}}\mapsto X_{m_{1}}\cdots X_{m_{N}}\,.
	\end{equation}

    Take the ideal $\mathfrak{m}=(t_{1},\cdots, t_{N})$ of $\mathbb{Q}[t_{1},\cdots, t_{N}]$.
    The isomorphism $\Phi_{N}$ above extends from the $\mathfrak{m}$-adic completion of $\mathbb{Q}[t_{1},\cdots, t_{N}]$ to weight completion of $\mathcal{U}_{N}(\mathbb{L}(X))$, which we still denote by $\Phi_{N}$ by abuse of notation,
    	\begin{equation} \label{eqnPhiNtX}
		\Phi_{N}: \mathbb{Q}[[t_{1},\cdots, t_{N}]]\rightarrow \widehat{\mathcal{U}}_{N}(\mathbb{L}(X))\,.
	\end{equation}

\item  Suppose $\nabla=d-\Omega$ is the KZB connection.
Our convention is such that the equation for horizontal sections is $dv=v\Omega$ where $\Omega$ is the connection form. Under this convention, one has $\mathrm{hol}_{\gamma_{1}\gamma_{2}}=\mathrm{hol}_{\gamma_{1}}\mathrm{hol}_{\gamma_{2}}$ where the composition $\gamma_{1}\gamma_{2}$ travels along $\gamma_{1}$ first then $\gamma_{2}$.
	The simplex in the iterated integrals is ordered according to $z_{1}<z_{2}<\cdots<z_{N}$.
	The resulting holonomy is related to one used in the other convention in the literature (e.g., \cite{Enr16}) by the antipodal map $S$, which concretely acts by  $S(X_{m_{1}}\cdots X_{m_{N}})=(-1)^{N}X_{m_{N}}\cdots X_{m_{1}}$.	 
\end{itemize}

\section{Regularizations and linearizations}
\label{sec:reg}

Recall the Eisenstein-Kronecker theta function 
\begin{equation}
S_{c}(z)={\theta(z+c)\theta'(0)\over \theta(z)\theta(c)}=\sum_{m\geq 0}c^{m-1}e_{m}(z)\,,
\end{equation}
where $\theta$ is the odd theta function on the elliptic curve $\mathbb{C}/(\mathbb{Z}\oplus \mathbb{Z}\tau)$. In a neighborhood of \([0,1]\), the coefficients $e_{m}(z)dz,m\geq 0$ are regular, except for $e_{1}(z)dz$
which has first order singularities at $z\in \mathbb{Z}\oplus \mathbb{Z}\tau$ with residue $1$. 
Consider the universal KZB connection in \cite{CEE09} (with $\mathrm{ad}_{x}^{m}y=X_{m}$)
\begin{equation}
\nabla=d-\mathrm{ad}_{x}S_{\mathrm{ad}_{x}}(z)(y)dz=d-\sum_{m\geq 0}e_{m}(z)X_{m}dz\,.
\end{equation}
The holonomy along the path $[\varepsilon_{0},1-\varepsilon_{1}]\subseteq (0,1)$ then takes the form
\begin{equation}\label{eqnholonomywithcutoffendpoints}
\mathrm{hol}(\varepsilon_{0},1-\varepsilon_{1})=1+\sum_{N \geq 1}\sum_{m_{1},\cdots, m_{N} \geq 0}\left(\int_{\varepsilon_{0}<z_{1}<\cdots <z_{N}<1-\varepsilon_{1}} \prod_{i=1}^{N}e_{m_{i}}(z_{i})dz_{i}\right)X_{m_{1}}\cdots X_{m_{N}}\,.
\end{equation}
%%%%%%%%%%%%%% Here we use the right action convention, i.e. \(Y'=Y(\sum_m e_mX_m)\).
It takes values in  the completion $\prod_{N\geq0}\widehat{\mathcal U}_N(\mathbb L(X))$ 
of $\oplus_{N\geq0}\widehat{\mathcal U}_N(\mathbb L(X))$ by the word length.
Note that our convention is related to Enriquez's normalization \cite[Section 1.1]{Enr16} by the antipodal map.

While the formal eMZVs (that is, formal integrals over $[0,1]$ ignoring convergence issue)
satisfy the shuffle, reflection and Fay relations, the true regularized integrals satisfy only corrected versions of them. 
In this part, we make these relations precise.
See \cite{BMS16, Tsu95} for relevant studies.

\subsection{Tangential regularizations}

Using the standard theory of ODEs with regular singularities, 
one can show that there is a well-defined series $W$, such that coefficientwise one has 
\begin{equation}\label{eqnvalueofholonomy}
\mathrm{hol}(\varepsilon_{0},1-\varepsilon_{1})=e^{-X_{1}\log \varepsilon_{0}}W e^{+X_{1}\log \varepsilon_{1}}+\mathcal{O}((\varepsilon_{0}+\varepsilon_{1})(1+|\log \varepsilon_{0}|+|\log \varepsilon_{1}|)^{J})\,,\quad \varepsilon_{0},\varepsilon_{1}\rightarrow 0+\,,
\end{equation}
where the exponent $J$ depends on the word length.
Consequently,  after truncating $\mathrm{hol}(\varepsilon_{0},1-\varepsilon_{1})$ by word length, one obtains a polynomial in $\log\varepsilon_{0},\log \varepsilon_{1}$.

We work with the regularized eMZVs with tangential basepoints 
\begin{equation}\label{eqngeneraltangentialbasepoints}
\lambda^{-1}_{0}{\partial \over \partial z}|_{0}\,,\quad 
-\lambda^{-1}_{1}{\partial \over \partial z}|_{1}\,,\quad \lambda_{0},\lambda_{1}\neq 0\,.
	\end{equation}  
 and consider the corresponding tangential value $	\mathrm{hol}(\lambda_{0}^{-1}{\partial \over \partial z}|_{0},-\lambda_{1}^{-1}{\partial \over \partial z}|_{1})$ in place of \eqref{eqnvalueofholonomy}.

 The tangential value is obtained by taking the degree zero term in $\log ({\lambda_{0}\varepsilon_{0}   }),\log ({  \lambda_{1}\varepsilon_{1} })$ of the holonomy $\mathrm{hol}(\varepsilon_{0},1-\varepsilon_{1})$.

\begin{dfn}\label{dfntangentialvalueofholonomy}
The regularized holonomy with respect to the tangential endpoints \eqref{eqngeneraltangentialbasepoints} is defined as
\begin{equation}\label{eqntangentialvaluesofholonomy}
Z(\lambda_{0},\lambda_{1}):=\lim_{\varepsilon_{0},\varepsilon_{1}\rightarrow 0+}
e^{X_{1}\log ({\lambda_{0}\varepsilon_{0}   }) }\mathrm{hol}(\varepsilon_{0},1-\varepsilon_{1})e^{-X_{1}\log ({\lambda_{1}\varepsilon_{1} })}=e^{X_{1}\log \lambda_{0}}We^{-X_{1}\log \lambda_{1}}\,.
	\end{equation} 
Define the corresponding regularized $A$-cycle eMZVs to be 
\[
Z_{\mathrm{m}}(\lambda_{0},\lambda_{1}):=[X_{\mathrm{m}}]Z(\lambda_{0},\lambda_{1} )\in \mathcal{O}(\mathbb{H})\,,
\]  
with the convention that $Z_{\emptyset }(\lambda_{0},\lambda_{1})=1$.
Define also 
\[
Z_{N}(\lambda_{0},\lambda_{1})=\sum_{\mathrm{m}:\ell(\mathrm{m})=N}	Z_{\mathrm{m}}(\lambda_{0},\lambda_{1})X_{\mathrm{m}}\,.
\]
We call them the tangential values.
In the special case $\lambda_{0}=\lambda_{1}$, we sometimes call them the endpoint regularized values.
\end{dfn}

\begin{lem}\label{lemregularizationcommuteswithexpansion}
	One has 
%\begin{equation}\label{eqnXmcoefficientinZinregularization}
%Z_{\mathrm{m}}(\lambda_{0},\lambda_{1})=\sum_{p+q\leq N}(-1)^{q} {(\log \lambda_{0})^{p}\over p!} {\log (\lambda_{1})^{q}\over q!} Z_{(m_{p+1},\cdots, m_{N-q})}(1,1)\,.
%\end{equation}
\begin{equation}\label{eqnXmcoefficientinZinregularization}
Z_{\mathrm{m}}(\lambda_0,\lambda_1)=
\sum_{ \substack{p,q\geq 0\\
p+q\leq N}}
(-1)^q\frac{(\log\lambda_0)^p}{p!}
\frac{(\log\lambda_1)^q}{q!} \prod_{i=1}^{p}\delta_{m_{i},1}\prod_{i=N-q+1}^{N}\delta_{m_{i},1}
Z_{(m_{p+1},\ldots,m_{N-q})}(1,1)\,.
\end{equation}
\end{lem}
\begin{proof}
By \eqref{eqntangentialvaluesofholonomy}, one has 
\[
Z(\lambda_{0},\lambda_{1})=e^{X_{1}\log \lambda_{0}}Z(1,1)e^{-X_{1}\log \lambda_{1}}\,.
\]	
Extracting the $X_{\mathrm{m}}$ coefficient gives the desired result. 
\end{proof}

From Lemma \ref{lemregularizationcommuteswithexpansion}, we see that 
the tangential values of eMZVs defined using general tangential base points may not lie in the algebra generated by $Z_{\mathrm{m}}(1,1)$ due to the presence of $\log \lambda_{0},\log \lambda_{1}$.
For example, one has 
\[
	Z_{\mathrm{m}}(\lambda_{0},\lambda_{1})=	Z_{\mathrm{m}}(1,1)+\log {\lambda_{0}\over \lambda_{1}}\,,\quad \text{if}~\mathrm{m}=(1).
\]
with the convention $\log (-1)=\pi i$.

It is customary to take $\lambda_{0}=\lambda_{1}=2\pi i$, such that the tangential basepoints \eqref{eqntangentialbasepoints} correspond to 
${\partial\over \partial u}|_{u=1},-{\partial\over \partial u}|_{u=1}$ under the map $z\mapsto u=e^{2\pi i z}$. See \cite[Definition 2.1]{Mat17}.
We adopt this choice in this work.

\begin{dfn}
	\label{dfnregularizedeMZVs}
	Recall $\kappa=2\pi i$.
	Introduce the following notation for the tangential basepoints 
	\begin{equation}\label{eqntangentialbasepoints}
		0_{+}:=\kappa^{-1} {\partial \over \partial z}|_{0}\,,\quad 
		1_{-}:=-\kappa^{-1} {\partial \over \partial z}|_{1}\,.
	\end{equation}  
	We define the regularized eMZVs to be the tangential values
	\begin{equation}
	Z_{\mathrm{m}}=	Z_{\mathrm{m}}(\lambda_{0},\lambda_{1})|_{(\lambda_{0},\lambda_{1})=(\kappa, \kappa)}\,.
	\end{equation}
We also denote the corresponding generating series by $Z_{N}=\sum_{\mathrm{m}: \ell(\mathrm{m})=N}	Z_{\mathrm{m}}X_{\mathrm{m}}$ and $Z=\sum_{N\geq 0}Z_{N}$. 
Finally, we set (recall  \eqref{eqnPhiNtX})
\begin{equation}\label{eqndfnYN}
Y_{N}=
\sum_{\mathrm{m}:\ell(\mathrm{m})=N}Z_{\mathrm{m}}
\prod_{i=1}^{N}t_{i}^{m_{i}-1}=
\prod_{i=1}^{N}t_{i}^{-1}\cdot \Phi_{N}^{-1}(Z_{N})\in \mathcal{O}(\mathbb{H})\otimes \mathbb{Q}[[t_{1},\cdots, t_{N}]]\prod_{i=1}^{N}t_{i}^{-1}\,.
\end{equation}
\end{dfn}

\subsection{Regularized shuffle and reflection relations}

The formal eMZVs satisfy shuffle relations. Since taking the constant term in $\log \varepsilon$ is multiplicative, the regularized 
eMZVs satisfy the shuffle relations automatically. This is also the case for the reflection relation. 

For later use, we define subspaces of the space of $A$-cycle eMZVs from coefficients of the regularized holonomy $Z$.

\begin{dfn}\label{dfnCoNLNonE}
	Let the notation be as above.
	Let $E\subseteq \mathcal{O}(\mathbb{H})$ be the $\mathbb{Q}$-vector space spanned by $Z_{\mathrm{m}},\mathrm{m}\in \mathbb{N}^{N}$.
	Define the coefficient spaces of $Z_{N}$ 
	\begin{equation}\label{eqncoefficientspace}
		\mathrm{Co}_{N}:=\mathrm{span}_{\mathbb{Q}}\{Z_{\mathrm{m}}~|~\ell(\mathrm{m})=N\}\,,\quad \mathrm{Co}_{0}:=\mathbb{Q}\,.
	\end{equation}
We also  introduce the length filtration $L_{\bullet}$ on $E$
	\begin{equation}
L_{N}=\sum_{\ell\leq N} \mathrm{Co}_{\ell}\,.
	\end{equation}
\end{dfn}

\begin{rem}
    By the shuffle relation, the space $E$ is also the $\mathbb{Q}$-algebra generated by the $Z_{\mathrm{m}}$'s.
\end{rem}

\subsection{Regularized Fay relations} \label{sec:regfay}

We next consider the Fay relation.
Recall that the Fay relations on the level of integrands reads \cite[Equation (A.4)]{CLZ26}
\begin{eqnarray}\label{eqnFayrelationonforms}
	\prod_{i=1}^{N}S_{t_{i}}(z_{i})
	&=&
	S_{t_{1}}(z_{1}-z_{2})S_{t_{[2]}}(z_{2})\prod_{i\geq 3}^{N}S_{t_{i}}(z_{i})\nonumber\\
	&&+
	\sum_{k=2}^{N-1}
	S_{t_{2}}(z_{2}-z_{1})\cdots S_{t_{k}}(z_{k}-z_{1}) S_{t_{[k]}}(z_{1}-z_{k+1})
	S_{t_{[k+1]}}(z_{k+1})\prod_{i\geq k+2}^{N}S_{t_{i}}(z_{i})\nonumber\\
	&&+
	S_{t_{2}}(z_{2}-z_{1})\cdots S_{t_{N}}(z_{N}-z_{1}) S_{t_{[N]}}(z_{1})\,,
\end{eqnarray}
where 
\begin{equation}\label{eqnSczexpansionappendix}
 t_{[k]}=\sum_{i=1}^{k}t_{i}\,.
\end{equation}
One can then integrate the relation on the standard simplex $\Omega_{N,0}:=\{0<z_{1}<\cdots<z_{N}<1\}$, with different parametrizations
\begin{equation}
	\Omega_{N,k}:\,
	0<z_{2}-z_{1}<\cdots<z_{k}-z_{1}<z_{k+1}-z_{1}<z_{k+1}<\cdots<z_{N}<1\,,\quad 1\leq k\leq N-1\,,
\end{equation}
or 
\begin{equation}
	\Omega_{N,N}:\,
	0<z_{2}-z_{1}<\cdots<z_{k}-z_{1}<z_{k+1}-z_{1}<\cdots<z_{N}-z_{1}<1-z_{1}<1\,.
\end{equation}

Denote the generating series of formal integrals $Z_{\mathrm{m}}^{\mathrm{formal}}$ (that is, integration symbols ignoring the convergence issue)
\begin{equation}
Y_{N}^{\mathrm{formal}}=\prod_{i=1}^{N}t_{i}^{-1}\cdot \sum_{\mathrm{m}:\ell(\mathrm{m})=N}Z_{\mathrm{m}}^{\mathrm{formal}}
t^{\mathrm{m}}\,.
\end{equation}
Ignoring the convergence issue and using the parity $S_{-c}(-z)=-S_{c}(z)$, one obtains the Fay relation 
\begin{equation}\label{eqnFayrelationforZNformal}	\widetilde{\mathfrak{s}}_{N+1}Y_{N}^{\mathrm{formal}}:=\sum_{k=0}^{N}\widetilde{g}_{k}Y_{N}^{\mathrm{formal}}=0\,.
\end{equation}
Here $\widetilde{g}_{k}=(12\cdots k (k+1))\in \mathfrak{S}_{N+1}$ acts
the variables $t_{1},\cdots, t_{N}$ by 
\begin{eqnarray}
\tilde{g}_{0}&:=&1\,,\nonumber\\
\tilde{g}_{k}(t_{1},\cdots, t_{N-1}, t_{N})&=&(t_{2},\cdots, t_{k}, -t_{[k]}, t_{[k+1]}, t_{k+2},\cdots, t_{N})\,,\quad 1\leq k\leq N-1\,,\nonumber\\
\tilde{g}_{N}(t_{1},\cdots, t_{N-1}, t_{N})&=&(t_{2},\cdots, t_{N},-t_{[N]})\,.
	\end{eqnarray}
See \cite[Appendix A]{CLZ26} for details.

To achieve convergence, we need to work with a common domain which avoids the singularities of all integrands.
We pick a sufficiently small $\varepsilon>0$ and take such domains to be the gapped simplices
\begin{equation}\label{eqnintegraldomainOmegaNvarepsilon}
\Omega_{N,\varepsilon}=\{z_{i+1}-z_{i}>\varepsilon~|~i=0,1,\cdots, N\}\,,\quad  z_{0}:=0\,,\quad z_{N+1}:=1\,.
\end{equation}

\begin{dfn}
	Denote the iterated integral of $\prod_{i=1}^{N}e_{m_{i}}(z_{i})dz_{i}$ on $\Omega_{N,\varepsilon}$ 
 by $Z^{\mathrm{gap}}_{\mathrm{m},\varepsilon}$ 
 and its regularized value (in the sense of Definition \ref{dfnregularizedeMZVs}) by $Z^{\mathrm{gap}}_{\mathrm{m}}$. 
	 Correspondingly, denote the generating series by
	 $Z_{N,\varepsilon}^{\mathrm{gap}},Z_{\varepsilon}^{\mathrm{gap}} $
	 and regularized values by $Z^{\mathrm{gap}}_{N},Z^{\mathrm{gap}}$ respectively,
     and the normalized versions $Y^{\mathrm{gap}}_{N},Y^{\mathrm{gap}}$ similar to \eqref{eqndfnYN}.
	\end{dfn}

    Since the gapped simplices \eqref{eqnintegraldomainOmegaNvarepsilon} 
    take the same form under different parametrizations in $\Omega_{N,k},1\leq k\leq N$, 
integrating the Fay relation on the integrands and taking the regularized values, one obtains 
\begin{equation}\label{eqnFayrelationforZNgap}
\widetilde{\mathfrak{s}}_{N+1}Y_{N,\varepsilon}^{\mathrm{gap}} =0\,,\quad 
\widetilde{\mathfrak{s}}_{N+1}Y_{N}^{\mathrm{gap}} =0\,.
\end{equation}
We now relate $Z_{N}^{\mathrm{gap}}$ to $Z_{N}$, which will in particular  yield the corrected Fay relation for $Z_{N}$ based on \eqref{eqnFayrelationforZNgap} for $Z_{N}^{\mathrm{gap}}$.

\begin{prop}\label{propPhiYgapvsPhiY}
One has 
\begin{equation}\label{eqnPhiYgapvsPhiY}
Z^{\mathrm{gap}}=A(X_{1})Z A(-X_{1})\,,\quad A(u):={e^{-\gamma u}\over \Gamma(1+u)}=\sum_{k\geq 0}A_{k}u^{k}\,,
\end{equation}
where $\Gamma$ is the Gamma function and \(\gamma\) is the Euler–Mascheroni constant.
Equivalently, with $Z_{0}=1$, one has (cf. \eqref{eqnXmcoefficientinZinregularization})
\begin{equation}\label{eqnrelationbetweenZgapmandZm}
Z^{\mathrm{gap}}_{\mathrm{m}}=\sum_{p+q\leq N}(-1)^{q} A_{p} A_{q} \prod_{i=1}^{p}\delta_{m_{i},1}\prod_{i=N-q+1}^{N}\delta_{m_{i},1}
Z_{m_{p+1},\cdots, m_{N-q}}\,. 
\end{equation}
In terms of the generating series $Y_{N}$ in \eqref{eqndfnYN}, this is equivalent to (note that $X_{1}^{p}$ corresponds to $t_{1}^{0}t_{2}^{0}\cdots t_{p}^{0}$)
\begin{equation}\label{eqnrelationbetweenZgapandZ}
Y_{N}^{\mathrm{gap}}(t_{1},\cdots, t_{N})=\sum_{p+q\leq N}(-1)^{q} A_{p} A_{q}Y_{N-p-q}(t_{p+1},\cdots, t_{N-q})\,.
\end{equation}
\end{prop}

Recall the classical formula
 \begin{equation}
	\log\Gamma(1+u)
	=
	-\gamma u+\sum_{j\geq2}\frac{(-1)^j}{j}\zeta(j)u^j\,,
	\end{equation}
    one then has 
   \begin{equation}
    A(u)=\exp \left(-\sum_{j\geq2}\frac{(-1)^j}{j}\zeta(j)u^j\right)\,.
\end{equation}
The first few constants $A_{k}$ are 
\begin{equation}\label{reg:c-low}
	A_0=1,\quad A_{1}=0,\quad
	A_2=-\frac{\zeta(2)}2,\quad
	A_3=\frac{\zeta(3)}3,\quad
A_4=\frac{\zeta(2)^2}{8}-\frac{\zeta(4)}4
	=\frac{\zeta(4)}{16}.
\end{equation}
The last equality uses \(\zeta(2)^2=\frac52\zeta(4)\).

\begin{ex}
    The first few relations of \eqref{eqnrelationbetweenZgapandZ} are as follows.
    Using \eqref{reg:c-low}, we have 
    \begin{eqnarray}\label{eqnZNgapex}
Y_{1}^{\mathrm{gap}}(t_{1})&=&Y_{1}(t_{1})\,,    \\
Y_{2}^{\mathrm{gap}}(t_{1},t_{2})&=&Y_{2}(t_{1},t_{2})-\zeta(2)\,,\nonumber\\
Y_{3}^{\mathrm{gap}}(t_{1},t_{2},t_{3})&=&Y_{3}(t_{1},t_{2},t_{3})-{1\over 2}\zeta(2) (Y_{1}(t_{1})+Y_{1}(t_{3}))\,,\nonumber\\
Y_{4}^{\mathrm{gap}}(t_{1},t_{2},t_{3},t_{4})&=&Y_{4}(t_{1},t_{2},t_{3},t_{4})-{1\over 2}\zeta(2) (Y_{2}(t_{1},t_{2})+Y_{2}(t_{3},t_{4}))\nonumber\\
&&+{1\over 3}\zeta(3)(Y_{1}(t_{4})-Y_{1}(t_{1}))+{3\over 4}\zeta(4)\,.\nonumber
    \end{eqnarray}
   Note that although $Z_{N}$ satisfies the shuffle relation, the gapped regularization $Z_{N}^{\mathrm{gap}}$  does not in general.
   For example, one can check $Z_{1}=0, Z_{(1,1)}={1\over 2}Z_{1}^{2}=0$, see Section \ref{secconcreteeMZVs} for details. 
   However, from \eqref{eqnZNgapex} we have $Z^{\mathrm{gap}}_{1}=Z_{1}=0$ but
 $Z^{\mathrm{gap}}_{(1,1)}=Z_{(1,1)}-\zeta(2)\neq {1\over 2}(Z^{\mathrm{gap}}_{1})^{2}$.
\end{ex}

Recall that $Z=\sum_{N}Z_{N}$ is a regularized holonomy of the KZB vector bundle whose connection takes the form $d+{dz\over z}X_{1}+R(z;X)dz$ near $z=0$, where $R$ is regular in $z$. 
The factor $A(X_{1})$ therefore corresponds to 
gauge transformations between sections of the vector bundle regularized in different ways.
Interestingly, the function $A(u)$ also shows up in relating regularizations of MZVs compatible with stuffle and shuffle products \cite[Section 2]{Ihara06}.

\begin{prop}\label{propcorrectedFayrelation}
The generating series $Y_{N}$ satisfy the following corrected Fay relation (note that $A_{0}=1$)
\begin{equation}\label{eqncorrectedFayrelation}
\widetilde{\mathfrak{s}}_{N+1}Y_{N}=-\sum_{2\leq p+q\leq N} (-1)^{q}A_{p} A_{q}\widetilde{\mathfrak{s}}_{N+1}  \left( Y_{N-p-q}(t_{p+1},\cdots, t_{N-q})\right)\,.
\end{equation}
In particular, one has\footnote{The property $\widetilde{\mathfrak{s}}_{N+1}Y_{N}\in  \mathcal{O}(\mathbb{H})\otimes \mathbb{Q}[[t_{1},\cdots, t_{N}]]\prod_{i=1}t_{i}^{-1} $ follows from \cite[Lemma 3.3]{CLZ26}.} 
\begin{equation}
\widetilde{\mathfrak{s}}_{N+1}Y_{N}\in \sum_{2\leq p+q\leq N}(-1)^{q} A_{p}A_{q}\mathrm{Co}_{N-p-q}\otimes \mathbb{Q}[[t_{1},\cdots, t_{N}]]\prod_{i=1}t_{i}^{-1}  \,.
\end{equation}
\end{prop}
\begin{proof}
This follows from the relation $\widetilde{\mathfrak{s}}_{N+1}Y_{N}^{\mathrm{gap}} =0$ in \eqref{eqnFayrelationforZNgap} and the relation \eqref{eqnrelationbetweenZgapandZ}.
\end{proof}
\begin{ex}\label{excorrecttermsuptolength3}
For example, the correction terms in \eqref{eqncorrectedFayrelation} are 
    \begin{eqnarray}\label{eqnFaycorrectiontermN=3}
   N=1&:& 0\,,\\
    N=2&:& -6A_{2}\,,\nonumber\\
    N=3 &:& 
A_{3}\widetilde{\mathfrak{s}}_{4}Y_{0}-A_{3}\widetilde{\mathfrak{s}}_{4}Y_{0}-A_{2}\widetilde{\mathfrak{s}}_{4}Y_{1}(t_{1})
-A_{2}\widetilde{\mathfrak{s}}_{4}Y_{1}(t_{3})\,.\nonumber
\end{eqnarray}
\end{ex}

Before giving the proof of Proposition \ref{propPhiYgapvsPhiY}, we need some preparations.

\subsubsection{The universal local integrals}
\label{reg:local-integrals}
We first establish the local estimates.
For \(j\geq1\), define
\begin{equation}\label{eqnFjTlocalestimates}
F_j(T)=
\int_{\substack{1<x_1<\cdots x_j<T\\ x_{i+1}>x_{i}+1}}
\frac{dx_1\cdots dx_j}{x_1\cdots x_j}\,,
\end{equation}
with value \(0\) when the domain is empty.  
For $j=0$, put 
\(F_0(T)=1\) for \(T\geq0\)
and \(F_0(T)=0\) for \(T<0\).

\begin{lem}
	\label{reg:local-asymptotics}
	Let the notation be as above.
	\begin{enumerate}[(i).]
		\item 
Away from the finitely many boundary points, the function $F_{j}$ is differentiable and one has 
\begin{equation}
	T F_j'(T)=F_{j-1}(T-1)\,,\quad T>0\,.
	\end{equation}
	\item 
	There exist constants \(A_p\), with \(A_0=1\), such that
	\begin{equation}\label{reg:Aj-expansion}
		F_j(T)=
		\sum_{p=0}^j A_p\frac{(\log T)^{j-p}}{(j-p)!}
		+\mathcal{O}\!\left(T^{-1}(1+\log T)^j\right)\,,\quad 
	T\rightarrow+\infty\,.
	\end{equation}
	\end{enumerate}
\end{lem}

\begin{proof}
		\begin{enumerate}[(i).]
		\item 
		This follows by differentiating with respect to the upper limit \(x_j=T\).
\item  The case \(j=1\) gives \(F_1(T)=\log T\geq 0\) for $T\geq 1$. Since the gapped domain in \eqref{eqnFjTlocalestimates} is contained in the ordered simplex \(1<x_1<\cdots<x_j<T\), one has
	\[
	0\leq F_j(T)\leq\frac{(\log T)^j}{j!}\,,\quad T\geq 1\,.
	\]

	Assume the expansion hold for $F_{j-1}(T)$.  Replacing \(T-1\) by \(T\) in its
	polynomial in \(\log T\) changes $F_{j-1}(T)$ by a term 
	\(\mathcal{O}(T^{-1}(1+\log T)^{j-1})\).  Using (i), one then has 
	\[
	F_j'(T)=
	\frac1T\sum_{p=0}^{j-1}
	A_p\frac{(\log T)^{j-1-p}}{(j-1-p)!}
	+\mathcal{O}\!\left(T^{-2}(1+\log T)^{j-1}\right).
	\]
Integrating, one obtains the desired relation.
		\end{enumerate}
\end{proof}

\subsubsection{Identification of the constants }
\label{reg:gamma}
We now fix the constants $A_{p},p\geq 0$ in Lemma \ref{reg:local-asymptotics} (ii).

\begin{lem}
	\label{reg:gamma-factor}
	The generating series 	$A(u):=\sum_{j\geq0}A_ju^j $ of the constants in \eqref{reg:Aj-expansion} satisfies
	\begin{equation}\label{reg:c-generating-function}
	A(u)
		=
		\frac{e^{-\gamma u}}{\Gamma(1+u)}\,,
	\end{equation}
where $\gamma$ is the Euler--Mascheroni constant.
\end{lem}

\begin{proof}
	Introduce the formal series in $u$
	\begin{equation}\label{eqnFTlocalestimates}
	\mathcal{F}(T,u)=\sum_{j\geq0}F_j(T)u^j,\qquad
	\mathcal{L}(s,u)=\int_0^\infty e^{-sT}	\mathcal{F}(T,u)\,dT,\quad s>0\,.
	\end{equation}
	The bound in Lemma \ref{reg:local-asymptotics} (ii) ensures that the coefficientwise Laplace transform $	\mathcal{L}(s,u)$ is well-defined.
	
Recall the convention for $F_{j}(T)$, we see that \(	\mathcal{F}(T,u)=1\) on \(0\leq T\leq1\). 
By Lemma \ref{reg:local-asymptotics} (i), we have 
	\[
	T\frac{\partial \mathcal{F}}{\partial T}(T,u)=u\mathcal{F}(T-1,u).
	\]
	Integration by parts gives
	\[
	-\frac{\partial}{\partial s}\bigl(\mathcal{L}(s,u)\bigr)
	=u e^{-s}\mathcal{L}(s,u)\,.
	\]
	This translates into a first order equation for $s\mathcal{L}$
	\[
\partial_{s}(	s\mathcal{L})=-u{e^{-s}\over s}\cdot 	s\mathcal{L}\,.
	\]
	Note that $F_{0}(T)=1$. By the bound in Lemma \ref{reg:local-asymptotics} (ii), 
		we have \(s\mathcal{L}(s,u)\to1\) as \(s\to\infty\). Solving the first order equation for $	s\mathcal{L}(s,u)$ one obtains
	\begin{equation}\label{reg:laplace-exact}
		s\mathcal{L}(s,u)=\exp\left(u\int_s^\infty\frac{e^{-v}}v\,dv\right).
	\end{equation}
	The elementary expansion of the exponential integral
gives 
	\[
	\int_s^\infty\frac{e^{-v}}v\,dv=-\gamma-\log s+\mathcal{O}(s)\,,\quad s\rightarrow 0\,.
	\]
This gives 
\begin{equation}\label{eqnsLestimate}
s^u s\mathcal{L}(s,u)\to e^{-\gamma u}\,,\quad s\rightarrow 0\,.
\end{equation}
	
	On the other hand, the logarithmic expansion
	\eqref{reg:Aj-expansion} is precisely the asymptotic
	\begin{equation}\label{FTuasmptotic}
\mathcal{F}(T,u)=A(u)T^u
	+\mathcal{O}\left(T^{-1}(1+\log T)^{J}\right)\,,
	\end{equation}
	where $J$ depends on the degree in $u$.
	For each coefficient of $u$, the contribution of the error to \(s\mathcal{L}\) is
	\[
	\mathcal{O}\!\left(
	s\int_1^\infty e^{-sT}\frac{(1+\log T)^j}{T}\,dT
	\right)
	=
	\mathcal{O}\left(s(1+|\log s|)^{j+1}\right).
	\]
	Extending the main term from a fixed large \(T\) down to \(T=0\) changes
	\(s\mathcal{L}\) by \(\mathcal{O}(s)\), since each power of \(\log T\) is integrable near
	zero.  For the term $A(u)T^u$, its Laplace transform gives 
	\begin{equation}\label{eqnsLestimatefromFTu}
	s\int_0^\infty e^{-sT}T^u\,dT
	=
	\Gamma(1+u)s^{-u},
	\end{equation}
	as an analytic identity near \(u=0\), and hence as a formal identity.
	Multiplication by \(s^u\) only adds finitely many powers of \(\log s\)
	at each coefficient, so all the error terms still tend to zero as $s\rightarrow 0$.
	
	Comparing \eqref{eqnsLestimate} with \eqref{eqnsLestimatefromFTu} therefore gives the desired relation
	$A(u)\Gamma(1+u)=e^{-\gamma u}$.
\end{proof}

\subsubsection{From local asymptotics to the global comparison}
\label{reg:global-comparison}

We now give the proof of Proposition \ref{propPhiYgapvsPhiY}, based on the local analysis in 	Lemma \ref{reg:local-asymptotics}.
In what follows, all assertions hold coefficientwise, that is, after fixing the word length.

\begin{proof}[Proof of Proposition \ref{propPhiYgapvsPhiY}]
We prove the result through a few steps.
\paragraph{Estimate of integrands}
	Fix a word length \(N\).
	There is a constant \(M>0\), such that coefficientwise every function $S_{t}(z)$ on
	\((0,1)\) is bounded in absolute value by
	\[
f=
M\left(1+\frac1z+\frac1{1-z}\right).
	\]
	The integral of this majorant on \([\varepsilon,1-\varepsilon]\) is
	\(\mathcal{O}(1+|\log\varepsilon|)\).  The integral of $\prod_{i}S_{t_{i}}(z_{i})$ 
	is therefore bounded by 
$\mathcal{O}((1+|\log\varepsilon|)
^{N})$.
	\paragraph{Split off two endpoint intervals}
	Set \(\eta=\sqrt{\varepsilon}\), and split the path $[\varepsilon,1-\varepsilon]$ into 
	\begin{equation}
	[\varepsilon,\eta],\qquad
	[\eta,1-\eta],\qquad
	[1-\eta,1-\varepsilon]\,.
	\end{equation}
	For a usual endpoint cutoff integral, splitting according to the numbers of points $p, N-p-q,q$
	in these three intervals gives the concatenation product of iterated integrals.
	
	For an integral over the gapped domain $\Omega_{N,\varepsilon}$, let us temporarily drop the gap restrictions crossing either
	splitting point, and the gap restrictions wholly inside the middle interval (but keep the rest of the gap restrictions).
	The resulting sum over the three numbers of points $p, N-p-q,q$ factors into a product
	of the initial gapped integral, the usual middle holonomy, and the
	terminal gapped integral.
	
	We estimate the error from each dropped gap condition.	
	Suppose two consecutive points $z<w$ lie in the middle interval such that $|z-w|<\varepsilon$.
	Integrate one of them over its interval of length
	at most \(\varepsilon\), say integrate $z$ on $w-\varepsilon<z<w$, and bound the integrand by \(C_{1}/\eta\) for some universal constant $C_{1}>0$.
	Then integrate every remaining integrand using the majorant $f$.
	The contribution is
	\[
	\mathcal{O}\!\left(
	\frac{C_{1}\varepsilon}{\eta}
	(1+|\log\varepsilon|)^{N-1}
	\right).
	\]
	Suppose two consecutive points $z<w$ cross a splitting point. Pick a point whose distance to
	\(\eta\) or \(1-\eta\) is less than $\varepsilon$. The integrand is again bounded by \(	\mathcal{O}(C_{1}/\eta)\), the same bound as above for the contribution applies.
	There are finitely many such adjacent pairs, so the union of
	these excluded strips has the same type of bound.

	\paragraph{Dominate terms at endpoint intervals}
	Consider the initial gapped integral.
	On the initial interval $[\varepsilon,\eta]$, the integrand $ \mathrm{ad}_{x}S_{ \mathrm{ad}_{x}} (y) dz $ takes the form  
	\[
\mathrm{ad}_{x}S_{ \mathrm{ad}_{x}} (y) dz =\frac{X_{1}\,dz}{z}+R(z;X)\,dz\,,
	\]
	with \(R\) is bounded, say by some universal constant $C_{2}>0$. Any integral involving $Rdz$ term in the initial  interval is then bounded by 
	\[
\mathcal{O}\left(
	C_{2}\eta\cdot (1+|\log\varepsilon|)^{N-1}
	\right)\,.
	\]
The same estimate holds
	at the terminal interval.  All such terms tend to zero as $\varepsilon\rightarrow 0+$.
	Therefore, we only need to focus on the pure residue terms  when considering the initial and terminal gapped integrals.
	Assume that they are $p$ such residue terms at the initial interval, and $q$ at the terminal interval.
	
			\paragraph{Applying local asymptotics}			
	By \eqref{eqnFjTlocalestimates}, \eqref{eqnFTlocalestimates} and a change of coordinate,
	the generating series of gapped integrals of residue terms in the interval $[\varepsilon,\eta]$ is 
		\begin{equation}
\mathcal{F}({\eta\over \varepsilon},X_{1})=\sum_{j\geq0}F_j({\eta\over \varepsilon})X_{1}^j\,.
		\end{equation}
	Similarly, a change of variable shows that the generating series of gapped integrals of residue terms in the interval $[1-\eta,1-\varepsilon]$ is
		\begin{equation}
	\mathcal{F}({\eta\over \varepsilon},-X_{1})=\sum_{j\geq0}F_j({\eta\over \varepsilon})(-X_{1})^j\,.
		\end{equation}
	Since the generating series of middle holonomy is $\mathrm{hol}(\eta,1-\eta)$ (recall \eqref{eqnholonomywithcutoffendpoints}), we obtain 
	\begin{equation}
	\mathrm{hol}^{\mathrm{gap}}(\varepsilon,1-\varepsilon)=\mathcal{F}({\eta\over \varepsilon}, X_{1})		\mathrm{hol}(\eta,1-\eta)	\mathcal{F}({\eta\over \varepsilon},-X_{1})
		+\mathcal{O}\left(
		{C \eta}\cdot (1+|\log\varepsilon|)^{J-1}\right)	\,,
	\end{equation}
for some constant $C>0$ and $J$ depending on the length.
Applying \eqref{FTuasmptotic} with $T=\eta/\varepsilon=1/\sqrt{\varepsilon}$, this gives 
		\begin{eqnarray}\label{eqnPhiYgapvarepsilonvsPhiYvarepsilon}
		&&	\mathrm{hol}^{\mathrm{gap}}(\varepsilon,1-\varepsilon)\nonumber \\
		&=&A(X_{1})e^{X_{1}\log T}		\mathrm{hol}(\eta,1-\eta)	A(-X_{1})e^{-X_{1}\log T}
		+\mathcal{O}\left(
		{C \eta}\cdot (1+|\log\varepsilon|)^{J-1}\right)	\,,
	\end{eqnarray}
	On the other hand, the same residue estimates show that the usual endpoint regularization satisfies 
		\begin{equation}\label{eqnPhiYetavsPhiYvarepsilon}
		\mathrm{hol}(\varepsilon,1-\varepsilon)=e^{X_{1}\log T}	\mathrm{hol}(\eta,1-\eta)e^{-X_{1}\log T}
		+\mathcal{O}\left(
		{C \eta}\cdot (1+|\log\varepsilon|)^{J-1}\right)	\,.
	\end{equation}
Combining \eqref{eqnPhiYgapvarepsilonvsPhiYvarepsilon} and \eqref{eqnPhiYetavsPhiYvarepsilon}, we obtain 
	\begin{equation}\label{eqnPhiYgapvsPhiYvarepsilonsimplified}
	\mathrm{hol}^{\mathrm{gap}}(\varepsilon,1-\varepsilon)=A(X_{1})		\mathrm{hol}(\varepsilon,1-\varepsilon)A(-X_{1})	
	+\mathcal{O}\left(
	{C \eta}\cdot (1+|\log\varepsilon|)^{J-1}\right)	\,.
\end{equation}

	\paragraph{Taking the constant term}	
    Note that the error $O(\sqrt{\varepsilon}(1+|\log\varepsilon|)^{J-1})$ has zero constant term in $\log \varepsilon$.
		By \eqref{eqnvalueofholonomy}, the quantity $\mathrm{hol}(\varepsilon,1-\varepsilon)$
		and thus $	\mathrm{hol}^{\mathrm{gap}}(\varepsilon,1-\varepsilon)$
		have polynomial parts in $\log T$. Taking the constant terms, one obtains the desired relation \eqref{eqnPhiYgapvsPhiY}.
		The relations \eqref{eqnrelationbetweenZgapandZ} then follow immediately by expansions.
\end{proof}

\subsection{Linearizations of shuffle and Fay relations}
\label{seclinearizationsofeqns}

In this part, when working with eMZVs with fixed lengths, we suppress the notation for the vector space identification in  \eqref{eqnPhiNtX}
\begin{equation} 
	\Phi_{N}: \mathbb{Q}[[t_{1},\cdots, t_{N}]]\rightarrow \widehat{\mathcal{U}}_{N}(\mathbb{L}(X))\,,
	\quad 
	t_{1}^{m_{1}}\cdots t_{N}^{m_{N}}\mapsto X_{m_{1}}\cdots X_{m_{N}}\,,
\end{equation}
Throughout this section, all vector spaces are defined over $\mathbb Q$ unless otherwise specified.

\begin{dfn}\label{dfnquotientforlinearizations}
For $N\geq 1$, set (recall Definition \ref{dfnCoNLNonE})
\begin{equation}\label{eqnpNoneMZVs}
P_{N}=\sum_{\substack{p,q\geq0\\2\leq p+q\leq N}} A_{p}A_{q}\mathrm{Co}_{N-p-q}+ 
\sum_{k=1}^{N-1}\mathrm{Co}_{k}\mathrm{Co}_{N-k}\,,\quad \pi_{N}:\mathrm{Co}_{N}\rightarrow \mathrm{Co}_{N}/(\mathrm{Co}_{N}\cap P_{N})\,.
\end{equation}
\end{dfn}

\begin{prop}
    \label{prolinearizationofshuffleandFay}
    Let the notation be as above.
    For any $N\geq 1$, the quantity $\pi_{N}(Y_{N})$ satisfies the
    linearized shuffle and linearized Fay relations, that is,
    \[\sum_{\sigma\in\operatorname{sh}(r,N-r)}
   \sigma \pi_{N}(Y_{N}) =0\,, 1\leq r\leq N-1\,,\qquad 
    \widetilde{\mathfrak{s}}_{N+1}\pi_{N}(Y_{N})=0\,,
    \]
    where $\sigma\in \mathfrak{S}_{N}$ acts on $\mathcal{O}(\mathbb{H})\otimes \mathbb{Q}[[t_{1},\cdots, t_{N}]]\prod_{i=1}^{N}t_{i}^{-1}$ by $(t_{1},\cdots, t_{N})\mapsto (t_{\sigma(1)},\cdots, t_{\sigma(N)})$.
\end{prop}

\begin{proof}
As mentioned earlier, $Y_N$ satisfies the shuffle relation
and the corrected Fay relation in
Proposition~\ref{propcorrectedFayrelation}. Each homogeneous
component of $\widetilde{\mathfrak{s}}_{N+1}Y_N$ belongs to
\[
 \left(\sum_{\substack{p,q\geq0\\2\leq p+q\leq N}}
 A_pA_q\mathrm{Co}_{N-p-q}\right)
 \otimes_{\mathbb Q}\mathbb Q(t_1,\ldots,t_N)\,.
\]
The terms with $p+q=1$ vanish since $A_1=0$.
The action of $\mathbb Q[\mathfrak S_{N+1}]$ on the variables $t_1,\ldots,t_N$
commutes with the quotient map
$\mathcal O(\mathbb H)\to\mathcal O(\mathbb H)/P_N$.
Since the kernel of its restriction to $\mathrm{Co}_N$
is $\mathrm{Co}_N\cap P_N$, passing to the quotient
linearizes both the shuffle and Fay relations, as desired.
\end{proof}

Recall from Definition \ref{dfnCoNLNonE} that the space $E$ is equipped with the increasing length filtration $L_{\bullet}$
\begin{equation}\label{eqnFNoneMZVs}
L_{N}=\sum_{0\leq k\leq N}  \mathbb{Q}  \mathrm{Co}_{k}\,.
\end{equation}
Note that by \eqref{reg:c-generating-function},
the coefficients \(A_j\) lie in
\[
\mathbb{A}:=\mathbb Q[\zeta(2),\zeta(3),\cdots]\,.
\]
Since $\mathbb{A}\nsubseteq \mathbb{Q}$, the correction term
 $\widetilde{\mathfrak{s}}_{n+1}Y_{N}$ does not even lie in $L_{N-1}$, and thus quotient by $L_{N-1}$ does not linearized the Fay relation.

\begin{rem}\label{remformalweightofzetaandlogvarepsilon}
By \eqref{eqnPhiYgapvsPhiY} in Proposition \ref{propPhiYgapvsPhiY},
we can assign the formal weight $j$ to $A_{j}$. 
All the subspaces in the quotient \eqref{eqnpNoneMZVs} are then homogeneous.
Similarly, the relation \eqref{eqntangentialvaluesofholonomy} suggests that when working with symbolic eMZVs, one can assign weight $1$ to $\log \varepsilon_{0},\log \varepsilon_{1}$.
\end{rem}

\section{Polynomial solutions from actions of Tsunogai derivations} \label{sec:General}

The Fay--shuffle spaces are defined as the solution spaces of the linearized shuffle, reflection and linearized Fay relations. As explained in Proposition~\ref{prolinearizationofshuffleandFay}, the generating series of eMZVs, with their coefficients taken modulo certain products and correction terms involving shorter lengths, satisfy these relations.

%The eMZVs arise naturally as coefficients of the regularized holonomy of the KZB connection, which takes values in the completed universal enveloping algebra of $\mathbb L(X)$.

\subsection{The action of Tsunogai derivations}\label{sec:derivations}
In~\cite{Tsu95}, Tsunogai introduced a series of derivations on the free Lie algebra on two generators in his study of the Galois action on the fundamental group of an elliptic curve with one puncture. These derivations also occur in Enriquez's differential equation for $A$-elliptic multiple zeta values~\cite[p. 424]{Enr16}, which expresses the derivative of length $r$ iterated integrals of Eisenstein series in terms of those of length $r-1$. 

For later use, we describe the action of these derivations on polynomial spaces. We show that they preserve the joint kernel space of the linearized shuffle, reflection and linearized Fay relations.

\begin{dfn}
	\label{dfnLxy}
	Let $\mathbb L(x,y)$ be the free Lie algebra over $\Q$ on $x,y$. We equip each word in $\mathbb L(x,y)$ with the bidegree $(\deg_{y},\deg_{x})$ in $(y,x)$, where \(\deg_x\) (resp. \( \deg_y\)) denotes the numbers of the occurrence of $x$ (resp. $y$) in a word.
    Let $\mathbb L_{a,b}$ denote the subspace of $\mathbb L(x,y)$ spanned by Lie monomials with bidegree $(a,b)$.
\end{dfn}

%The Lie algebra $\mathbb L(x,y)$ is also equipped with the bracket length filtration. It induces another degree, given by the total degree $\deg_{x}+\deg_{y}$.

\begin{dfn}\label{dfnderivations}
	Put $X_m=\operatorname{ad}_x^m(y)$ for $m\ge0$.	
	For even $k\ge2$, the Tsunogai derivation $\varepsilon_k\in \mathrm{Der}\,\mathbb L(x,y)$ is defined by
	\begin{equation}\label{app:epsilon}
		\varepsilon_k(x) = X_k,\qquad
		\varepsilon_k(y)=\sum_{j=0}^{k/2-1}(-1)^j[X_j,X_{k-1-j}] \,.
	\end{equation}
	For $k=0$, set $\varepsilon_0(x)=y$ and $\varepsilon_0(y)=0$.
	We employ the convention that $\varepsilon_{k}=0$ if $k$ is a positive odd integer. By abuse of notation, we use the same symbols $\varepsilon_k$ to denote their extensions to derivations on $\cu(     \mathbb L(x,y) )$.
\end{dfn}

Every $\varepsilon_k$ annihilates $[x,y]$. Indeed, for even $k\ge2$,
applying $\operatorname{ad}_x$ to the sum in \eqref{app:epsilon}
gives  $\operatorname{ad}_x \varepsilon_k(y)= [X_0,X_k]$  by telescoping. Hence
\[
\varepsilon_k([x,y])=[  \varepsilon_k x,y ]+[x,   \varepsilon_k y]=[X_k,X_0]+[X_0,X_k]=0\,.
\]
For $k=0$, this follows from $\varepsilon_0(x)=y$ and
$\varepsilon_0(y)=0$. We also have
$\varepsilon_2=-\operatorname{ad}_{X_1}$.
The Tsunogai derivations are in fact uniquely determined by their values on $x, [x,y]$ and the condition that $\varepsilon_{k}(y)$ involves no linear terms in $1,x$.
By construction, the derivation $\varepsilon_k$ shifts the bidegree on $\mathbb{L}(x,y)$  by $(1,k-1)$.
\begin{dfn}\label{dfnderivationbigrading}
For $c,d\in\mathbb Z$, a derivation $D\in \mathrm{Der}\,\mathbb{L}(x,y)$ has bidegree
$(\deg_{y},\deg_{x})=(c,d)$ if
\begin{equation}
  D(\mathbb L_{a,b})\subseteq\mathbb L_{a+c,b+d}
  \qquad\text{for all }a,b\ge0\,.
\end{equation}
We denote the space of such derivations by
$\operatorname{Der}_{c,d}(\mathbb L(x,y))$. These spaces give a bigraded structure
$\operatorname{Der}(\mathbb L(x,y))=\oplus_{c,d}\operatorname{Der}_{c,d}(\mathbb L(x,y))$.
\end{dfn}

\begin{dfn}
	\label{dfngeometricrelation}
	Denote by $\mathfrak{u}\subseteq \mathrm{Der}\,\mathbb{L}(x,y)$ the bigraded Lie subalgebra generated by 
	the Tsunogai derivations $\varepsilon_{k}\in \operatorname{Der}_{1,k-1}(\mathbb L(x,y)),k\geq 0$. Equip $\cu(\fu)$ with the bigraded structure induced by that on $\fu$.
    Set $\mathcal{U}_{N}(\mathfrak{u})=\oplus_{d}\mathcal{U}_{N,d}(\mathfrak{u}),\mathfrak{u}_{N}=\oplus_{d}\mathfrak{u}_{N,d} $.
\end{dfn}

Under the bigraded structure, one has $\mathfrak{u}_{N,d}=\mathcal{U}_{N,d}(\mathfrak{u})\cap \mathfrak{u}$.
Note that the Lie algebra $\mathfrak{u}$ is not freely generated by the Tsunogai derivations.
For example, they satisfy certain quadratic relations known as the Pollack relations \cite{Pol09}.

\begin{dfn}
	\label{dfnLX}
	Let $\mathbb{L}(X)$ be the free Lie algebra generated  $X_m, m\geq 0$, that is,
	\begin{equation}\label{eqnLXasLieV}
		\mathbb{L}(X)=\mathrm{Lie}(V)\,,\quad V=\oplus_{m\geq 0}\mathbb{Q}X_{m}\,.
	\end{equation}
	Denote its bracket length grading by $\mathbb{L}_{\bullet}(X)$.
\end{dfn}
By Lazard elimination, $\mathbb L(x,y)$ is the Lie algebra generated by $\mathbb{L}(X)$ and $x$, satisfying
\begin{equation}\label{eqnLazardLiestructure}
	[x,  X_{m}]=\mathrm{ad}_{x}X_{m}=X_{m+1}\,,\quad
	[x,  [X_{m},X_{n}]]=[X_{m+1},X_{n}]+[X_{m},X_{n+1}]\,,\quad 
	m,n\geq 0\,.
\end{equation}
The derivations $\varepsilon_{k}$ restrict to derivations on $\mathbb{L}(X)$.
Concretely, on the generators $X_{m}$ of $\mathbb{L}(X)$, for an even $k \geq 0$, one has 
\begin{equation}\label{eqnvarepsilonXm+1}
	\varepsilon_{k}X_{m+1}=\varepsilon_{k}(\mathrm{ad}_{x}^{m+1}(y))=[X_{k},X_{m}]+[x, \varepsilon_{k}X_{m}]\,,\quad 
	m\geq 0\,.
\end{equation}
By \eqref{app:epsilon}, \eqref{eqnLazardLiestructure} and induction, one sees that 
\begin{equation}\label{eqnvarepsilonkactiononXm}
	\varepsilon_{k}X_{m}\in [V,V]\,,\quad~\text{for}~ k,m\geq 0\,.
\end{equation}
In particular, one has 
\begin{equation}\label{eqnvarepsilonkactiononLN}
	\varepsilon_{k}\mathbb{L}_{N}(X)\subseteq \mathbb{L}_{N+1}(X)\,.
\end{equation}

	Recall that for $N\geq 1$, we have the linear map in \eqref{eqnPhiNtX} 
	\begin{equation}\label{eqnPhiN}
		\Phi_{N}: \mathbb{Q}[[t_{1},\cdots, t_{N}]]\rightarrow \widehat{\mathcal{U}}_{N}(\mathbb{L}(X))\,,
		\quad 
		t_{1}^{m_{1}}\cdots t_{N}^{m_{N}}\mapsto X_{m_{1}}\cdots X_{m_{N}}\,,
	\end{equation}
	where $\mathcal{U}(\mathbb{L}(X))\cong \mathbb{Q}\langle X\rangle$ is the universal enveloping algebra of $\mathbb{L}(X)$,  
	$\mathcal{U}_{N}(\mathbb{L}(X))$ is its length $N$ part, and $\widehat{\mathcal{U}}_{N}(\mathbb{L}(X))$ is its completion with respect to weight. %the total degree completion. 
This map restricts to a vector space isomorphism
$\mathbb{Q}[t_{1},\ldots,t_{N}]
\xrightarrow{\sim}\mathcal{U}_{N}(\mathbb{L}(X))$,
which we also denote by $\Phi_N$.

By construction, one has $\mathcal U_N(\mathbb L(X))\cap \mathbb L(X)=\mathbb L_N(X).$ Using \eqref{eqnLazardLiestructure} together with the Leibniz rule, we obtain the following relation:
\begin{equation}\label{eqnactionofadxonpolynomials}
\Phi_{N}^{-1}[x, \Phi_{N}f]=(t_{1}+\cdots+t_{N})f\,,\quad f\in \mathbb{Q}[t_{1},\cdots, t_{N}]\,.
\end{equation}
This relation will be used repeatedly in this work.

\begin{dfn}\label{dfndeltakNmap}
	Define the linear map 
	\begin{equation}\label{eqntransportedvarepsilonk}
		\delta_{k, N}:=\Phi_{N+1}^{-1}\varepsilon_{k}\Phi_N:\mathbb{Q}[t_{1},\cdots, t_{N}]\rightarrow \mathbb{Q}[t_{1},\cdots, t_{N},t_{N+1}]\,.
	\end{equation}
\end{dfn}

\begin{lem}\label{app:actionlem}
	For
	$f\in\Q[t_1,\ldots,t_N]$, put $g=(t_1\cdots t_N)^{-1}f$.
	Let $k$ be a nonnegative even integer.
	Then the following identity holds in
	$\Q(t_1,\ldots,t_{N+1})$
	\begin{eqnarray}\label{app:action}
		&&{(\delta_{k,N} f)(t_1, \cdots, t_N,t_{N+1}) \over t_1\cdots t_{N}t_{N+1}}\nonumber\\
		&=&\sum_{i=1}^N (\mu_k(t_i)-\mu_k(t_{i+1}))
		g(t_1,\ldots,t_{i-1},t_i+t_{i+1},t_{i+2},\ldots,t_{N+1})\nonumber\\
		&&-\mu_k(t_1)g(t_2,\ldots,t_{N+1})+
		\mu_k(t_{N+1})g(t_1,\ldots,t_N)\,,
	\end{eqnarray}
	where $\mu_{k}(z)=z^{k-2}$.
	If $f$ has integer coefficients,
	so does the polynomial $\delta_{k,N}f$.
\end{lem}
\begin{proof}
	First consider $N=1$ and put $P_{k,m}=\Phi_2^{-1}(\varepsilon_k X_m)$.
	For $k\ge2$, expanding the brackets in \eqref{app:epsilon} gives
	\[
	P_{k,0} = \sum_{j=0}^{k-1}(-1)^j t_1^j t_2^{k-1-j}
	=\frac{t_2^k-t_1^k}{t_1+t_2}.
	\]
	The same expression is also valid for $k=0$ since $P_{0,0}=
\Phi_2^{-1}(\varepsilon_{0}X_0) = \Phi_2^{-1}(\varepsilon_{0}y)=0$.
	Consider the recurrence for $\varepsilon_k(X_{m+1})$ as $m$ varies.
	By \eqref{eqnvarepsilonXm+1} and \eqref{eqnactionofadxonpolynomials}, we have 
\begin{equation}\label{app:oneletterrecurrence}
	P_{k,m+1} =\Phi_{2}^{-1}([X_{k},X_{m}])+\Phi_{2}^{-1}([x, \varepsilon_{k}X_{m}])
	=t_{1}^{k}t_{2}^{m}-t_{1}^{m}t_{2}^{k}+(t_{1}+t_{2})P_{k,m}\,,\quad m\geq 0\,.
	\end{equation}
	By induction, one can check that
	\begin{equation}\label{app:oneletter}
		\frac{P_{k,m}(t_1,t_2)}{t_1t_2}
		=(\mu_{k}(t_1)-\mu_{k}(t_2))(t_1+t_2)^{m-1}
		-\mu_{k}(t_1)t_2^{m-1}+\mu_{k}(t_2)t_1^{m-1}.
	\end{equation}

	Now suppose $f=\prod_{i=1}^Nt_i^{m_i}$.
	By Leibniz rule, we have 
	\begin{eqnarray}\label{eqnLeibnitzruleforf}
		(\delta_{k,N} f)(t_1, \cdots, t_N,t_{N+1}) 
		& =&
		\left(\prod_{j<i}t_j^{m_j}\right)\cdot 
		\left(\Phi_{2}^{-1}(\varepsilon_k X_{m_{i}})\right)(t_{i},t_{i+1})\cdot 
		\left(\prod_{j>i}t_{j+1}^{m_j}\right)\nonumber\\
		&=&
		\left(\prod_{j<i}t_j^{m_j}\right)
		P_{k,m_i}(t_i,t_{i+1})
		\left(\prod_{j>i}t_{j+1}^{m_j}\right).
	\end{eqnarray}
	We now 
	divide the above formula by $t_1\cdots t_{N+1}$ and apply the identity \eqref{app:oneletter}.
	The first term in \eqref{app:oneletter} gives the $i$th summand in \eqref{app:action} for $i=1,2,\cdots N$.
	We write $g_{\widehat i}=g(t_1,\ldots,\widehat{t_i},\ldots,t_{N+1})$, where \(\widehat{\phantom{x}}\) indicates omission of the corresponding variable.
	Then 
	the second and third terms  in \eqref{app:oneletter} give
	\[
	\sum_{i=1}^N
	\bigl(-\mu_k(t_i)g_{\widehat i}+\mu_k(t_{i+1})g_{\widehat{i+1}}\bigr)
	=-\mu_{k}(t_1)g_{\widehat1}+\mu_{k}(t_{N+1})g_{\widehat{N+1}}.
	\]
	This proves \eqref{app:action} by linearity. 
The recurrence \eqref{app:oneletterrecurrence} for \(P_{k,m}\) and the Leibniz rule \eqref{eqnLeibnitzruleforf} also yield the integrality
assertion.
\end{proof}

Let us consider the reflection relation and 
the linearized shuffle relation.
The reflection relation is given by $g(-t_N,\ldots,-t_1)=(-1)^N g(t_1,\ldots,t_N)$, which is equivalent to
\begin{equation}\label{eqnparityrelation}
	f(-t_N,\ldots,-t_1)=f(t_1,\ldots,t_N)\,.
\end{equation}

The linearized shuffle relation is \(\gamma f=f\), where \(\gamma\) is the
normalized Dynkin--Specht--Wever operator.
For $f\in \mathbb{Q}[t_{1},\cdots, t_{N}]$, this is equivalent to 
\begin{equation}\label{eqnlinearizedshufflerelation}
	\Phi_N(f)\in  \mathbb{L}(X)\cap  \mathcal{U}_{N}(\mathbb{L}(X))=\mathbb{L}_{N}(X)\,.
\end{equation}
As reviewed in \cite[Section 6]{CLZ26}, the reversion $(t_{1},\cdots, t_{N})\mapsto (t_{N},\cdots, t_{1})$ acts 
by $(-1)^{N-1}$ on a Lie monomial of length $N$.
Thus any homogeneous shuffle solution
of degree $d$ satisfies $f(-t_N,\ldots,-t_1)=(-1)^{N-1+d}f(t_1,\ldots,t_N)$.
Therefore imposing the reflection relation \eqref{eqnparityrelation} on the kernel space of linearized shuffle is equivalent to requiring $d\equiv N-1\mod 2$.

We therefore see that the joint kernel space of linearized Fay, reflection and linearized shuffle operator satisfies 
\begin{equation}\label{eqnKNdegreespliting}
\mathsf{K}_N=\bigoplus_{\substack{d\ge0\\d\equiv N-1\mod 2}}	\mathsf{K}_{N,d}\,.
\end{equation}
We call this $\mathbb{Q}$-vector space the linearized \emph{Fay-shuffle space} of length $N$. In length $2$, the similar space has been defined by Matthes in ~\cite[Section 3.4]{Mat17}.

\begin{lem}\label{app:preserve}
	Let $N\ge2$ and $d\ge0$ with $d\equiv N-1\mod2$. For every	nonnegative even integer $k$,  one has 
	\begin{equation}
	\delta_{k,N}	\mathsf{K}_{N,d}\subseteq 	\mathsf{K}_{N+1,d+k-1}\,,
	\end{equation}
	where a component of negative degree is understood to be zero.
\end{lem}

\begin{proof}
    Let $f\in\mathsf K_{N,d}$. We first prove the preservation of the Fay relation. To do that, we switch to the $x$-coordinates on which $\mathfrak{S}_{n}$ acts naturally, with $t_{i}=x_{i}-x_{i+1}$ and $n=N+1$.
	Set 
	\begin{equation}
	G(x_1,\ldots,x_n)
	=\frac{f(x_1-x_2,\ldots,x_{n-1}-x_n)}
	{\prod_{j=1}^{n-1}(x_j-x_{j+1})}\,.
	\end{equation}
    Since $f\in\mathsf K_{N,d}$, we have $\widetilde{\mathfrak s}_{n}G=0$. The latter condition is exactly the linear Fay relation for $f(t_1, \cdots, t_N)$ via the $x$-coordinate, see \cite[Appendix A]{CLZ26}. 

    We now prove  $\widetilde{\mathfrak s}_{n+1}((t_1\cdots t_n)^{-1} \delta_{k,N}f)=0$.
	By Lemma \ref{app:actionlem}, one has 
	\begin{eqnarray}\label{app:delete}
		&& \frac{\delta_{k,N}f}{t_1\cdots t_n} \nonumber\\
		&=& \sum_{i=2}^{N} \mu_{k}(t_{i}) \left(g(t_{1},\cdots, t_{i-1},t_{i}+t_{i+1},t_{i+2},\cdots, t_{N+1})
		-
		g(t_{1},\cdots, t_{i-2},t_{i-1}+t_{i},t_{i+1},\cdots, t_{N+1})\right)\nonumber\\
		&&+
		\mu_{k}(t_{1})  \left(g(t_{1}+t_{2},t_{3},\cdots, t_{N+1})
		-
		g(t_{2},t_{3},\cdots, t_{N+1})\right)\nonumber\\
		&&  +
		\mu_{k}(t_{N+1})  \left(g(t_{1},t_{2}, \cdots, t_{N-1},t_{N})
		-
		g(t_{1},t_{2},\cdots, t_{N-1},t_{N}+t_{N+1})\right)\nonumber\\
		&=&\sum_{i=1}^{n} \mu_k(x_i-x_{i+1})\Bigl(
		G(x_1,\ldots,\widehat{x_{i+1}},\ldots,x_{n+1})
		{}-G(x_1,\ldots,\widehat{x_i},\ldots,x_{n+1})\Bigr).
	\end{eqnarray}
	Recall that $\widetilde{\mathfrak s}_{n+1}=\sum_{\ell=0}^{n}\tilde{g}_{\ell}=\sum_{\rho\in 1\shuffle 23\cdots n+1}\rho$, that is, 
	applying $\widetilde{\mathfrak s}_{n+1}$ to $(t_1\cdots t_n)^{-1} \delta_{k,N}f$ amounts to adjusting $x_1$ to every position of $x_2,\ldots,x_{n+1}$.
	We group the resulting summands according to the arguments in the factor $\mu_{k}$.
	The first type has the form $\mu_{k}(x_1-x_{j+1})$ or $\mu_{k}(x_{j+1}-x_{1})$ with $2\le j+1\le n+1$. They appear in 
	the action of $\tilde{g}_{j-1}$ and $\tilde{g}_{j}$, respectively, and 
	take the form
	\begin{eqnarray*}
	\mu_{k}(x_{1}-x_{j+1})\bigl(G(x_{2},\cdots, x_{j},x_{1}, \widehat{x_{j+1}},x_{j+2},\cdots )-G(x_{2},\cdots, x_{j},\widehat{x_{1}}, x_{j+1},x_{j+2},\cdots )\bigr)\,,\\
        	\mu_{k}(x_{j+1}-x_{1})\bigl(G(x_{2},\cdots, x_{j},x_{j+1},\widehat{x_{1}},x_{j+2},\cdots )
	-G(x_{2},\cdots, x_{j}, \widehat{x_{j+1}},x_{1},x_{j+2},\cdots )\bigr)\,.
	\end{eqnarray*}
	Since $\mu_{k}(z)=z^{k-2}$ is even, terms of the first type cancel.
	The second type then must have the form $(x_{j},x_{j+1})$ with $2\leq j\leq n$ due to the relation $\rho\in  1\shuffle 23\cdots n+1$ in $\widetilde{\mathfrak s}_{n+1}$.
	They arise from 
	\[
	\tilde{g}_{\ell}(x_{j},x_{j+1})\,,~
	\ell<j-1\,,\qquad 
	\tilde{g}_{\ell}(x_{j-1},x_{j})\,,~ 
	\ell>j-1\,,
	\]
	Set $G_{\hat{i}}= G(x_1,\ldots,\widehat{x}_{i},\ldots, x_{n+1})$.
	The summation of these terms are
	\begin{eqnarray*}
		&&\mu_k(x_j-x_{j+1})
		\sum_{\ell=0}^{j-2}\tilde{g}_{\ell}(G_{\widehat{j+1}}-G_{\widehat{j}})+
		\mu_k(x_j-x_{j+1})
		\sum_{\ell=j}^{n}\tilde{g}_{\ell}(G_{\widehat{j}}-G_{\widehat{j-1}})\\
		&=&\mu_k(x_j-x_{j+1})
		\sum_{\ell=0}^{n} G(x_{2},\cdots, x_{\ell+1},x_{1},x_{\ell+2},\cdots,\widehat{x_{j+1}},\cdots, x_{n+1} )\\
		&&-\mu_k(x_j-x_{j+1})
		\sum_{\ell=0}^{n} G(x_{2},\cdots, x_{\ell+1},x_{1},x_{\ell+2},\cdots,\widehat{x_{j}},\cdots, x_{n+1} )\,.
	\end{eqnarray*}
	Introduce the bijection $\sigma_{j}: (1,2,\cdots,n)\mapsto (1,2,\cdots, j,\widehat{j+1}, j+2,\cdots, n+1)$.
	It follows that 
	\[
	\sum_{\ell=0}^{n} G(x_{2},\cdots, x_{\ell+1},x_{1},x_{\ell+2},\cdots,\widehat{x_{j+1}},\cdots, x_{n+1} )
	=\sum_{\rho\in 1\shuffle 2\cdots \widehat{j+1}\cdots n+1}\rho G_{\widehat{j+1}}
	=\sigma_{j}\widetilde{\mathfrak{s}}_{n}G\,.
	\]
	This vanishes due to the hypothesis that $\widetilde{\mathfrak{s}}_{n}G=0$. Similarly, one can show that
	the summation of the $G_{\widehat{j}}$ terms are also zero.

	Now suppose $f\in \mathsf{K}_{N,d}$. By the linearized shuffle relation \eqref{eqnlinearizedshufflerelation}
	and  \eqref{eqnvarepsilonkactiononLN}, one has 
	$
	\varepsilon_{k}\Phi_{N}(f)\in  \mathbb{L}_{N+1}(X)$,	
	and thus  $\delta_{k,N}f=	\Phi_{N+1}^{-1}\varepsilon_{k}\Phi_{N}(f)$ satisfies the linearized shuffle relation by  \eqref{eqnlinearizedshufflerelation}.
	By \eqref{eqnvarepsilonXm+1} and induction, $\delta_{k,N}$ increases the polynomial degree in $t$ by $k-1$.
	The reflection relation $d\equiv n\mod 2$ is also preserved by $\delta_{k,N}$ since $k$ is even.
\end{proof}

In what follows, we often omit the subscript $N$ when it is clear from the surrounding text.

\subsection{Polynomial solutions obtained from Tsunogai derivations}\label{sec:span}

In this section, we 
study the relation between the linearized Fay-shuffle space $\mathfrak{N}_{N}$ and spaces constructed using Tsunogai derivations.

We follow the descriptions of $\mathsf{K}_N,N=1,2,3$ in~\cite[Section~6]{CLZ26}. 
For the $N=1$ case, one has 
\begin{equation}\label{eqnK1presentation}
\mathsf{K}_{1}=\mathbb{Q}[t_{1}^{2}]\,,\qquad
\operatorname{Hilb}(\mathsf{K}_1;q)
=\frac{1}{1-q^2} \,.
\end{equation}
For the case of $N=2$, set
\begin{equation}\label{notationforuvq}
	q_2=t_1^2+t_1t_2+t_2^2,\qquad q_3=(t_1-t_2)(t_1+2t_2)(2t_1+t_2)\,.
\end{equation}
Then
\begin{equation}\label{app:doubleinput}
	\mathsf{K}_2=(t_{1}-t_{2})\Q[q_2,q_3^2]\oplus q_3\Q[q_2,q_3^2]\,,\qquad
	\operatorname{Hilb}(\mathsf{K}_2;q)
	=\frac{q+q^3}{(1-q^2)(1-q^6)} \,.
\end{equation}
The presentation of $\mathsf{K}_{3}$ is more complicated. The Hilbert series is as follows:
\begin{equation}\label{app:tripleinput}
	\operatorname{Hilb}(\mathsf{K}_3;q)
	=\frac{2q^2+q^4}{(1-q^2)(1-q^4)(1-q^6)} .
\end{equation}

The following simple results give the combinatorial formulas for the dimensions in each degree.
\begin{lem}\label{lemgradeddimension}
Let the notation be as above. 
\begin{enumerate}[(i).]
    \item One has $\dim \mathsf{K}_{2,2m+1}=\left\lfloor {2m+1\over 3}\right\rfloor+1$.
    \item One has $\dim \mathsf{K}_{3,2m}=\left\lceil\frac{m(3m+10)}{12}\right\rceil$.
\end{enumerate}
\end{lem}

\begin{proof}
    \begin{enumerate}[(i).]
    \item Set $n_{d}:=\lfloor {d\over 3}\rfloor$ when $d$ is a positive odd integer. 
By \eqref{app:doubleinput}, one has 
\[
(1-q^{6})\operatorname{Hilb}(\mathsf{K}_2;q)={q+q^{3}\over (1-q^{2})}=\sum_{k\geq 0}q^{2k+1}+\sum_{k\geq 0}q^{2k+3}\,.
\]
Suppose $\dim \mathsf{K}_{2,d}=a_{d}$, then one has the recursion 
$a_{k+6}=a_{k}+2$ if $k$ is odd and $a_{k+6}=a_{k}$ if $k$ is even. 
The recursion, with initial conditions $(a_{0},a_{1},a_{2},a_{3},a_{4},a_{5})=(0,1,0,2,0,2)$, has a unique solution.
Construct the sequences $b_{d}=n_{d}+1$ if $d$ is odd and $b_{d}=0$ if $d$ is even.
Then $b_{d},d\geq 0$ satisfy the same recursion and initial conditions as $a_{k},k\geq 0$.
We thus obtain the claimed formula.

\item 
Set $x=q^2$ and $\dim \mathsf{K}_{3,2m}=b_{m}$, then by \eqref{app:tripleinput} we have 
\begin{eqnarray*}
	(1-x^{6})\operatorname{Hilb}(\mathsf{K}_3;q)
         &=&\frac{2x-x^2+x^3+x^4}{(1-x)^2}\\
         &=&x^{2}+3x+4+{7x-4\over (1-x)^{2}} \\
         &=&x^{2}+3x+4+\sum_{m\geq 0}(3m-4)x^{m}\,.
\end{eqnarray*}
Comparing coefficients of $x^{m+6}$ gives
$b_{m+6}-b_{m}=3m+14$ for $m\ge1$.
The numbers $\lceil m(3m+10)/12\rceil$ satisfy the same recursion
since replacing $m$ by $m+6$ increases $m(3m+10)/12$ by the integer
$3m+14$. For $m=1,\ldots,6$, both sequences have values
$2,3,5,8,11,14$. By the uniqueness of solutions to the recursion, we obtain the desired formula for $b_{m}$.
\end{enumerate}
\end{proof}

We next introduce spaces constructed using Tsunogai derivations.

\begin{dfn}
	\label{eqnWspacefromUu}
	For $N\geq 1$, define the graded vector spaces 
\begin{equation}\label{eqndfnLNUN}
	\mathscr{L}_{N}=\Phi_{N}^{-1}(\mathfrak{u}_{N}x)\,,\quad 	\mathscr{U}_{N}=\Phi_{N}^{-1}(\mathcal{U}_{N}(\mathfrak{u})x)\,.
\end{equation}
\end{dfn}

Concretely, from Definition \ref{dfnderivations} and Definition \ref{dfngeometricrelation}, we have 
\begin{equation}\label{eqnWNpresentation}
\mathcal{U}_{N}(\mathfrak{u})x=\mathrm{span}_{\mathbb{Q}}
\{
\varepsilon_{k_{N}}\cdots \varepsilon_{k_{1}}x\mid k_{1},\cdots, k_{N}\geq 0\}
=\mathrm{span}_{\mathbb{Q}}
\{
\varepsilon_{k_{N}}\cdots \varepsilon_{k_{2}}X_{k_{1}}\mid k_{1},\cdots, k_{N}\in 2\mathbb{N}\}\,.
\end{equation}
According to Definition \ref{dfngeometricrelation} and Definition \ref{dfndeltakNmap}, the linear map $\delta_{k,N}$ has polynomial degree $k-1$.
Thus 
\begin{equation}\label{eqndegreeoperatoronWN}
\Phi_{N}^{-1}(\varepsilon_{k_{N}}\cdots \varepsilon_{k_{2}}X_{k_{1}})\in \mathbb{Q}[t_{1},\cdots, t_{N}]_{d}\,,\quad 
d:=\sum_{i=1}^{N}k_{i}+1-N\,.
\end{equation}

\begin{lem}
	\label{lemrelationbetweenLNUNKN}
	Let the notation be as above. 
	\begin{enumerate}[(i).]
		\item 
	One has 
the inclusions $\mathscr{L}_{N}\subseteq 	\mathscr{U}_{N}\subseteq \mathsf{K}_{N}$.	
\item The map $\mathrm{ev}_{x}: \mathfrak{u}_{N}\rightarrow \mathscr{L}_{N}, D\mapsto \Phi_{N}^{-1}(Dx)$ is an isomorphism, and $\ev_x (\fu_{N,d} )\subseteq \vl_{N,d+1} $. 
	\end{enumerate}
\end{lem}
\begin{proof}
		\begin{enumerate}[(i).]
			\item 
Comparing the presentations in \eqref{eqnK1presentation} and \eqref{eqndfnLNUN}, we see that
$\mathscr{U}_{1}=\mathsf{K}_{1}$.
By \eqref{eqnWNpresentation}, one has $\mathscr{U}_{N+1}(\mathfrak{u})x=\mathrm{span}_{\mathbb{Q}}\{\varepsilon_{k}\mathcal{U}_{N}(\mathfrak{u})x\mid k\geq 0\}$ and thus $\mathscr{U}_{N+1}= \mathrm{span}_{\mathbb{Q}}\{\delta_{k} \mathscr{U}_{N}\mid k\geq 0\}$.
Applying Lemma~\ref{app:preserve} iteratively, 
we obtain 
\begin{equation}\label{app:inclusion}
\mathscr{U}_{N}\subseteq \mathsf{K}_{N}\,.
\end{equation}
The inclusion $\mathscr{L}_{N}\subseteq 	\mathscr{U}_{N}$ follows from the relation that $\mathfrak{u}_{N}\subseteq \mathcal{U}_{N}(\mathfrak{u})$.
\item 
By construction, one has $\varepsilon_{k}[x,y]=0$ and thus any element in $\mathfrak{u}$ annihilates $[x,y]$.
Now suppose $\mathrm{ev}_{x}D=0$ for some $D\in \mathfrak{u}_{N}$.
Since $\Phi_{N}$ is an isomorphism, one has $Dx=0$.
Then from 
\[
[Dx, y]+[x, Dy]=D[x,y]=0\,,
\]
we obtain $[x, Dy]=0$.
By \eqref{eqnactionofadxonpolynomials}, we know that
\[
0 = \Phi_{N+1}^{-1}([x, Dy]) = (t_1+\cdots+t_{N+1}) \Phi_{N+1}^{-1}(Dy)\,.
\]
Combining with the fact that $\mathbb{Q}[t_{1},\cdots, t_{N+1}]$ is an integral domain, we obtain $\Phi_{N+1}^{-1}(Dy) = 0$ and hence $Dy=0$. Any derivation \(D\) vanishing on \(x\) and \(y\) must be identically zero. This proves the desired injectivity, and thus $\mathrm{ev}_{x}$ is an isomorphism. The claim $\ev_x (\fu_{N,d} )\subseteq \vl_{N,d+1}$ follows from \eqref{eqndegreeoperatoronWN}.
	\end{enumerate}
\end{proof}

\subsubsection{Spanning result at length two}\label{sec:double}

Based on the results in Section \ref{sec:span} above, we immediately obtain the following relation between the Fay-shuffle space $\mathsf{K}_{2}$ and the space $\mathscr{U}_{2}$.

\begin{lem}\label{app:double}
One has $\mathscr{U}_{2}=\mathsf{K}_{2}$.
\end{lem}

\begin{proof}
By \eqref{app:doubleinput} and\eqref{eqndegreeoperatoronWN}, both $\mathsf{K}_{2},\mathscr{U}_{2}$ only involve odd degree polynomials.
By Lemma \ref{lemgradeddimension} (i) and 
\eqref{app:inclusion}, it suffices to prove the linear independence of
\begin{equation}
f_j=\Phi_2^{-1}(\varepsilon_{d+1-2j}X_{2j})\,,\quad 
 0\le j\leq n_{d}:=\lfloor {d\over 3}\rfloor\,.
\end{equation}
%When $d=1$ one has $n_{d}=0$ and the linear independence is automatically satisfied. 
When $d=1$, we have $n_d=0$ and $f_0=t_2-t_1\ne0$,
so the assertion holds. In what follows, we assume $d\geq 3$ and thus $n_{d}\geq 1$.

The relation \eqref{app:oneletter} gives 
\[
f_{j}=P_{d+1-2j, 2j}=t_{1}t_{2}	(t_{1}^{d-2j-1}-t_{2}^{d-2j-1})(t_1+t_2)^{2j-1}
-t_{1}^{d-2j}t_2^{2j}+ t_1^{2j}t_{2}^{d-2j}\,.
\]
Suppose that there exist $\lambda_{j}\in \mathbb{Q},0\leq j\leq n_{d}$ such that 
$
\sum_{j=0}^{n_{d}}\lambda_{j}f_{j}=0
$. We shall prove that $\lambda_{j}=0$ for any $j$.
The linear relation gives 
\begin{equation}\label{eqnlinearrelationW2}
0=\sum_{j=0}^{n_{d}}\lambda_{j}f_{j}(z,1)=\lambda_{0}f_{0}(z,1)+\sum_{j=1}^{n_{d}}\lambda_{j} 
\left(
z^{d-2j}((1+z)^{2j-1}-1)-z ((1+z)^{2j-1}-z^{2j-1})
\right)\,.
\end{equation}

We now evaluate the above identity \eqref{eqnlinearrelationW2} at $z=0$.
Since $d-2j\geq d-2n_{d}\geq n_{d}\geq 1$, we have  $f_{0}(0,1)=1$ and $f_{j}(0,1)=0$ for $j\geq 1$.
This implies that $\lambda_{0}=0$.
Now the first term in $f_{j}(z,1),j\geq 1$ is divisible by $z^{d-2j+1}$, hence by $z^{n_{d}+1}$. It follows that 
\[
z^{n_{d}}\mid P(z)\,,\quad 
P(z):=\sum_{j=1}^{n_{d}}\lambda_j\bigl((1+z)^{2j-1}-z^{2j-1}\bigr)\,.
\]
The identity $P(-1-z)=P(z)$ shows that $(1+z)^{n_{d}}$ also divides $P$. The two factors $z^{n_{d}}$ and $(1+z)^{n_{d}}$ are
coprime, so their product divides $P$. This product has degree $2n_{d}$, while every summand in $P$ has
degree at most $2n_{d}-2$. 
This shows that $P=0$.
 The polynomials $(1+z)^{2j-1}-z^{2j-1}$ have distinct degrees $2j-2$,
with nonzero leading coefficient $2j-1$ for $1\le j\le n_d$. Comparing coefficients, one thus sees that all $\lambda_j,j\geq 1$ vanish as well. 
\end{proof}

	For later use in Section \ref{sec:triplesolutionsfromderivations}, 
we give a different presentation of $\mathsf{K}_{2}$ from the one in \eqref{app:doubleinput}.
	We introduce the generators
\begin{equation}\label{eqnnewbasisN=3}
	\mathfrak{q}_{2}(t_{1},t_{2}):=t_1^2+t_1t_2+t_2^2\,,\quad 
	\mathfrak{q}_{6}(t_{1},t_{2}):=t_{1}^{2}t_{2}^{2}(t_{1}+t_{2})^{2}\,.
\end{equation}
	Then we have 
\[q_{2}=\mathfrak{q}_{2}\,,\qquad 
  q_3^2=4\mathfrak{q}_{2}^3-27	\mathfrak{q}_{6},\qquad q_3=2(t_{1}-t_{2})	\mathfrak{q}_{2}+3t_{1}t_{2}(t_{1}-t_{2})\,.
\]
By \eqref{app:doubleinput}, one has 
\begin{equation}
 \mathsf{K}_2=(t_{1}-t_{2})\Q[	\mathfrak{q}_{2},	\mathfrak{q}_{6}]\oplus t_{1}t_{2}(t_{1}-t_{2})\Q[	\mathfrak{q}_{2},	\mathfrak{q}_{6}]\,.
\end{equation}
We then set 
\begin{equation}\label{app:seeds}
\alpha_{ij}=(t_{1}-t_{2})\mathfrak{q}_{2}^i \mathfrak{q}_{6}^j\,,\quad \beta_{ij}=t_{1}t_{2}\alpha_{ij}\,,\quad i,j\geq 0\,.
\end{equation}
The collection $\alpha_{ij},\beta_{ij},i,j\geq 0$ then gives
a homogeneous basis of $\mathsf{K}_{2}$.

\subsubsection{Spanning result at length three}\label{sec:triplesolutionsfromderivations}

In this part, we consider the subspace $\mathscr{L}_{3}\subseteq \mathscr{U}_{3}$
and show that $\mathscr{L}_{3}\subseteq \ker (1-\widetilde g_3)$ for the special linear operator $1-\widetilde g_3\in \mathrm{End}(\mathbb{Q}[t_{1},t_{2},t_{3}])$.
 We then show that $\dim (1-\widetilde g_3)(\mathscr{U}_{3})\geq \dim(\mathsf{K}_{3}/\mathscr{L}_{3})$. These together give
$\mathscr{U}_{3}=\mathsf{K}_{3}$.

We focus on a particular element  $\widetilde g_3=(1234)\in \mathfrak{S}_{4}$ and its fixed locus.
Recall that $t_i=x_i-x_{i+1}$ for $1\leq i\leq 3$, the action $\widetilde g_3$ on $\mathbb{Q}[t_{1},t_{2},t_{3}]$ is induced by $\widetilde g_3: (t_1,t_2,t_3)\mapsto (t_2,t_3,-t_1-t_2-t_3)$. 
Consider
\begin{equation}
1-\widetilde g_3\in \mathrm{End}(\mathbb{Q}[t_{1},t_{2},t_{3}])\,.
\end{equation}

\begin{lem}\label{app:brown}
	Let the notation be as above.
	\begin{enumerate}[(i).]
		\item 
One has $\mathscr{L}_{3}\subseteq \ker (1-\widetilde g_3)$.
\item One has 
\[
\sum_{d\ge0}\dim \mathscr{L}_{3,d}\,q^d
=\frac{q^2}{(1-q^2)(1-q^4)(1-q^6)}\,.
\]
	\end{enumerate}
\end{lem}

\begin{proof}
		\begin{enumerate}[(i).]
		\item

By 	Definition \ref{eqnWspacefromUu}, it suffices to show that 
\[
 \Phi_3^{-1}([\varepsilon_p,[\varepsilon_q,\varepsilon_r]](x))\in \ker (1-\widetilde g_3)\,,~\text{for}~ p,q,r\geq 0\,.
  \]
  Denote $D=  [\varepsilon_p,[\varepsilon_q,\varepsilon_r]]\in \mathfrak{u}_{3}$.
As explained in Lemma \ref{lemrelationbetweenLNUNKN}, one has 
\[
[Dx, y]+[x, Dy]=D[x,y]=0\,.
\]
Expanding, this gives 
\begin{equation}\label{eqnDxy=0relationN=3}
Dx\cdot  y-y\cdot  Dx+ [x, Dy]=0\,.
\end{equation}
Suppose $f=\Phi_{3}^{-1}(Dx), g=\Phi_{4}^{-1}(Dy)=\Phi_{4}^{-1}(DX_{0})$. 
Using \eqref{eqnactionofadxonpolynomials}, we see that 
the relation \eqref{eqnDxy=0relationN=3} gives 
\[
f(t_{1},t_{2},t_{3})t_{4}^{0}-t_{1}^{0} f(t_{2},t_{3},t_{4})+(t_{1}+t_{2}+t_{3}+t_{4}) g(t_{1},t_{2},t_{3},t_{4})=0\,.
\]
 
Since $\tilde{g}_{3}f(t_{1},t_{2},t_{3})=f(t_2,t_3,t_4)|_{t_{4}=-t_{1}-t_{2}-t_{3}}$, we immediately obtain 
$
  f-\tilde{g}_{3}f=0$. This proves the desired claim.
 
\item 
By	Lemma \ref{lemrelationbetweenLNUNKN} (ii), we have $\dim \fu_{3,d} = \dim \vl_{3,d+1} $. Thus it suffices to prove the corresponding identity for $\dim \mathfrak{u}_{3,d}$, which follows from 
Brown's formula\footnote{With Brown's identification of letters \((a,b)=(x,y)\)~\cite[Section~3]{Bro17}, our \(\varepsilon_k\) corresponds to his \(\varepsilon_k^\vee\), and his depth counts the increase in the number of occurrences of \(y\). In his result on $\mathfrak{u}_{3}$, the degree of \(\varepsilon_k\) is \(k-1\) and thus that of the length 3 bracket  $  [\varepsilon_p,[\varepsilon_q,\varepsilon_r]]$ has degree \(p+q+r-3=d-1\) according to \eqref{eqndegreeoperatoronWN}.}~\cite[Appendix, Theorem~A.1]{Bro17}. 
	\end{enumerate}
\end{proof}

Applying the $\delta_{k}$ operators in \eqref{dfndeltakNmap} to the basis for $\mathscr{U}_{2}=\mathsf{K}_{2}$ in \eqref{app:seeds}
 gives explicit elements of $\mathscr{U}_{3}\subseteq \mathsf{K}_{3}$. We next bound the dimension spanned by their 
 images under $1-\widetilde g_3$.

\begin{dfn}
For $k,i,j\ge0$, define
\begin{equation}\label{app:three}
B^{(0)}_{kij}=\delta_{2k+2}\alpha_{ij},\qquad
B^{(1)}_{kij}=\delta_{2k}(t_{1}t_{2}\alpha_{ij})\,,
\end{equation}
where $\alpha_{ij}$ is given by \eqref{app:seeds}.
\end{dfn}
By the fact that $\delta_{k}$ increases the polynomial degree by $k-1$, we see that 
\begin{equation}\label{eqnBekijdegree}
\deg B^{(0)}_{kij}=\deg B^{(1)}_{kij}=2k+ 2i+6j+2\,.
\end{equation}

\begin{lem}\label{app:uniform}
For $m\ge0$, the polynomials $(1-\widetilde g_3)(B^0_{kij}),(1-\widetilde g_3)(B^1_{kij})$ with
$k+i+3j=m$, span a rational vector space of dimension at least
\[
  b_m:=\mid \{(k,i,j)\in\Z_{\ge0}^3\mid k+i+3j=m\}\mid\,.
\]
\end{lem}

\begin{proof}
	By \eqref{app:epsilon} and \eqref{eqntransportedvarepsilonk}, we see that each $(1-\widetilde g_3)(B^{(e)}_{kij}),e\in \{0,1\}$ has integer coefficients. It suffices to prove the rank bound modulo two, since a minor of the coefficient matrix that is nonzero modulo two is also nonzero over $\Q$.

For $e\in \{0,1\}$, define an $\mathbb F_2$-linear map by
\begin{equation}
M_e\colon \mathbb{F}_2[u,v,w]\to \mathbb{F}_{2}[t_{1},t_{2},t_{3}]\,,\quad 
u^kv^iw^j\mapsto \overline{(1-\widetilde g_3) (B^{(e)}_{kij})}\,,
\end{equation}
where the bar denotes reduction modulo two.
To keep track of the degrees, we assign degrees $1,1,3$ to the variables $u,v,w$, respectively.
Later we shall evaluate $(v,w)$ at $(\mathfrak{q}_{2},\mathfrak{q}_{6})$. 

Put $m=k+i+3j$, our goal is then to prove
\begin{equation}\label{eqnboundonimMn=3}
  \dim_{\mathbb F_2}\Bigl(M_0 (\mathbb{F}_2[u,v,w]_{m})+M_1(\mathbb{F}_2[u,v,w]_{m})\Bigr)\ge b_m\,.
\end{equation}
We shall obtain independent polynomials in every degree through the following steps.

\paragraph*{Step 1. Multiplication in the image.}
Apply \eqref{app:action} with $N=2$ to $\alpha_{ij}$ and $t_{1}t_{2}\alpha_{ij}$, and reduce modulo $2$.
For $f=u^kv^iw^j$ and then by linearity for every $f\in \mathbb{F}_2[u,v,w]$, we obtain
\begin{eqnarray}\label{eqnMeformula}
 M_0(f)&=&(1-\widetilde g_3)\sum_{(T_{0},T_{1},T_{2})}t_{1}t_{2}t_{3}\cdot 
  \frac{(T_{1}+T_{2})}{T_{1}T_{2}}\cdot
  f(u,v,w)|_{(u,v,w)=(T_{0}^{2},\mathfrak{q}_{2}(T_{1},T_{2}),\mathfrak{q}_{6}(T_{1},T_{2}))}\,,\nonumber\\
 M_1(f)&=&(1-\widetilde g_3) \sum_{(T_{0},T_{1},T_{2})}t_{1}t_{2}t_{3}\cdot 
 \frac{(T_{1}+T_{2})}{T_{0}^{2}}\cdot  f(u,v,w)|_{(u,v,w)=(T_{0}^{2},\mathfrak{q}_{2}(T_{1},T_{2}),\mathfrak{q}_{6}(T_{1},T_{2}))}\,,
\end{eqnarray}
where both sums run over
\[
 (t_{1},t_{1}+t_{2},t_{3}),\quad (t_{2},t_{1}+t_{2},t_{3}),\quad (t_{2},t_{1},t_{2}+t_{3}),\quad
(t_{3},t_{1},t_{2}+t_{3}),\quad (t_{1},t_{2},t_{3}),\quad (t_{3},t_{1},t_{2})\,.
\]
The individual summands lie in  $\mathrm{Frac}(\mathbb{F}_{2}[t_{1},t_{2},t_{3}])$, while their
sums lie in $\mathbb{F}_{2}[t_{1},t_{2},t_{3}]$ by Lemma~\ref{app:actionlem}. Each listed triple forms a basis of the vector space $\oplus_{i}\mathbb F_2 t_{i}$. 

The relation \eqref{eqnMeformula}
tells that the multiplication of $h(u,v,w)\in \mathbb{F}_2[u,v,w]$ on $f(u,v,w)\in \mathbb{F}_2[u,v,w]$ transports to the multiplication of $h(T_{0}^{2}, \mathfrak{q}_{2}(T_{1}, T_{2}),\mathfrak{q}_{6}(T_{1}, T_{2}) )$ on $f(T_{0}^{2}, \mathfrak{q}_{2}(T_{1}, T_{2}),\mathfrak{q}_{6}(T_{1}, T_{2}) )$.
If the factor $h(T_{0}^{2}, \mathfrak{q}_{2}(T_{1}, T_{2}),\mathfrak{q}_{6}(T_{1}, T_{2}) )$ depends only on the subspace spanned by \(T_{0},T_{1},T_{2}\), then it is the same polynomial in \(t_{1},t_{2},t_{3}\) for all $6$ tuples and thus can be factored out.
To this end, consider the polynomial
\begin{equation}\label{eqnDeltaXdfn}
  \Delta(X):=\prod_{r\in\oplus_{i=1}^3 \mathbb F_2 t_{i}}(X+r^2)=\sum_{\ell=0}^{8}R_{\ell}X^{8-\ell}\,.
\end{equation}
%That is, $R_4,R_6,R_7\in \mathbb{F}_{2}[t_{1},t_{2},t_{3}]$ are the coefficients of $X^4,X^2,X$, respectively.
By construction, the coefficients $R_{\ell} \in \bF_2[t_1,t_2,t_3] ,0\leq \ell\leq 8$ of $\Delta(X)$ in $X$ are independent of the choice of basis of the vector space $\oplus_{i}\mathbb F_2 t_{i}$.
We now compute these coefficients in a basis $(T_{0},T_{1},T_{2})$ of the vector space $\oplus_{i}\mathbb F_2 t_{i}$.
We have 
\[
\Delta(X)=\prod_{r\in   \mathbb{F}_{2} T_{1}\oplus  \mathbb{F}_{2}  T_{2}}(X+r^{2})\cdot \prod_{r\in \mathbb{F}_{2} T_{1}\oplus \mathbb{F}_{2}  T_{2}+T_{0}}(X+r^{2})\,.
\]
Set
\[
\Delta_{+}(X):=\prod_{r\in \mathbb{F}_{2} T_{1}\oplus  \mathbb{F}_{2} T_{2}}(X+r^{2})=X(X+T_{1}^{2})(X+T_{2}^{2})(X+(T_{1}+T_{2})^{2})\,.
\]
In the present characteristic $2$ case, we have $\Delta(X)=\Delta_{+}(X)\cdot \Delta_{+}(X+T_{0}^{2})$.
Explicitly, the polynomial $\Delta_{+}(X)$ is given by (recall \eqref{eqnnewbasisN=3})
\begin{equation}\label{eqnDeltaplusX}
\Delta_{+}(X)=X^{4}+(T_{1}^{4}+T_{2}^{4}+T_{1}^{2}T_{2}^{2})X^{2}+T_{1}^{2}T_{2}^{2}(T_{1}+T_{2})^{2}X=
X^{4}+\mathfrak{q}_{2}^{2}(T_{1},T_{2})X^{2}+\mathfrak{q}_{6}(T_{1},T_{2})X\,.
\end{equation}
It follows that $\Delta_{+}(X+T_{0}^{2})=\Delta_{+}(X)+\Delta_{+}(T_{0}^{2})$ and thus 
\begin{eqnarray}\label{eqnDeltaXexpanded}
\Delta(X)&=&\Delta_{+}(X)(\Delta_{+}(X)+\Delta_{+}(T_{0}^{2}))\\
&=&X^{8}+(\mathfrak{q}_{2}^{4}(T_{1},T_{2})+\Delta_{+}(T_{0}^{2}))X^{4}\nonumber\\
&&
+(\mathfrak{q}_{6}^{2}(T_{1},T_{2})+\mathfrak{q}_{2}^{2}(T_{1},T_{2})\Delta_{+}(T_{0}^{2}))
X^{2}+\mathfrak{q}_{6}(T_{1},T_{2})\Delta_{+}(T_{0}^{2})X\,.\nonumber
\end{eqnarray}
Comparing \eqref{eqnDeltaXdfn} with \eqref{eqnDeltaXexpanded}, we thus obtain the nonvanishing coefficients in $\Delta(X)$
\begin{equation}\label{eqnRinvariantfunctionintarget}
	R_{4}=\mathfrak{q}_{2}^{4}(T_{1},T_{2})+\Delta_{+}(T_{0}^{2})\,,\quad 
	R_{6}=\mathfrak{q}_{6}^{2}(T_{1},T_{2})+\mathfrak{q}_{2}^{2}(T_{1},T_{2})\Delta_{+}(T_{0}^{2})\,,\quad 
	R_{7}=\mathfrak{q}_{6}(T_{1},T_{2})\Delta_{+}(T_{0}^{2})\,.
\end{equation}
We set $\delta_{+}(X)=X^{4}+v^{2}X^{2}+w X$ and 
\begin{equation}\label{eqnGinvariantfunctionindomainn=3}
  G_4(u,v,w)=v^4+\delta_{+}(u)\,,\qquad G_6(u,v,w)=w^2+v^2\delta_{+}(u) \,,\qquad G_7(u,v,w)=w \delta_{+}(u)\,.
\end{equation}
When evaluated at $u=T_{0}^{2}, v=\mathfrak{q}_{2}(T_{1},T_{2}), w=\mathfrak{q}_{6}(T_{1},T_{2})$, one has $\delta_{+}(u)=\Delta_{+}(T_{0}^{2}), G_{4}=R_{4}, G_{6}=R_{6}, G_{7}=R_{7}$.
 
 The action $\tilde{g}_{3}$ on $ \oplus_{i}\mathbb{F}_{2}t_{i}$ permutes the basis and thus fixes each $R_{\ell}$. Consequently 
 \[
(1-\widetilde g_3)(R_{\ell} F)=R_{\ell} (1-\widetilde g_3) (F)\,, \, \forall F\in \bF_2[t_1,t_2,t_3].
 \]
By \eqref{eqnMeformula}, this gives 
\begin{equation}\label{eqnmodulestructureonbothsidesN=3}
  M_e(G_{\ell} f)=R_{\ell} M_{e}(f)\,,
  \qquad e=0,1,~\ell=4,6,7\,.
\end{equation}
Thus $M_0(\mathbb{F}_{2}[u,v,w])+M_1(\mathbb{F}_{2}[u,v,w])$ is closed under multiplication by $R:=\mathbb F_2[R_4,R_6,R_7]$. 
Multiplication by $R_{\ell}$ raises the degree in $\mathbb{F}_{2}[t_{1},t_{2},t_{3}]$ by $2\ell $ and multiplication by $G_\ell$ in $ \mathbb{F}_2[u,v,w]$ raises degree by $\ell$.

\paragraph*{Step 2. A basis over the subring $R$ of invariants.}

We claim that $R_4,R_6,R_7$ are algebraically independent and that the monomials
\begin{equation}\label{eqntargetbasisforrankchecksn=3}
 t_{1}^at_{2}^bt_{3}^c,\qquad 0\le a<8,\quad 0\le b<12,\quad 0\le c<14\,,
\end{equation}
form an $R$ basis of $\mathbb{F}_{2}[t_{1},t_{2},t_{3}]$. To see where these bounds come from, divide \(\Delta(X)\) successively by
\[
  \prod_{r\in W}(X+r^2),\qquad
  W=\{0\},\quad W=\mathbb{F}_{2} t_{3},\quad W=\mathbb{F}_{2} t_{3}\oplus \mathbb{F}_{2} t_{2}\, .
\]
The resulting three quotients are monic of degrees \(7,6,4\) and vanish at \(t_{3}^2,t_{2}^2,t_{1}^2\), respectively. Since each divisor is monic, the corresponding quotient has coefficients in \(R\), \(R[t_{3}]\), and \(R[t_{2},t_{3}]\), respectively. Consequently, there is a monic equation of degree \(8\) for \(t_{1}\) over \(R[t_{2},t_{3}]\), a monic equation of degree \(12\) for \(t_{2}\) over \(R[t_{3}]\), and a monic equation of degree \(14\) for \(t_{3}\) over \(R\). Successively reducing powers of \(t_{1}\), then \(t_{2}\), then \(t_{3}\) shows that the displayed monomials span $\mathbb{F}_{2}[t_{1},t_{2},t_{3}]$ over \(R\).
It follows that their products with
$R_4^\alpha R_6^\beta R_7^\gamma$, for $\alpha,\beta,\gamma\ge0$,
span $\mathbb{F}_{2}[t_{1},t_{2},t_{3}]$ over $\mathbb F_2$.
 Counting these products by degree gives
\[
  \frac{(1-q^8)(1-q^{12})(1-q^{14})}{(1-q)^3}
  \frac{1}{(1-q^8)(1-q^{12})(1-q^{14})}
  =\frac{1}{(1-q)^3}
  =\operatorname{Hilb}(\mathbb{F}_{2}[t_{1},t_{2},t_{3}];q)\,.
\]
Thus in every degree the number of $t_1^a t_2^b t_3^c R_4^\alpha R_6^\beta R_7^\gamma $'s equals the
dimension of the space they span. Therefore they are linearly
independent. This proves both the algebraic independence of
$R_4,R_6,R_7$ and the asserted $R$ basis of $\mathbb{F}_{2}[t_{1},t_{2},t_{3}]$.

\paragraph*{Step 3. The rank bound in every degree.}

Put $I=(R_4,R_6,R_7)\mathbb{F}_{2}[t_{1},t_{2},t_{3}]$. The aforementioned $R$ basis reduces to an
$\mathbb F_2$-basis of $\mathbb{F}_{2}[t_{1},t_{2},t_{3}]/I$. In this basis,
Appendix~\ref{app:finite} computes, for $0\le m\le12$, the dimension $r_m$
of the $\bF_2$-vector space spanned by the classes
\begin{equation}\label{eqndomainclassesforrankchecksn=3}
  M_e(u^kv^{m-k})\bmod I,\qquad 0\le k\le m,\quad e=0,1\,.
\end{equation}
The result is
\begin{equation}\label{eqnrankchecksn=3}
  (r_0,\ldots,r_{12})=(1,2,3,5,6,7,8,7,6,5,3,2,1)\,.
\end{equation}
For each $0\le m\le12$, choose $r_m$ of these polynomials whose classes are independent. Distinct values of $m$ give distinct degrees in $\mathbb{F}_{2}[t_{1},t_{2},t_{3}]/I$,
so the $56$ chosen classes are independent over $\mathbb F_2$.
Their lifts to $\mathbb{F}_{2}[t_{1},t_{2},t_{3}]$ are independent over $R$. Indeed, their coordinate
matrix in the $R$-basis of $\mathbb{F}_{2}[t_{1},t_{2},t_{3}]$ has a $56\times56$ minor whose
determinant is $1$ modulo $(R_4,R_6,R_7)R$. This determinant is
nonzero in $R$, so the columns are independent over its fraction field, and thus over $R$.

Since $R_4,R_6,R_7$ are algebraically independent, all products of the $56$ lifts with monomials in $R_4,R_6,R_7$ are independent over $\mathbb F_2$. For $f\in  \mathbb{F}_2[u,v,w]_m$, the relation \eqref{eqnmodulestructureonbothsidesN=3} gives $R_{\ell} M_e(f)=M_{e}(G_{\ell}f)\in M_e( \mathbb{F}_2[u,v,w]_{m+\ell})$. Counting these independent polynomials by degree gives
\begin{equation}
  \frac{\sum_{m=0}^{12}r_m x^m}{(1-x^4)(1-x^6)(1-x^7)}
  =
  \frac{(1+x+x^2+x^3)(1+x^3)(1+x+\cdots+x^6)}
       {(1-x^4)(1-x^6)(1-x^7)}
  =\frac{1}{(1-x)^2(1-x^3)}\,.
\end{equation}
The coefficient of $x^m$ is the number of triples $(k,i,j)$ with
$k+i+3j=m$, namely $b_m$. Thus the space $M_0(\mathbb{F}_2[u,v,w]_m)+M_1(\mathbb{F}_2[u,v,w]_m)$ contains at
least $b_m$ independent polynomials for every $m\ge0$, as required in \eqref{eqnboundonimMn=3}.
\end{proof}

\begin{prop}\label{app:algebraic}
	We keep the notation introduced above.
	\begin{enumerate}[(i).]		
\item 
The Hilbert series of $\mathsf{K}_3/\mathscr{L}_{3}$ is
\[
\operatorname{Hilb}(\mathsf{K}_3/\mathscr{L}_{3};q)=\frac{q^2}{(1-q^2)^2(1-q^6)}=\sum_{m\ge0}b_m q^{2m+2}\,.
\]

\item 
One has $\mathscr{U}_{3}=\mathsf{K}_{3}$ and $\mathsf{K}_{3}\cap\ker (1-\widetilde g_3)=\mathscr{L}_{3}$. 
\end{enumerate}
\end{prop}

\begin{proof} %Let the notation be as above.
		\begin{enumerate}[(i).]
		\item 
			Lemma \ref{lemrelationbetweenLNUNKN} (i) gives $\mathscr{L}_{3}\subseteq \mathscr{U}_{3}\subseteq \mathsf{K}_{3}$.
			In particular, from \eqref{app:tripleinput} we see that 
			$\mathscr{L}_{3,d}\subseteq \mathscr{U}_{3,d}\subseteq \mathsf{K}_{3,d}=0$ for $d=0$.			
			Combining  Lemma~\ref{app:brown} (ii) and \eqref{app:tripleinput}, one has 
			\[
			\operatorname{Hilb}(\mathsf{K}_{3}/\mathscr{L}_{3};q)
			=\frac{q^2+q^4}{(1-q^2)(1-q^4)(1-q^6)}
			=\frac{q^2}{(1-q^2)^2(1-q^6)}
			=\sum_{m\ge0}b_m q^{2m+2}.
			\]

\item 
By construction, the polynomials $B_{kij}^{(e)}$ in \eqref{app:three} with
$k+i+3j=m$ belong to $\mathscr{U}_{3,2m+2}$.
Lemma~\ref{app:uniform} then gives
$
b_m\le\dim (1-\widetilde g_3)(\mathscr{U}_{3,2m+2})$.
By Lemma~\ref{app:brown} (i), we have
$\mathscr{L}_{3}\subseteq \ker (1-\widetilde g_3)$, this implies 
\[
\dim (1-\widetilde g_3)(\mathscr{U}_{3,2m+2})\leq \dim (\mathscr{U}_{3,2m+2}/\mathscr{L}_{3,2m+2})\,.\]
Combining all these inequalities, we have
\[
b_m
\leq \dim (1-\widetilde g_3)(\mathscr{U}_{3,2m+2})
\le\dim(\mathscr{U}_{3,2m+2}/\mathscr{L}_{3,2m+2})
\le\dim(\mathsf{K}_{3,2m+2}/\mathscr{L}_{3,2m+2})=b_m.
\]
Equality throughout gives $\mathscr{U}_{3,2m+2}=\mathsf{K}_{3,2m+2}$ and $\mathsf{K}_{3,2m+2}\cap\ker (1-\widetilde g_3)=\mathscr{L}_{3,2m+2}$ for any $m\geq 0$. 
\end{enumerate}
\end{proof}

%%%%%%%%%%%%%%%%%%%%%%%%%%%%%%%%%%%%%%%%%%%
\subsection{Enriquez's generation conjecture at length three} \label{sec:generationconj}

%We recall the definition of the reduced elliptic braid Lie algebra $\hat{\mathfrak{t}}_{1,n}$ in \cite[Section 1.1]{CEE09}. Let $\hat{\mathfrak{t}}_{1,n}$ be the Lie algebra with generators $x_i, y_i (i=1, \cdots, n)$ and $t_{ij}(i \neq j \in \{1, \cdots, n\})$ with the relations
%\begin{equation}
%\begin{split}
%&\sum_i x_i = \sum_i y_i = 0, [x_i, x_j]=[y_i,y_j]=0, [x_i, y_j] = t_{ij} = t_{ji} = [x_j, y_i], \\
%&[x_i, t_{jk}] = [y_i, t_{jk}]=0, [t_{ij}, t_{ik}+t_{jk}]=0, [t_{ij},t_{kl}]=0,[x_i,y_i]=-\sum_{j \neq i} t_{ij}, \\
%&[x_i+x_j, t_{ij}]=[y_i+y_j,t_{ij}]=0,
%\end{split}
%\end{equation}
%where $i,j,k,l$ are distinct.
%%%%% For our purpose, n=3 is enough.

In this subsection, we prove Enriquez's generation conjecture \cite[Conjecture~10.1]{Enr14} at length three. The key ingredient is the identity
\begin{equation}
  \mathsf K_3\cap\ker(1-\widetilde g_3)=\mathscr L_3
\end{equation}
established in Proposition~\ref{app:algebraic} (ii). 

%The genus zero Grothendieck--Teichm\"uller Lie algebra \(\mathfrak{grt}_1\) describes the infinitesimal symmetries of the associator. 

\subsubsection{Enriquez's generation conjecture}

We recall Enriquez's generation conjecture and the relevant definitions, following the conventions of~\cite{Enr14}. Although the braid Lie algebras are defined for an arbitrary number of strands, we shall only need three and four strands in genus zero, and two and three strands in genus one. This difference reflects the fact that the free Lie algebra on two generators is naturally realized as the quotient of the genus zero braid Lie algebra on three strands by its center and as the reduced elliptic braid Lie algebra on two strands.

\begin{dfn}\label{dfntnalgebra}
Let $\mathfrak t_n$ be the infinitesimal pure braid Lie algebra on $n$ strands over $\mathbb Q$, generated by $t_{ij}=t_{ji}$ for distinct $i,j\in\{1,\ldots,n\}$, with relations
\[
[t_{ij},t_{ik}+t_{jk}]=0,\qquad [t_{ij},t_{k\ell}]=0\,,
\]
where the indices in each relation are pairwise distinct.
\end{dfn}
\begin{dfn}\label{dfnLxyalgebrad}
Let $\mathbb L(x,y)$ be the free Lie algebra over $\mathbb Q$ on $x,y$, both of degree one.
Let $\mathfrak{d}$ be the degree derivation of $\mathbb L(x,y)$, given by
$\mathfrak{d}(x)=x$ and $\mathfrak{d}(y)=y$.
For $\psi\in\mathbb L(x,y)$, let $\partial_\psi$ be the unique derivation
of $\mathbb L(x,y)$ determined by
$\partial_\psi(x)=[\psi,x]$ and $\partial_\psi(y)=0$.
\end{dfn}

\begin{dfn}\label{dfnpsiIJK}
For $\psi\in\mathbb L(x,y)$, 
and pairwise disjoint nonempty sets $I,J,K\subseteq\{1,\ldots,n\}$, we denote
\[
t_{I,J}=\sum_{i\in I,\,j\in J}t_{ij},\qquad
\psi^{I,J,K}=\psi(t_{I,J},t_{J,K})\,.
\]
In the superscripts,  the notation \(12\) denotes the set \(\{1,2\}\), and similarly for others. For example,
\[
\psi^{12,3,4}=\psi(t_{13}+t_{23},t_{34})\,.
\]
\end{dfn}

\begin{dfn}\label{dfngrtalgebra}
The graded Grothendieck--Teichm\"uller Lie algebra  $\mathfrak{grt}_1$ is defined as follows.
It consists of the elements
$\psi\in\mathbb L(x,y)$ satisfying
\[
\begin{aligned}
	\psi^{1,2,3}+\psi^{3,2,1}&&=0\in \mathfrak t_3\,,\\
\psi^{1,2,3}+\psi^{2,3,1}+\psi^{3,1,2}&&=0\in \mathfrak t_3\,,\\
	[t_{23},\psi^{1,2,3}]+[t_{13},\psi^{2,1,3}]&&=0\in \mathfrak t_3\,,\\
	\psi^{2,3,4}-\psi^{12,3,4}+\psi^{1,23,4}
	-\psi^{1,2,34}+\psi^{1,2,3}&&=0\in \mathfrak t_{4}\,.
\end{aligned}
\]
The Lie bracket on $\mathfrak{grt}_1$ is
\begin{equation}\label{eqnLiebracketongrt}
\{\psi,\phi\}
=[\psi,\phi]+\partial_\phi(\psi)-\partial_\psi(\phi)\,,\quad 
\psi,\phi\in \mathfrak{grt}_1\,.
\end{equation}
Define the full Lie algebra $\mathfrak{grt}$ to be
\begin{equation}
\mathfrak{grt}=\mathfrak{grt}_1\rtimes\mathbb Q e\,,
\qquad [e,\psi]=-\mathfrak{d}(\psi)\,.
\end{equation}
\end{dfn}

In~\cite{Enr14}, Enriquez defined an elliptic analogue
$\mathfrak{grt}_{\mathrm{ell},1}$ of the graded
Grothendieck--Teichm\"uller Lie algebra $\mathfrak{grt}_1$.
Its definition uses the reduced elliptic braid
Lie algebras on two and three strands defined in~\cite[Section~1.1]{CEE09}.

\begin{dfn}\label{dfnt1nalgebra}
For $n=2,3$, the Lie algebra $\overline{\mathfrak t}_{1,n}$ over $\mathbb Q$ has generators $x_i,y_i$ for $1\le i\le n$ and $t_{ij}=t_{ji}$ for distinct $i,j\in\{1,\ldots,n\}$. Its defining relations may be written as
\begin{equation}
\begin{split}
	&\sum_{i=1}^n x_i=\sum_{i=1}^n y_i=0\,, \qquad [x_i,x_j]=[y_i,y_j]=0\,,\\
	&[x_i,y_j]=t_{ij}\,~ (i\ne j)\,,\qquad [x_i,t_{jk}]=[y_i,t_{jk}]=0\,~
	(i,j,k\ \text{pairwise distinct})\,.	
\end{split}
\end{equation}
\end{dfn}
For $n=2$, the first relation gives $x_2=-x_1$ and $y_2=-y_1$. We also have $t_{12}=-[x_1,y_1]$. After these substitutions, all the relations are identities. We can therefore identify $\overline{\mathfrak t}_{1,2}$ with $\mathbb L(x,y)$, by taking $x=x_1$ and $y=y_1$.

\begin{dfn}\label{eqnDPQ}
Let the notation be as above.
\begin{enumerate}
\item[(i)] 
Let $\mathfrak d_y$ be the derivation of $\mathbb L(x,y)$
given by $\mathfrak d_y(x)=0$ and $\mathfrak d_y(y)=y$.
\item[(ii)] 
Since $\mathbb L(x,y)$ is freely generated by $x$ and $y$,
every pair $(P,Q)\in\mathbb L(x,y)^2$ determines a unique
derivation $D_{P,Q}\in\operatorname{Der}(\mathbb L(x,y))$
satisfying
\[
  D_{P,Q}(x)=P\,,\qquad D_{P,Q}(y)=Q\,.
\]
We identify $\mathbb L(x,y)^2$ with
$\operatorname{Der}(\mathbb L(x,y))$ via the linear
isomorphism $(P,Q)\mapsto D_{P,Q}$.
\end{enumerate}
\end{dfn}

\begin{dfn}\label{dfnRi}
For $R\in\mathbb L(x,y)$, write
\[
R_i=R(x_i,y_i)\in\overline{\mathfrak t}_{1,3}\,,
\qquad 1\le i\le 3\,.
\]
\end{dfn}
\begin{dfn}\label{dfngrt1algebra}
The Lie algebra $\mathfrak{grt}_{\mathrm{ell},1}$ is defined as follows.
Elements of $\mathfrak{grt}_{\mathrm{ell},1}$ consists of the triples
$(\psi,P,Q) \in\mathfrak{grt}_1\times \mathbb L(x,y)\times \mathbb L(x,y)$, satisfying the following equations.
Each of the tuples 
$(z,R)=(x,P)$ and $(z,R)=(y,Q)$ satisfies 
\[
\begin{aligned}
	R_1+R_2+R_3
	&=-[z_1, \psi(t_{12},t_{23})]-[z_2,\psi(t_{12},t_{13})]\,,\\
	[R_1,z_3]+[z_1,R_3]
	&=[z_1,[z_3, \psi(t_{12},t_{23})]]\,.
\end{aligned}
\]
They also satisfy the mixed equation
\[
[P_1,y_2]+[x_1,Q_2]
=[y_2,[x_1,\psi(t_{12},t_{23})]]-[x_1,[y_2,\psi(t_{12},t_{13}]]\,.
\]
The bracket on
$\mathfrak{grt}_{\mathrm{ell},1}$ is (recall \eqref{eqnLiebracketongrt})
\begin{equation}
[(\psi,P,Q),(\phi, P',Q')]
=\bigl(\{\psi,\phi\},\,D_{P',Q'}\circ D_{P,Q}-D_{P,Q}\circ  D_{P',Q'}\bigr)\,,
\end{equation}
where again we identify $D_{P',Q'}\circ D_{P,Q}-D_{P,Q}\circ  D_{P',Q'}$ with the pair consisting of its evaluations on $x,y$.
%Thus the bracket on the derivation component is the opposite of the usual commutator.
Define the full elliptic Lie algebra $\mathfrak{grt}_{\mathrm{ell}}$ to be the semidirect product
\begin{equation}
\mathfrak{grt}_{\mathrm{ell}}
=\mathfrak{grt}_{\mathrm{ell},1}\rtimes\mathbb Q e_{22}\,,
\end{equation}
where the action of $e_{22}$ on $\mathfrak{grt}_{\mathrm{ell},1}$ is defined via
\begin{equation}
[e_{22},(\psi,P,Q)]
=\bigl(-\mathfrak{d}(\psi),-\mathfrak{d}_y(P),Q-\mathfrak{d}_y(Q)\bigr)\,.
\end{equation}
\end{dfn}

One has the following projection from the genus one algebra $\mathfrak{grt}_{\mathrm{ell}}$ to the genus zero algebra $\mathfrak{grt}$.
\begin{dfn}\label{dfnEnriquezkernel}
Define the Lie algebra homomorphism
\begin{equation}
\pi\colon\mathfrak{grt}_{\mathrm{ell}}\longrightarrow
\mathfrak{grt}\,,\qquad
(\psi,P,Q)+c e_{22}\longmapsto\psi+c e\,.
\end{equation}
Since $\mathfrak{grt}_1\oplus\mathbb Q e$ is a direct sum of vector spaces, $(\psi,P,Q)+c e_{22}$ belongs to $\ker\pi$ if and only if $\psi=0$ and $c=0$. Define Enriquez's kernel as
\begin{equation}
\mathfrak r_{\mathrm{ell}}^{\mathrm{gr}}
:=\ker\pi
=\bigl\{(0,P,Q)\in\mathfrak{grt}_{\mathrm{ell},1}\bigr\}\,.
\end{equation}
\end{dfn}

We recall the following result essentially due to Enriquez, which is the infinitesimal form of his characterization
of the group kernel in the proof of \cite[Proposition~5.13, p.~533]{Enr14}. Note that the corresponding Lie algebra equations are already given in \cite[p.~536]{Enr14}.

\begin{prop}\label{Enriquezkernel}
Let $D=D_{P,Q}\in\operatorname{Der}(\mathbb L(x,y))$.
Then $(0,P,Q)\in\mathfrak r_{\mathrm{ell}}^{\mathrm{gr}}$
if and only if there exists a unique derivation
$\widetilde D\in\operatorname{Der}(\overline{\mathfrak t}_{1,3})$
satisfying
\[
\begin{aligned}
  \widetilde D(x_i)&=P(x_i,y_i) &&(1\le i\le3)\,,\\
  \widetilde D(y_i)&=Q(x_i,y_i) &&(1\le i\le3)\,,\\
  \widetilde D(t_{ij})&=0 &&(1\le i<j\le3)\,.
\end{aligned}
\]
The derivations $D$ satisfying these conditions form a Lie subalgebra
$\mathfrak k_{\mathrm{ell}}\subseteq\operatorname{Der}(\mathbb L(x,y))$
under the usual commutator, and the map
\begin{equation}
  \iota\colon\mathfrak k_{\mathrm{ell}}
  \longrightarrow\mathfrak r_{\mathrm{ell}}^{\mathrm{gr}},
  \qquad D_{P,Q}\longmapsto(0,-P,-Q)\,,
\end{equation}
is an isomorphism of Lie algebras.
\end{prop}

\begin{dfn}
	Let $e_+$ be the derivation of $\mathbb L(x,y)$ defined by
	$e_+(x)=0$ and $e_+(y)=x$, and put $h=[e_+,\varepsilon_0]$.
	Let $\mathfrak b_3$ be the Lie subalgebra of $\operatorname{Der}(\mathbb L(x,y))$ generated by
	$e_+,\varepsilon_0$ and $\varepsilon_k, k\geq 2$.
\end{dfn}

\begin{rem}
	Note that $e_+,\varepsilon_0,h$ span a copy of $\mathfrak{sl}_2$. Moreover, one has as vector spaces 
	\begin{equation}
	\mathfrak b_3=\mathfrak u\oplus\Q e_+\oplus\Q h\,.
	\end{equation}
	Indeed, $[h,\varepsilon_k]=(k-2)\varepsilon_k$ for even $k\ge0$,
	and $[e_+,\varepsilon_k]=0$ for even $k\ge2$ by the defining
	formulas for $\varepsilon_k$ in \eqref{app:epsilon}. It follows from the Jacobi identity that the bracket operation is closed. The sum is direct since every homogeneous component of $\mathfrak u$ raises the $y$ degree, whereas $e_+$ lowers it by one and $h$ preserves it.
\end{rem}

	Under the identification $\iota(D)=(0,-D(x),-D(y))$ in Proposition~\ref{Enriquezkernel}, it is shown in Enriquez~\cite[Section~5.7]{Enr14} that
	\begin{equation}\label{eq:enriquez-inclusion}
		\iota(\mathfrak b_3)\subseteq\mathfrak r_{\mathrm{ell}}^{\mathrm{gr}}\,.
	\end{equation}
The following conjecture is proposed by Enriquez in~\cite[Conjecture~10.1]{Enr14}.
\begin{conjecture}[Enriquez's Generation Conjecture]
One has
\begin{equation}
\iota(\mathfrak b_3) = \mathfrak r_{\mathrm{ell}}^{\mathrm{gr}}\,.
\end{equation}
\end{conjecture}

For simplicity, we omit the notation for $\iota$ in the rest of the paper.

\subsubsection{Fay-shuffle space and Enriquez's kernel}

In this part, we prove that Enriquez's kernel $\mathfrak r_{\mathrm{ell}}^{\mathrm{gr}}$ in bidegree $(N,d-1), N\geq 1$ is contained in the Fay-shuffle space.  By Proposition~\ref{Enriquezkernel}, we may regard elements of $\mathfrak r_{\mathrm{ell}}^{\mathrm{gr}}$ as derivations of $\mathbb L(x,y)$.  The desired inclusion will then be induced by the evaluation of the derivation at $x$.

Recall from Definition \ref{dfnderivationbigrading} that $\operatorname{Der}_{c,d}(\mathbb L(x,y))$ is bigraded by $(\deg_{y},\deg_{x})$. 
The same convention also applies to other subspaces of $\operatorname{Der}(\mathbb{L}(x,y))$, such as $\mathfrak r_{\mathrm{ell}}^{\mathrm{gr}}$. In the following, we let $(\mathfrak r_{\mathrm{ell}}^{\mathrm{gr}})_{c,d} = \mathfrak r_{\mathrm{ell}}^{\mathrm{gr}} \cap  \operatorname{Der}_{c,d}(\mathbb{L}(x,y))$.

%The main point is to recover the $N+1$ terms of the Fay relation from the three strand identity. Forgetting the third strand sends the three pairs $(x_i,y_i)$ to $(x,y)$, $(-x,-y)$, and $(0,0)$. Thus the hypothesis $\sum^3_{i=1} P(x_i, y_i) = 0$ gives $P(-x,-y)=-P(x,y)$. Since $x_3=-x_1-x_2$ and $y_3=-y_1-y_2$, the three-strand identity becomes
%\begin{equation}\label{enr:strand-additivity}
%  P(x_1+x_2,y_1+y_2)=P(x_1,y_1)+P(x_2,y_2).
%\end{equation}
%We shall evaluate this identity so that the two terms on the right give the two end insertions in the Fay relation. The following lemma constructs the required evaluation.

\begin{dfn}
For $N\ge2$, we let $\mathcal A_N$ be the skew group algebra
\begin{equation}
  \mathcal A_N
  =\bigoplus_{\sigma\in\mathfrak S_{N+1}}\Q(z_0,\ldots,z_N)\,\sigma,
\end{equation}
with multiplication
\begin{equation}
  (a\sigma)(b\rho)=a\,\sigma(b)\,(\sigma\rho)\,,
  \qquad
  a,b\in\Q(z_0,\ldots,z_N)\,,
        \sigma,\rho\in\mathfrak S_{N+1}\,.
\end{equation}
We equip $\mathcal A_N$ as a Lie algebra over $\Q$, with bracket $[U,V]=UV-VU$.
\end{dfn}

Hereafter, we let $x_i,y_i$ denote the generators of $\overline{\mathfrak t}_{1,3}$ attached to the strands $i, 1\leq i \leq 3$. For $P\in\mathbb L(x,y)$, we let $P(x_i,y_i)$ for the image of $P$ under the Lie algebra homomorphism $x\mapsto x_i$, $y\mapsto y_i$ as in Definition \ref{dfnRi}.  
\begin{dfn}
    For $i\ne j$, put $z_{ij}=z_i-z_j$ and $s_{ij}=(i\,j)$. Set
\begin{equation}
  \xi_i=z_i-\frac{1}{N+1}\sum_{j=0}^N z_j,\qquad
  \eta_i=\sum_{j\ne i}z_{ij}^{-1}s_{ij}\,.
\end{equation}
For $I\subseteq\{0,\ldots,N\}$, write $\xi_I=\sum_{i\in I}\xi_i$ and $\eta_I=\sum_{i\in I}\eta_i$.
\end{dfn}

\begin{lem}\label{enr:strand-evaluation}
Let the notation be as above.
\begin{enumerate}[(i).]
    \item 
Let $I_1=\{0\}$, $I_2=\{1\}$, and $I_3=\{2,\ldots,N\}$. Then the map
\begin{equation}
  x_a\longmapsto\xi_{I_a}\,,\qquad
  y_a\longmapsto\eta_{I_a}\,,\qquad
  t_{ab}\longmapsto-\sum_{i\in I_a,\,j\in I_b}s_{ij}\,,
  \quad(a\ne b \in \{1,2,3\})
\end{equation}
defines a Lie algebra homomorphism $\overline{\mathfrak t}_{1,3}\longrightarrow\mathcal A_N$.
\item 
Moreover, for every $I\subseteq\{0,\ldots,N\}$ and $m\ge0$, one has 
\begin{equation}\label{enr:evaluate-Xm}
  (\operatorname{ad}_{\xi_I})^m\eta_I
  =\sum_{i\in I,\,j\notin I}z_{ij}^{\,m-1}s_{ij}\,.
\end{equation}
\end{enumerate}
\end{lem}

\begin{proof}
\begin{enumerate}[(i).]
    \item 
By construction, one has $\sum_i\xi_i=0$. Write $A_{ij}=z_{ij}^{-1}s_{ij}$. Then $A_{ji}=-A_{ij}$ yields $\sum_i\eta_i=0$. The quantities $\xi_i,i=1,2\cdots, N$ also commute. Since \(s_{ij}z_i=z_j s_{ij}\), one has
\begin{equation}
[z_i, \eta_j] = \begin{cases}
\left[z_i,\frac{1}{z_j-z_i}s_{ij}\right] =\frac{z_i-z_j}{z_j-z_i}s_{ij} =-s_{ij}\,, & i \neq j\,, \\
-\sum_{j\ne i}[z_i,\eta_j]=\sum_{j\neq i} s_{ij}\,, & i=j\,.
\end{cases}    
\end{equation}
Then $[\sum_{i=0}^N z_i, \eta_j] = 0$ and hence $[\xi_i,\eta_j]=-s_{ij}$ if $i \neq j$.

Next we check that $\eta_i,i=1,2\cdots, N$ commute. Note that terms corresponding to disjoint pairs commute and $[A_{ij},A_{ji}]=0$. For each $k\notin\{i,j\}$, the remaining terms in $[\eta_i,\eta_j]$ that involve $k$ are
\[
  [A_{ij},A_{jk}]+[A_{ij},A_{ik}]+[A_{ik},A_{jk}]
  \quad =
  \left(
    \frac{1}{z_{ij}z_{ik}}+\frac{1}{z_{jk}z_{ik}}
    -\frac{1}{z_{ij}z_{jk}}
  \right)\bigl((i\,j\,k)-(i\,k\,j)\bigr)=0\,,
\]
where the last equality follows from $z_{ik}=z_{ij}+z_{jk}$. Thus $[\eta_i,\eta_j]=0$.

We now check the relations for the three blocks
$I_1=\{0\}$, $I_2=\{1\}$, and $I_3=\{2,\ldots,N\}$.
Since these blocks partition $\{0,\ldots,N\}$, we have
\[
  \sum_{a=1}^3\xi_{I_a}=\sum_{i=0}^N\xi_i=0\,,
  \qquad
  \sum_{a=1}^3\eta_{I_a}=\sum_{i=0}^N\eta_i=0\,.
\]
Also, $[\xi_{I_a},\xi_{I_b}]=[\eta_{I_a},\eta_{I_b}]=0$ by
bilinearity, since both the $\xi_i$'s commute and the
$\eta_i$'s commute. For $a\ne b$, the blocks
$I_a$ and $I_b$ are disjoint, so the relation
$[\xi_i,\eta_j]=-s_{ij}$ applies to every term in the sum
\[
  [\xi_{I_a},\eta_{I_b}]
  =\sum_{i\in I_a,\,j\in I_b}[\xi_i,\eta_j]
  =-\sum_{i\in I_a,\,j\in I_b}s_{ij}\,.
\]
This is the prescribed image of $t_{ab}$. It is also the image
of $t_{ba}$ since $s_{ji}=s_{ij}$.

It remains to check $[x_c,t_{ab}]=[y_c,t_{ab}]=0$ for distinct $a,b,c$. Fix $i\in I_a$, $j\in I_b$, and $k\in I_c$. The transposition $s_{ij}$ fixes $\xi_k$, since it fixes both $z_k$ and $\sum_{\ell=0}^N z_\ell$. To see that it commutes with $\eta_k$, write $\eta_k=\sum_{\ell\ne k}A_{k\ell}$. Conjugation by $s_{ij}$ interchanges $A_{ki}$ and $A_{kj}$ and fixes all other summands. Hence
\[
  s_{ij}\xi_k s_{ij}^{-1}=\xi_k\,,\qquad
  s_{ij}\eta_k s_{ij}^{-1}=\eta_k\,.
\]
Thus each transposition in the image of $t_{ab}$ commutes with every summand of $\xi_{I_c}$ and $\eta_{I_c}$. This proves the remaining relations and establishes the homomorphism.
\item 
We finally prove \eqref{enr:evaluate-Xm}. For any
$I\subseteq\{0,\ldots,N\}$, expand $\eta_I$ as
\[
  \eta_I
  =\sum_{\substack{i,j\in I\\i<j}}(A_{ij}+A_{ji})
   +\sum_{i\in I,\,j\notin I}A_{ij}
  =\sum_{i\in I,\,j\notin I}z_{ij}^{-1}s_{ij}\,,
\]
where the first sum vanishes because $A_{ji}=-A_{ij}$. This is
\eqref{enr:evaluate-Xm} for $m=0$.

Fix $i\in I$ and $j\notin I$. In the sum $\xi_I=\sum_{k\in I}\xi_k$, the transposition $s_{ij}$ replaces $\xi_i$ by $\xi_j$ and fixes every other summand. Consequently,
\[
  \xi_I-s_{ij}(\xi_I)=\xi_i-\xi_j=z_{ij}\,.
\]
For any rational function $a$, the multiplication rule in $\mathcal A_N$ now implies that
\[
  [\xi_I,a s_{ij}]
  =a\bigl(\xi_I-s_{ij}(\xi_I)\bigr)s_{ij}
  =a z_{ij}s_{ij}\,.
\]
Starting with $a=z_{ij}^{-1}$, each application of $\operatorname{ad}_{\xi_I}$ raises the exponent of $z_{ij}$ by one. After the $m$-th iteration of $\operatorname{ad}_{\xi_I}$, summing over the same pairs yields, as desired,
\[
  (\operatorname{ad}_{\xi_I})^m\eta_I
  =\sum_{i\in I,\,j\notin I}z_{ij}^{\,m-1}s_{ij}\,.
\]
\end{enumerate}
\end{proof}

\begin{prop}\label{enr:fay}
Let $N\ge1$ and $d\ge0$, and let $D$ be a derivation of
$\mathbb L(x,y)$ of bidegree $(N,d-1)$. 
\begin{enumerate}[(i).]
    \item 
There exists a unique $f\in\Q[t_1,\ldots,t_N]_d$ such that
$\Phi_N(f)=Dx$.  Moreover, this polynomial satisfies the linearized shuffle
relations.
\item If $D([x,y])=0$, then the unique function $f$ satisfies $\widetilde g_N f=f$, where
$\widetilde g_N=(1\ 2\ \cdots\ N+1)$. Equivalently,
\begin{equation}
  f(t_1,\ldots,t_N)
  =f(t_2,\ldots,t_N,-t_1-\cdots-t_N)\,.
\end{equation}
\item If $\sum_{i=1}^3 P(x_i,y_i)=0\in \overline{\mathfrak t}_{1,3}$, then $f$ satisfies the linearized
Fay relation and belongs to $K_{N,d}$. Moreover, $f=0$ unless
$d\equiv N-1\pmod 2$.
In particular, evaluation at $x$ induces an injective linear map
\begin{equation}
  (\mathfrak r_{\mathrm{ell}}^{\mathrm{gr}})_{N,d-1}
  \longrightarrow \mathsf{K}_{N,d}\cap\ker(1-\widetilde g_N)\,,
  \qquad D\longmapsto\Phi_N^{-1}(Dx)\,.
\end{equation}
\end{enumerate}
\end{prop}

\begin{proof}
\begin{enumerate}[(i).]
    \item 
Put $P=Dx, Q=Dy$. The bidegree shift shows $P\in\mathbb L_{N,d}$ and $Q\in\mathbb L_{N+1,d-1}$, with $Q=0$ if $d=0$. Recall that $X_m=\operatorname{ad}_x^m(y)$. The Lie subalgebra generated by the $X_m$ is the ideal generated by $y$. In particular, $P$ is a Lie polynomial of length $N$ in the $X_j$, and its words $X_{a_1}\cdots X_{a_N}$ satisfy $a_1+\cdots+a_N=d$. Hence $\Phi^{-1}_N(P)$ satisfies the linearized shuffle relation by  (\ref{eqnlinearizedshufflerelation}). %Subsection~\ref{sec:derivations}.

\item 
This is the generalization of (\ref{eqnDxy=0relationN=3}) for any length. Set $Q=\Phi_{N+1}(g)$, taking $g=0$ if $d=0$. Since $y=X_0$, the polynomials corresponding to $Py$ and $yP$ are $f(t_1,\ldots,t_N)$ and $f(t_2,\ldots,t_{N+1})$, respectively. Moreover from (\ref{eqnactionofadxonpolynomials}), one has
\[
\Phi_{N+1}^{-1}([x,Q])=(t_1+\cdots+t_{N+1})g(t_1,\ldots,t_{N+1}).
\]
Consequently, $D([x,y])=[P,y]+[x,Q]=0$ gives
\[
f(t_1,\ldots,t_N)-f(t_2,\ldots,t_{N+1})=-(t_1+\cdots+t_{N+1})g(t_1,\ldots,t_{N+1})\,.
\]
Setting $t_{N+1}=-t_1-\cdots-t_N$ proves (i). 

\item 
We may assume that $P\ne0$. Forgetting the third strand sends
the three pairs $(x_i,y_i)$ to $(x,y)$, $(-x,-y)$ and $(0,0)$,
respectively. Applying this homomorphism to the hypothesis
$\sum_{i=1}^3 P(x_i,y_i)=0$ gives $P(x,y)+P(-x,-y)=0.$
Since $P$ has $x$ degree $d$ and $y$ degree $N$, we have
$P(-x,-y)=(-1)^{d+N}P(x,y)$. Hence $d\equiv N-1\pmod2$.

Under the identification $\Phi_N$, the permutation
$t_i\mapsto t_{N+1-i}$ corresponds to reversing the order
of the letters in each word. Since $P$ is a Lie polynomial
of length $N$ in the letters $X_j$, reversal acts on $P$
by $(-1)^{N-1}$, as explained in Section~\ref{sec:derivations}.
Thus
\[
  f(t_N,\ldots,t_1)=(-1)^{N-1}f(t_1,\ldots,t_N)\,.
\]
By homogeneity and the parity of $d$, we obtain
\[
  f(-t_N,\ldots,-t_1)
  =(-1)^{d+N-1}f(t_1,\ldots,t_N)
  =f(t_1,\ldots,t_N)\,.
\]
This proves the reflection relation.

It remains to prove the linearized Fay relation. Put
\begin{equation}
B=f/(t_1\cdots t_N)\,.
\end{equation}
If $N=1$, then $d$ is even and
$B(t)=ct^{d-1}$ for some $c\in\Q$. Hence $B(t)+B(-t)=0$.
Suppose that $N\ge2$. For an ordering $(a_0,\ldots,a_N)$ of
$0,\ldots,N$, write
\begin{equation}
  B[a_0,\ldots,a_N]
  =B(z_{a_0}-z_{a_1},\ldots,z_{a_{N-1}}-z_{a_N})\,.
\end{equation}
We must show that the sum over all insertions of $0$ into
$(1,\ldots,N)$ vanishes.

Put $P_I=P(\xi_I,\eta_I)$. Under the assumption, one has:
\begin{equation}\label{enr:strand-additivity}
P(x_1+x_2,y_1+y_2)= P(-x_3, -y_3) = -P(x_3, y_3) = P(x_1,y_1)+P(x_2,y_2)\,.
\end{equation}
Then applying Lemma~\ref{enr:strand-evaluation} to it yields
\begin{equation}\label{enr:add}
  P_{\{0,1\}}=P_{\{0\}}+P_{\{1\}}\,,
\end{equation}
which holds in $\mathcal A_N$. Compare the coefficients of the cycle $\pi=(0\,N\,N-1\,\cdots\,1)$ on both sides of (\ref{enr:add}). In fact, we would show that the right hand side gives the two end insertions of $0$ into $(1,\ldots,N)$ and that the left hand side gives the negative of the sum over the interior insertions. 

Write $P=\Phi_N(f)$ in the form
\[
  P=\sum_{\mathrm{m}}c_{\mathrm{m}}X_{m_1}\cdots X_{m_N}\,,
  \qquad
  f=\sum_{\mathrm{m}}c_{\mathrm{m}}t_1^{m_1}\cdots t_N^{m_N}\,,
\]
where the sum is over $\mathrm{m}=(m_1,\ldots,m_N)$ with $m_1+\cdots+m_N=d$. By \eqref{enr:evaluate-Xm}, evaluating one word at $(\xi_I,\eta_I)$ gives the product
\[
  \prod_{r=1}^N
  \left(\sum_{i\in I,\,j\notin I}z_{ij}^{\,m_r-1}s_{ij}\right)\,,
\]
with the factors in the displayed order. Choose one transposition $s_{i_rj_r}$ from each factor. Let $\sigma_0=\mathrm{id}$ and $\sigma_r=s_{i_1j_1}\cdots s_{i_rj_r}$. By the multiplication rule in $\mathcal A_N$, the resulting term is
\[
  u_1^{m_1-1}\cdots u_N^{m_N-1}\sigma_N\,,
  \qquad
  u_r=\sigma_{r-1}(z_{i_rj_r})
     =z_{\sigma_{r-1}(i_r)}-z_{\sigma_{r-1}(j_r)}\,.
\]
For this fixed sequence of transpositions, summing over the words of $P$ gives
\[
  \sum_{\mathrm{m}}c_{\mathrm{m}}
       u_1^{m_1-1}\cdots u_N^{m_N-1}
  =\frac{f(u_1,\ldots,u_N)}{u_1\cdots u_N}
  =B(u_1,\ldots,u_N).
\]
Thus $[\pi]P_I$ is the sum of $B(u_1,\ldots,u_N)$ over precisely those sequences for which $\sigma_N=\pi$.

For $I=\{0\}$, every transposition has the form $s_{0j}$. To obtain $\pi$, each of $1,\ldots,N$ must occur, since $\pi$ moves every index. There are exactly $N$ factors, so each index occurs once. Their order is determined by the identity
\[
  (0\,a_1)(0\,a_2)\cdots(0\,a_N)
  =(0\,a_N\,a_{N-1}\,\cdots\,a_1)\,.
\]
Since $\pi=(0\,N\,N-1\,\cdots\,1)$, its unique factorization of this form is $s_{01}s_{02}\cdots s_{0N}$. Before the $r$th factor $s_{0r}$, the preceding product sends $0$ to $r-1$ and fixes $r$. Hence $u_r=z_{r-1}-z_r$, and therefore
\[
  {}[\pi]P_{\{0\}}=B[0,1,\ldots,N]\,.
\]
Adding $1$ to every index modulo $N+1$ leaves the cycle $\pi$ unchanged and replaces the list $(0,1,\ldots,N)$ by $(1,2,\ldots,N,0)$. Consequently,
\[
  {}[\pi]P_{\{1\}}=B[1,2,\ldots,N,0]\,.
\]

For $I=\{0,1\}$, every transposition has the form $s_{0j}$ or $s_{1j}$ with $2\le j\le N$. Each of the $N-1$ indices $2,\ldots,N$ must occur at least once. Since there are $N$ factors, exactly one index $k$ occurs twice, and each other index occurs once. The two factors involving $k$ must be $s_{0k}$ and $s_{1k}$. Indeed, if no index were paired with both $0$ and $1$, the factors would preserve two disjoint sets, one containing $0$ and the other containing $1$. Their product could not be the full cycle $\pi$.

Fix such a $k$. We consider any factorization of $\pi$ contributes to $[\pi]P_{\{0,1\}}$ and write is as $\pi=L\,s_{1j}\,R$, where $s_{1j}$ is the rightmost factor involving $1$. Every factor of $R$ fixes $1$, so
\[
  \pi(1)=L\bigl(s_{1j}(R(1))\bigr)=L(j)\,.
\]
If $j\ne k$, then $j$ occurs only once in the entire factorization, namely in $s_{1j}$. Every factor of $L$ therefore fixes $j$, giving $\pi(1)=j$. Since $\pi(1)=0$ and $j\ge2$, this is impossible. Thus $j=k$, and the rightmost factor involving $1$ is $s_{1k}$.

After $s_{1k}$ sends $1$ to $k$, the only other factor that can change $k$ is $s_{0k}$. Since the final value must be $0$, $s_{0k}$ must lie to the left of $s_{1k}$, where it sends $k$ to $0$. No factor further to the left can involve $0$. Indeed, the first such factor encountered would send $0$ to some $j\ne k$, and every remaining factor would then fix $j$. Thus, in the displayed product, $s_{0k}$ is the leftmost factor involving $0$, $s_{1k}$ is the rightmost factor involving $1$, and $s_{0k}$
occurs to the left of $s_{1k}$.

The remaining orders are now forced. Immediately after $s_{0k}$,
position $0$ holds label $k$. If $k<N$, this label must next go
to position $k+1$, whose final label is $k$. Position $0$ then
holds label $k+1$, and the same argument continues up to $N$.
At position $1$, the initial label is $1$. Each exchange with an
index $j\ne k$ replaces label $j-1$ by label $j$, since that
position $j$ is used only once. The last exchange $s_{1k}$ must
leave label $k-1$ at $k$ and bring label $0$ to $1$. We obtain
the two ordered lists
\[
\begin{array}{c|c|c}
  \text{position} & \text{transpositions in order}
                  & \text{successive labels}\\ \hline
  1 & s_{12},\ldots,s_{1k} & 1,2,\ldots,k-1,0\\
  0 & s_{0k},\ldots,s_{0N} & 0,k,k+1,\ldots,N 
\end{array}
\]

It remains to determine how these two rows may be interleaved.
The only factors in different rows that share an index are
$s_{0k}$ and $s_{1k}$. Hence every interleaving that places
$s_{0k}$ before $s_{1k}$ has the same permutation product: by
commuting disjoint transpositions, we can put the entire second
row before the first. In that order the product is
\[
  (s_{0k}\cdots s_{0N})(s_{12}\cdots s_{1k})
  =(0\,N\,\cdots\,k)(1\,k\,\cdots\,2)
  =\pi\,.
\]
This proves that every such interleaving contributes. Exactly one
shuffle is excluded. Indeed, $s_{1k}$ is the last factor of the
first row, and $s_{0k}$ is the first factor of the second row.
Thus $s_{1k}$ precedes $s_{0k}$ only when the entire first row
precedes the second.

For each contributing interleaving, the arguments $u_r$ are the successive $z$ differences in the two lists of labels, taken in that interleaved order. For example, when $N=k=3$, the two lists of differences are $(z_{12},z_{20})$ and $(z_{03})$. The two contributing orders give
\[
  B(z_{12},z_{03},z_{20})+B(z_{03},z_{12},z_{20})
  =-B(z_{12},z_{20},z_{03})
  =-B[1,2,0,3]\,,
\]
where the first equality is the linearized shuffle relation.

In general, $B$ satisfies the same shuffle relations as $f$,
because its denominator $t_1\cdots t_N$ is invariant under every
permutation of the arguments. Both rows are nonempty, so the sum
of $B$ over all shuffles of their differences is zero. The omitted
shuffle takes the differences along $(1,2,\ldots,k-1,0)$ first
and those along $(0,k,k+1,\ldots,N)$ second. Its value is
\[
  B[1,\ldots,k-1,0,k,\ldots,N]\,.
\]
The contribution for this $k$ is therefore the negative of this
term. Each contributing factorization has a unique repeated index
$k$, so summing over $k=2,\ldots,N$ gives the following
\[
  {}[\pi]P_{\{0,1\}}
  =-\sum_{k=2}^N B[1,\ldots,k-1,0,k,\ldots,N]\,.
\]

Substituting the three coefficients into \eqref{enr:add}, we obtain
\[
  B[0,1,\ldots,N]
  +\sum_{k=2}^N B[1,\ldots,k-1,0,k,\ldots,N]
  +B[1,\ldots,N,0]=0\,.
\]
Each position of $0$ in $(1,\ldots,N)$ occurs exactly once.
This is the linearized Fay relation.
Together with shuffle and
reflection, it gives $f\in \mathsf{K}_{N,d}$.

Finally, suppose $D\in (\mathfrak r_{\mathrm{ell}}^{\mathrm{gr}})_{N,d-1}$.
Its extension to $\overline{\mathfrak t}_{1,3}$ kills every $t_{ij}$.
Applying this extension to $\sum_i x_i=0$ gives the hypothesis
of~(ii). Applying it to $[x_1,y_1]=-t_{12}-t_{13}$ and then
forgetting the third strand gives $[P,y]+[x,Q]=0$, which is the
hypothesis of~(i). Thus $\Phi_N^{-1}(Dx)$ belongs to
$\mathsf{K}_{N,d}\cap\ker(1-\widetilde g_N)$. Injectivity follows from the same ideas as in Lemma~\ref{lemrelationbetweenLNUNKN}.
\end{enumerate}
\end{proof}

\subsubsection{Proof of Enriquez's generation conjecture at length three}
Combining all the previous results, we now finish the proof of generation conjecture at length three, as promised in Theorem \ref{intro:enriquez}.

\begin{thm}\label{thmEnriquezgeneration}
	For any $d\geq 0$, we have
	\begin{equation}
		(\mathfrak{b}_3)_{3,d-1} = (\mathfrak r_{\mathrm{ell}}^{\mathrm{gr}})_{3,d-1}\,.   
	\end{equation}
	Thus Enriquez's generation conjecture holds at length three.
\end{thm}

\begin{proof}
Using Enriquez's inclusion result (\ref{eq:enriquez-inclusion}), 
one has
\begin{equation}
  \mathfrak u\subseteq\mathfrak b_3
  \subseteq\mathfrak r_{\mathrm{ell}}^{\mathrm{gr}}.
\end{equation}
It therefore suffices to show that every
$D\in(\mathfrak r_{\mathrm{ell}}^{\mathrm{gr}})_{3,d-1}$
belongs to $\mathfrak u_{3,d-1}$.

Fix such a $D$ and put $f=\Phi_3^{-1}(Dx)$.
By Proposition~\ref{enr:fay}\textup{(iii)}, the map $D\mapsto f$ is injective
on $(\mathfrak r_{\mathrm{ell}}^{\mathrm{gr}})_{3,d-1}$, and
\begin{equation}
  f\in \mathsf{K}_{3,d}\cap\ker(1-\widetilde g_3)\,.
\end{equation}
If $d$ is odd, the reflection assertion of
Proposition~\ref{enr:fay}\textup{(ii)} gives $f=0$:
in length $N=3$, a nonzero $f$ requires
$d\equiv N-1\equiv0\pmod2$. Injectivity then gives $D=0$.

Suppose now that $d$ is even. Proposition~\ref{app:algebraic}\textup{(ii)},
together with the definition of $\mathsf{L}_{3}$, gives
\begin{equation}
  \mathsf{K}_{3,d}\cap\ker(1-\widetilde g_3)
  =
  \bigl\{\Phi_3^{-1}(D_0 x)\mid
          D_0\in\mathfrak u_{3,d-1}\bigr\}\,.
\end{equation}
This equality also holds for $d=0$. Since $f$ belongs to the left hand side, there exists $D_0\in\mathfrak u_{3,d-1}$ such that
\begin{equation}
  D_0 x=\Phi_3(f)=D x.
\end{equation}
Both $D$ and $D_0$ belong to
$(\mathfrak r_{\mathrm{ell}}^{\mathrm{gr}})_{3,d-1}$.
Their difference vanishes on $x$, so the injectivity in Proposition~\ref{enr:fay} (iii) gives $D-D_0=0$. Hence $D\in\mathfrak u_{3, d-1}$, proving the reverse inclusion.	
\end{proof}

\section{Length-graded pieces of eMZVs of length two and three}
\label{secdimensions}

The Fay-shuffle space $\mathsf{K}_{N}$, defined as the joint kernel of linearized shuffle and linearized Fay, can be used to give an upper bound of the dimension of the length graded $\mathrm{gr}^{L}_{N}E$. 
In general, this space places no constraint on the lower bound, see Remark \ref{remFayshuffleplacenolowerbound}.
To obtain lower bounds for the space of length graded, the extra input we need is
Enriquez differential equation (see e.g., \eqref{eqnlenththreesolution}). 

In this part, we first review how these results can be used to describe the space  $\mathrm{gr}^{L}_{N}E$ for the length two case obtained by \cite{Mat17}.
We then extend the result to the length three case.

We follow the notation in Section \ref{seclinearizationsofeqns}.
Again we suppress the notation for the vector space identification $\Phi_{N}$ in \eqref{eqnPhiNtX}. For example, we use the notation $Z_{N}$ to denote $\Phi_{N}^{-1}(Z_{N})\in \mathbb{Q}[[t_{1},\cdots, t_{N}]]$.
By working degreewise, we can pretend that $\mathbb{Q}[[t_{1},\cdots, t_{N}]]$
is a finite dimensional vector space.
Hereafter, \emph{all constructions and assertions are understood degreewise}.

\subsection{Some linear algebra facts}

We start by collecting some simple but very useful linear algebra properties.

\begin{dfn}
Equip the degree \(d\) homogeneous component of
$\mathbb{Q}[[t_{1},\cdots, t_{N}]]$
with the basis $t^{\mathrm{m}},\ell(\mathrm{m})=N$, and its dual space in $\mathbb{Q}[[t_{1},\cdots, t_{N}]]^{*}$ with the dual basis $\mathsf{I}_{\mathrm{m}},\ell(\mathrm{m})=N$. 
We adopt the convention $t^{\emptyset}=1=\mathsf{I}_{\emptyset}$.
\end{dfn}

\begin{dfn}\label{dfnevphimap}
Let $\mathrm{ev}: \mathbb{Q}[[t_{1},\cdots, t_{N}]]^{*}\rightarrow \mathrm{Co}_{N}$ 
be the linear map induced by $\mathsf{I}_{\mathrm{m}}\mapsto Z_{\mathrm{m}}$, 
and $\phi=\pi_{N}\circ \mathrm{ev}:  \mathbb{Q}[[t_{1},\cdots, t_{N}]]^{*}\rightarrow \pi_{N}(\mathrm{Co}_{N})$.
Denote the adjoint maps by $\mathrm{ev}^{*}, \phi^{*}$, respectively. 

\[
\xymatrix{
&0\ar@{->}[d]\\\
& \ker \pi_{N}\ar@{->}[d]\\
\mathbb{Q}[[t_{1},\cdots, t_{N}]]^{*} \ar@{->>}[rd]^{\phi}
\ar@{->>}[r]^{\mathrm{ev}} 
&\mathrm{Co}_{N} \ar@{->}[d]^{\pi_{N}}\\
&\pi_{N}(\mathrm{Co}_{N})\ar@{->}[d]\\
&0}\qquad \qquad 
\xymatrix{
0\ar@{->}[d]&\\\
 (\pi_{N}(\mathrm{Co}_{N}))^{*}\ar@{->}[d]^{\pi_{N}^{*}}\ar@{^{(}->}[dr]^{\phi^{*}}\\
\mathrm{Co}_{N}^{*} \ar@{^{(}->}[r]^{\mathrm{ev}^{*}}
\ar@{->}[d]  &\mathbb{Q}[[t_{1},\cdots, t_{N}]]&\\
(\ker \pi_{N})^{*} \ar@{->}[d]&\\
0&}
\]
\end{dfn}

Concretely, the map $\mathrm{ev}$ is the evaluation map induced by $Z_{N}=\sum_{\mathrm{m}:\ell(\mathrm{m})=N}Z_{\mathrm{m}}t^{\mathrm{m}}$ given by $ \alpha\mapsto  \alpha(Z_{N})$. 
Clearly, the maps $\mathrm{ev}$ and $\phi$ are surjective.
The dual map $\mathrm{ev}^{*}$ is then $\lambda\mapsto \lambda(Z_{N})$ and is injective. 
By construction, the space $\ker \phi$ is the space of linear relations satisfied by elements in $\pi_{N}(\mathrm{Co}_{N})$.

  Denote the linearized shuffle and Fay operators in $\mathbb{Q}[[t_{1},\cdots, t_{N}]]^{*}$ (transported from those on $E$) by $O_{N}$ collectively.
Then the Fay-shuffle space is given by 
\begin{equation}\label{eqnKNasannhilatorofFayshuffleoperators}
    \mathsf{K}_{N}=\mathrm{ann}( O_{N})\,.
\end{equation}

\begin{lem}
    \label{lemimphi*vsKN}
    Let $\mathsf{K}_{N}$ be the space of solutions annihilated by the linearized shuffle and Fay operators.
    \begin{enumerate}[(i).]
        \item 
Then the space $\im \phi^{*}=\mathrm{ann}(\ker \phi)$
satisfies  $\im \phi^{*}\subseteq \mathsf{K}_{N}$.
\item 
Furthermore, one has 
\begin{equation}\label{eqnupperboundfrominclusion}
\dim \pi_{N}(\mathrm{Co}_{N})^{*}\leq \dim \mathsf{K}_{N}\,.
\end{equation}
  \end{enumerate}
\end{lem}
\begin{proof}
    \begin{enumerate}[(i).]
        \item 
One has 
\[
\mathrm{ann}(\mathrm{id}_{\pi_{N}(\mathrm{Co}_{N})}\otimes O_{N})=\pi_{N}(\mathrm{Co}_{N})\otimes_{\mathbb{Q}} \mathrm{ann} (O_{N})=\pi_{N}(\mathrm{Co}_{N})\otimes_{\mathbb{Q}} \mathsf{K}_{N}\,.
\]
By Proposition  \ref{prolinearizationofshuffleandFay}, we have 
$
\pi_{N}(Z_{N})\in\mathrm{ann}(\mathrm{id}_{\pi_{N}(\mathrm{Co}_{N})}\otimes O_{N})\,,
$
and thus 
$\pi_{N}(Z_{N})\in \pi_{N}(\mathrm{Co}_{N})\otimes_{\mathbb{Q}} \mathsf{K}_{N}$.
This induces the $\mathbb{Q}$-linear map  
\begin{equation}\label{eqnmaponKNbydiagonal}
\phi^{*}: (\pi_{N}(\mathrm{Co}_{N}))^{*}\rightarrow \mathsf{K}_{N}\,,
\quad 
\lambda\mapsto \lambda(\pi_{N}(Z_{N}))\,.
\end{equation}
%It is injective since coefficients of $\pi_{N}(Z_{N})$ span the space $\pi_{N}(\mathrm{Co}_{N})$.
The desired claim now follows.
\item This follows from the fact that $\phi^{*}$ is injective and (i).
\end{enumerate}
\end{proof}

\begin{lem}\label{lemexhaustcondition}
Let the notation be as above. All of the following statements are equivalent.
\begin{enumerate}[(i).]
\item 
   The strict equality in \eqref{eqnupperboundfrominclusion}
holds, that is, $\dim \pi_{N}(\mathrm{Co}_{N})^{*}= \dim \mathsf{K}_{N}$.

\item The map $\phi^{*}$ is an isomorphism onto $\mathsf{K}_{N}$, that is,
one has $\pi_{N}(\mathrm{Co}_{N})^{*}= \mathsf{K}_{N}$.
\item The linearized shuffle and Fay relations
exhaust all rational linear relations\footnote{The relation \eqref{eqnKNasannhilatorofFayshuffleoperators} is equivalent to $O_{N}=\mathrm{ann}( \mathsf{K}_{N})$ and  
gives $O_{N}=\mathrm{ann}( \mathsf{K}_{N})\subseteq \ker \phi$.
The exhaust condition means $\ker \phi\subseteq O_{N}=\mathrm{ann}(\mathsf{K}_{N})$.}, that is, $\ker \phi=\mathrm{ann}(\mathsf{K}_{N})$.
\item 
The relation $\mathrm{ev}(\alpha)=\alpha(Z_{N})\in \ker \pi_{N}$ holds
iff $\alpha|_{\mathsf{K}_{N}}=0$.
\item 
A linear functional $\lambda\in \mathrm{Co}_{N}^{*}$ vanishes on  $\ker\pi_{N}$ exactly when
$\mathrm{ev}^{*}(\lambda)=\lambda(Z_{N})\in \mathsf{K}_{N}$.

\end{enumerate}
\end{lem}
\begin{proof}
By the construction in Definition \ref{dfnevphimap}, we have 
\begin{equation}
\mathbb{Q}[[t_{1},\cdots, t_{N}]]^{*}/\ker \phi \cong \im \phi= \pi_{N}(\mathrm{Co}_{N})\,.
\end{equation}
Taking the dual, we have 
\begin{equation}\label{eqndualofphiproperty}
(\mathbb{Q}[[t_{1},\cdots, t_{N}]]^{*}/\ker \phi)^{*}=\mathrm{ann}(\ker\phi)\cong \pi_{N}(\mathrm{Co}_{N})^{*}\,.
\end{equation}
From 
 \eqref{eqnmaponKNbydiagonal}, we have 
\begin{equation}\label{eqnphidualproperty}
\pi_{N}(\mathrm{Co}_{N})^{*}\cong \im \phi^{*}\subseteq \mathsf{K}_{N}\,.
\end{equation}

\begin{itemize}
\item 
Both of (i), (ii) are equivalent to  $\pi_{N}(\mathrm{Co}_{N})^{*}\cong \im \phi^{*}= \mathsf{K}_{N}$ in \eqref{eqnphidualproperty}.
\item 
Since $\mathsf{K}_{N}$ is the annihilator of the linearized shuffle and Fay operators by \eqref{eqnKNasannhilatorofFayshuffleoperators}, the exhaustion condition is $\mathrm{ann}(\ker \phi)=\mathsf{K}_{N}$, and thus is indeed equivalent to $\ker \phi=\mathrm{ann}(\mathsf{K}_{N})$.
By \eqref{eqndualofphiproperty}, (iii) is then equivalent to 
$\mathsf{K}_{N}\cong \pi_{N}(\mathrm{Co}_{N})^{*}$, and thus is equivalent to  $\im \phi^{*}= \mathsf{K}_{N}$ in \eqref{eqnphidualproperty}.
\item 
Since $\phi=\pi_{N}\circ\mathrm{ev} $,
that $\mathrm{ev}(\alpha)\in  \ker \pi_{N}$ is equivalent to 
$\alpha\in \ker \phi$.
Thus the condition in (iv) is equivalent to the condition 
$
\ker \phi=\mathrm{ann}(\mathsf{K}_{N})
$ in (iii).
\item 
Dualizing the quotient sequence for $\mathrm{Co}_{N}/\ker\pi_{N}$, we see that 
\[
\im \pi_{N}^{*}=\{\lambda\in \mathrm{Co}_{N}^{*}|\lambda|_{\ker\pi_{N}}=0\}\,.
\]
Then $\phi^{*}= \mathrm{ev}^{*}\circ \pi_{N}^{*}$.
Note that both $\phi^{*}$ and $\mathrm{ev}^{*}$ are injective, thus 
$
(\mathrm{ev}^{*})^{-1}(\im \phi^{*})=\im \pi_{N}^{*}
$.
Therefore, the condition 
\[
(\mathrm{ev}^{*})^{-1}( \mathsf{K}_{N}) = \im \pi_{N}^{*}
\]
in (iv) is equivalent to the condition $\im \phi^{*}=\mathsf{K}_{N}$
by the injectivity of $\mathrm{ev}^{*}$. 
\end{itemize}
\end{proof}

Recall from \eqref{eqnlengthoneIA} that  
\begin{equation}\label{eqnL1explicitresult}
L_{1}=\mathrm{Co}_{1}=\mathbb{Q}\oplus \bigoplus_{k\geq 1}\mathbb{Q} \zeta(2k)\,.
\end{equation}
At length two, reflection and shuffle relations give
\[
Z_{k}Z_{\ell}=Z_{(k,\ell)}+Z_{(\ell,k)}=Z_{(k,\ell)}+(-1)^{k+\ell}Z_{(k,\ell)}
\,.
\]
It follows that, see~\cite[eqs.~(2.31)-(2.32)]{Mat17},
\begin{equation}\label{eqnlengthtwoIA}
{1\over 2}Z_{k}Z_{\ell}=Z_{(k,\ell)}\,,\quad \text{if}~k+\ell\in 2\mathbb{N}\,.
\end{equation}
In particular, modulo product of lower depths eMZVs, any length two iterated integral of even weight is zero, which is consistent with the fact \eqref{eqnKNdegreespliting} that nontrivial elements in $\mathsf{K}_{2}$ have odd degrees.
Combining \eqref{eqnlengthoneIA} and \eqref{eqnlengthtwoIA}, we obtain 
\begin{equation}\label{app:short}
	\mathrm{Co}_{2,d}=	\mathrm{Co}_{1,d}=\mathbb{Q}\kappa^{d}\,,\quad\text{if}~ d\in 2\mathbb{N}\,.
\end{equation}

 For the $N=2,3$ cases,
the subspaces in the projections \eqref{eqnpNoneMZVs} are particularly simple.
\begin{lem}\label{lemexplicitquotientforlinearizationsN=23}
Let the notation be as above. Then the following statements hold.
\begin{enumerate}[(i).]
        \item 
            When $N=2$, one has $P_{2,\mathrm{odd}}=L_{1,\mathrm{odd}}=0$ and 
 \begin{equation}
\mathrm{Co}_{2,\mathrm{odd}}/(\mathrm{Co}_{2,\mathrm{odd}}\cap P_{2,\mathrm{odd}} )
    \cong L_{2,\mathrm{odd}}/ L_{1,\mathrm{odd}}=L_{2,\mathrm{odd}}\,.
   \end{equation}
    \item 
        When $N=3$, one has 
  \begin{equation}
\mathrm{Co}_{3,\mathrm{even}}/(\mathrm{Co}_{3,\mathrm{even}}\cap P_{3,\mathrm{even}} )
    \cong L_{3,\mathrm{even}}/ L_{2,\mathrm{even}}\,.
  \end{equation}
\end{enumerate}
\end{lem}
\begin{proof}
\begin{enumerate}[(i).]
        \item Recall that the weight of $\zeta(2k)$, arising from $Z_{2k}$, is $2k$. See Remark \ref{remformalweightofzetaandlogvarepsilon}.
For 
$N=2$, the subspace needed for linearizations of shuffle and Fay is 
\begin{equation}\label{eqnquotientforN=2}
P_{2}=A_{2}A_{0}\mathrm{Co}_{0} +\mathrm{Co}_{1}\mathrm{Co}_{1}=\mathbb{Q}\zeta(2)+ L_{1}= \mathrm{Co}_{1}\,.
\end{equation}
It follows that from \eqref{eqnL1explicitresult}
that $\mathrm{Co}_{1,\mathrm{odd}}=0$ and thus 
$P_{2,\mathrm{odd}}=0$, giving $\mathrm{Co}_{2,\mathrm{odd}}/(\mathrm{Co}_{2,\mathrm{odd}}\cap P_{2,\mathrm{odd}})=\mathrm{Co}_{2,\mathrm{odd}}$.
On the other hand, one has $L_{1,\mathrm{odd}}=\mathrm{Co}_{1,\mathrm{odd}}=0$, thus we have also
\[
L_{2,\mathrm{odd}}/ L_{1,\mathrm{odd}}=L_{2,\mathrm{odd}} =\mathrm{Co}_{2,\mathrm{odd}}\,.
\]

\item 
For 
$N=3$, the subspace is the intersection of $L_{3}$ with 
\begin{equation}\label{eqnquotientforN=3}
P_{3}=A_{3}A_{0}\mathrm{Co}_{0} +A_{2}A_{0}\mathrm{Co}_{1} +\mathrm{Co}_{1}\mathrm{Co}_{2}
=\mathbb{Q}\zeta(3)+\zeta(2)\mathrm{Co}_{1}+\mathrm{Co}_{1}\mathrm{Co}_{2}\,.
\end{equation}
By \eqref{app:short}, 
we thus have $P_{3,\mathrm{even}}=\zeta(2)\mathrm{Co}_{1,\mathrm{even}}+\mathrm{Co}_{1,\mathrm{even}}\mathrm{Co}_{2,\mathrm{even}}=\mathbb{Q}[\kappa]$.
On the other hand,
\[
L_{3}/ L_{2}=(\mathrm{Co}_{3}+L_{2})/ L_{2}
\cong \mathrm{Co}_{3}/(\mathrm{Co}_{3}\cap  L_{2})\,.
\]
Thus $L_{3,\mathrm{even}}/ L_{2,\mathrm{even}}\cong \mathrm{Co}_{3,\mathrm{even}}/(\mathrm{Co}_{3,\mathrm{even}}\cap L_{2,\mathrm{even}})= \mathrm{Co}_{3,\mathrm{even}}/(\mathrm{Co}_{3,\mathrm{even}}\cap  \mathbb{Q}[\kappa])$ as well.
\end{enumerate}
\end{proof}

\subsection{Enriquez differential equation and iterated integrals of Eisenstein series}
\label{secEnriquezdePicarditeration}

For a positive even integer $k$, denote by 
$G_{k}$ the Eisenstein series whose constant term is $2\zeta(k)$.
We also employ the convention that $G_{0}=-1$ and $G_{k}=0$ if $k$ is a positive odd integer.
Enriquez differential equation is \cite[eqs.~(96)-(97)]{Mat20}
\begin{equation}\label{eqnDE}
\partial_{\tau}Z=\sum_{k\geq 0}c_{k}G_{k}\varepsilon_{k}(Z)\,,\quad 
c_{k}:=(k-1)/\kappa\,.
\end{equation}
Note again that 
the conventions for our KZB connection and holonomy are related to Enriquez's normalization \cite[Section 1.1]{Enr16} by the anti-podal map $S$, that is, $Z=S(\widetilde{A})$.
Note also that the quantity $A(\tau)$ in Enriquez differential equation is the holonomy along the path $[0_{+},1_{+}]$ and $\widetilde{A}(\tau)$ the one along $[0_{+},1_{-}]$.

For the purpose of this work, we need to solve \eqref{eqnDE} up to length three in $\widehat{\mathcal{U}}(\mathbb{L}(X))$.
Before proceeding, we introduce some notations.

\subsubsection{Regularized integrals of Eisenstein series}\label{app:cusp-normalization}

At the infinity cusp on $\mathbb{H}$,  let $q=e^{2\pi i \tau}$ be the local parameter.
 Brown takes the tangent vector $v=\partial/\partial q$ at $q=0$, characterized by
$dq(v)=1$, see~\cite[eq.~(2.7) and Section~4.1]{BroMMV}. Evaluation at this tangent takes the constant term in $\log q$, since $\log(dq(v))=0$. 

Along $z=iR$ the parameter $Q=e^{-2\pi R}$ is positive and $\log Q=-2\pi R$. Thus a polynomial in $\log Q$ has the same constant term when expressed in $R$. This defines the regularization associated to the tangential basepoint $v$. 

\begin{dfn}\label{dfniteratedEisensteinintegrals}
Suppose $m\geq 1$, and $(k_{1},\cdots, k_{m})$ is a sequence of nonnegative even integers.
	For $R>0$, define the iterated integral of Eisenstein series with endpoint $iR$ by
	\begin{equation}
	J_{(k_{m},\cdots, k_{1})}^R(\tau)=\int_{\tau<t_{m}<\cdots<t_{2}<t_{1}<iR}G_{k_{m}} (t_{m})\cdots G_{k_{1}} (t_{1})\,dt_{1}\cdots dt_{m}\, .
	\end{equation}
    As before, we set $J_{\emptyset}^{R}=1$. 
\end{dfn}

\begin{lem}\label{lemgrowthofintegralsofEisensteinintegrals}
 Let the notation be as above.
	Then $J_{(k_{m},\cdots, k_{1})}^R(\tau)$
	is a degree $m$ polynomial in $R$, up to an exponentially small remainder term. 
\end{lem}
\begin{proof}
For fixed $R$, path independence follows successively from holomorphy on the simply connected upper half plane and Stokes theorem. Let $a_k=2\zeta(k)$ be the Fourier constant of $G_k$ for $k\ge2$, with the convention $a_{0}=-1$.

Splitting the path at $i$ gives, for $R\ge1$,
\[
J_k^R(\tau)-iR a_k
=\int_\tau^iG_k(t)\,dt-i a_k+i\int_1^R\bigl(G_k(it)-a_k\bigr)\,dt \,.
\]
The last integrand is $\mathcal{O}(e^{-2\pi t})$ by the Fourier expansion. This gives $\partial_{R}J_{k}^{R}=i G_{k}(iR)$.
Set
\[J_k(\tau):=\int_\tau^{i\infty}(G_k(z)-a_k)\,dz-a_k\tau\,.
\]
Then we have 
\[
J_k^R(\tau)=iRa_k+J_k(\tau)+\mathcal{O}(e^{-2\pi R})\,.
\]

Now consider the double integral $J_{k,\ell}^R(\tau)$.
We shall compute $\partial_R J_{k,\ell}^R(z)$.
The upper limit in the outer integral contributes zero since  $J_\ell^R(iR)=0$. Since $\partial_R J_\ell^R(z)=iG_\ell(iR)$, differentiation under the integral gives
\[
\partial_R J_{k,\ell}^R(\tau)=iG_\ell(iR)J_k^R(\tau)
=-R a_ka_\ell+i a_\ell J_k(\tau)+\mathcal{O}((1+R)e^{-2\pi R}).
\]
The error is integrable in $R$, locally uniformly in $\tau$. Integrating in $R$ and estimating the tail gives a holomorphic function $J_{k,\ell}(\tau)$ such that
\[
J_{k,\ell}^R(\tau)=-\tfrac12R^2 a_k a_\ell+iR a_\ell J_k(\tau)
+J_{k,\ell}(\tau)+\mathcal{O}((1+R)e^{-2\pi R})\,.
\]

The statement for a general sequence $(k_{m},\cdots, k_{1})$ follows by induction and the same reasoning as above.
\end{proof}
\begin{dfn}
The regularized value of $J_{(k_{m},\cdots, k_{1})}^R(\tau)$ is defined to be the degree zero term in $R$ in Lemma \ref{lemgrowthofintegralsofEisensteinintegrals}
, and is denoted by $J_{(k_{m},\cdots, k_{1})}(\tau)$.
\end{dfn}

\begin{lem}\label{lemderivativesandintegralsofEisensteinintegrals} Let the notation be as above.
	Then when $m\geq 1$, one has $\partial_{\tau}J_{(k_{m},\cdots, k_{1})}(\tau)=-G_{k_{m}}
    J_{(k_{m-1},\cdots, k_{1})}(\tau)$.
\end{lem}
\begin{proof}
 Local uniformity on compact subset of $\mathbb H$ and Cauchy's integral formula give the same estimates for the $\tau$-derivatives of the remainders as in Lemma \ref{lemgrowthofintegralsofEisensteinintegrals}. 
 The result then follows by applying $\partial_{\tau}$ to the integral formula for $J_{(k_{m},\cdots, k_{1})}(\tau)$ given in Definition \ref{dfniteratedEisensteinintegrals}.
\end{proof}

\subsubsection{Solution up to length three}
\label{secsolutionsviadifferentialequations}

Write $Z^{[r]}$ for the length $r$ part of a series $Z$
	\begin{equation}
Z(\tau)=\sum_{k\geq 0}Z^{[k]}(\tau)\,.
	\end{equation}
By \eqref{eqnvarepsilonkactiononLN}, 
each $\varepsilon_k$ raises length by one and annihilates $1$. 
This gives 
\begin{equation}\label{eqnEnriquezeqnbylength}
	\partial_{\tau}Z^{[r]}(\tau)=\sum_{k\geq 0}c_{k}G_{k}(\tau)\varepsilon_{k}(Z^{[r-1]}(\tau))\,.
\end{equation}

\begin{dfn}\label{eqninitialvaluesZinfty}
Denote the initial values at the infinity cusp by $Z_{\infty}=\sum_{k\geq 0}Z^{[k]}_{\infty}$.
\end{dfn}
\begin{lem}\label{eqnlenthmsolution}
One has 
 \begin{equation}\label{eqnlengthmsolution}
Z^{[m]}(\tau)
	=\sum_{r=1}^{m}(-1)^{m-r}\sum_{k_{r+1},\cdots, k_{m}}
    c_{k_{m}} \cdots  c_{k_{r+1}}   J_{(k_{m},\cdots, k_{r+1})}\varepsilon_{k_{m}}\cdots \varepsilon_{k_{r+1}}(Z^{[r]}_{\infty}) 
\,.
\end{equation}
\end{lem}
\begin{proof}
This follows by induction, integration using \eqref{eqnEnriquezeqnbylength} and differentiation using Lemma \ref{lemderivativesandintegralsofEisensteinintegrals}.
\end{proof}

We now consider $Z^{[r]}$ for $r=1,2,3$, based on the results above.
By \eqref{eqnlenththreesolution} and $\varepsilon_{k}(1)=0$ for any $k\geq 0$ one sees that $\partial_{\tau}Z^{[1]}=0$. By \eqref{eqnlengthoneIA}, this gives 
\begin{equation}\label{eqnlenthonesolution}
Z^{[1]}=Z^{[1]}_{\infty}=\sum_{m\geq 0}Z_{m}X_{m}\,.
\end{equation}
When $r=2,3$, one has respectively
\begin{eqnarray} 
Z^{[2]}(\tau)&=&Z^{[2]}_{\infty}
-\sum_k c_k J_{k}(\tau)\varepsilon_k (Z_\infty^{[1]})\,,\label{eqnlenthtwosolution}\\
Z^{[3]}(\tau)
	&=&Z^{[3]}_{\infty}
	-\sum_k c_{k}J_k(\tau) \varepsilon_k (Z^{[2]}_{\infty})
	+\sum_{k,\ell}c_{k} c_{\ell}J_{k,\ell}(\tau) \varepsilon_k\varepsilon_\ell (Z^{[1]}_{\infty})\,.\label{eqnlenththreesolution}
\end{eqnarray}

We have the following result regarding the initial values.
The length one A-elliptic multiple zeta values $Z_{m}$ are zero unless $m$ is even.
The precise values are, see~\cite[Proposition~2.4 (i), eq.~(2.27)]{Mat17}, 
\begin{equation}\label{eqnlengthoneIA}Z_{0}=1\,,\quad 
Z_{m}=-2\zeta(m)=B_{m} {\kappa^{m}\over m!}\,,\quad m\in 2\mathbb{N}_{\geq 1}\,,
\end{equation}
where $B_{m}$ are the Bernoulli numbers.
In particular, they are constants in $\tau$ agreeing with $\partial_{\tau}Z^{[1]}=0$.

\begin{lem}\label{app:cusp-coefficients}
	For $0\le r\le3$ and $m_1,\ldots,m_r\ge0$, the coefficient of
	$X_{m_1}\cdots X_{m_r}$ in $Z_\infty$ belongs to
	$\kappa^{m_1+\cdots+m_r}\Q$.
\end{lem}

\begin{proof}
	The cusp formula
	\cite[eq.~(2.13)]{Mat17} gives
	\[
	\widetilde{A}_\infty=e^{-\kappa X_1/2}\Phi e^{U_0}\Phi^{-1}\,,
	\]
	where 
	\[
	U_0=-\sum_{m\ge0}\frac{B_m}{m!}\kappa^m X_m\,,
	\qquad B_1=-{1\over 2}\,,
	\]
	and $\Phi=\Phi_{\mathrm{KZ}}(U_0/\kappa,-X_1)$ is the Drinfeld KZ associator which has no linear term in $X$.
	Recall that our quantity $Z_{\infty}$ is related to 
	the quantity $	\widetilde{A}_{\infty}$ by the anti-podal map $S$.
	Since for a group-like identity $\Phi$, one has $S(\Phi)=\Phi^{-1}$.
	This gives 
		\begin{equation}
	Z_{\infty}=\Phi e^{-U_0}\Phi^{-1}  e^{\kappa X_1/2}\,.
		\end{equation}

	The coefficient of $X_m$ in either $U_0$ or $\kappa X_1$
	belongs to $\kappa^m\Q$.
	Since $\Phi$ has no linear term, conjugation by $\Phi$ leaves the
	terms of lengths one and two in $e^{-U_0}$ unchanged. In length
	three it adds $[\Phi^{[2]},-U_0]$. By~\cite[eq.~(19)]{Mat20},
	$\Phi^{[2]}$ is a rational multiple of
	$\zeta(2)[U_0/\kappa,-X_1]$.
	Since $\zeta(2)=-1/24 \kappa^2$, this is a rational multiple of
	$[U_0,\kappa X_1]$.	
	It follows that, for $1\le r\le3$, $Z_\infty^{[r]}$ is a rational
	linear combination of products of $r$ factors, each equal to $U_0$
	or $\kappa X_1$. In each product the coefficient of
	$X_{m_1}\cdots X_{m_r}$ belongs to
	$\kappa^{m_1}\cdots\kappa^{m_r}\Q=\kappa^{m_1+\cdots+m_r}\Q$.
	The empty word has coefficient $1$. This proves the claim.
\end{proof}

Let us extract coefficients of weight $d$ in $Z^{[r]},r=2,3$ from the  relations in \eqref{eqnlenthtwosolution} and \eqref{eqnlenththreesolution}.

\begin{lem}\label{lemcofficientsofJk}
Let the notation be as above.
\begin{enumerate}[(i).]
    \item 
    	Fix a positive odd weight $d$. Let $C'_{k}$ be the 
	coefficient of $J_k$ in \eqref{eqnlenthtwosolution}.
    Then its weight-$d$ component $C'_{k,d}\in \kappa^{d-k}\Phi_{2}(K_{2,d})$
    and 
 	\[
	\operatorname{span}_{\mathbb Q}
	\{\kappa^{k-d}C'_{k,d}\mid k\in 2\Z_{\ge0},\ k\le d+1\}
	=\Phi_2(\mathsf{K}_{2,d}) \,.
	\]
    \item 
	Fix a positive even weight $d$. Let  $C_{(k,\ell)}$ be the 
	coefficient of $J_{(k,\ell)}$ in \eqref{eqnlenththreesolution}.
	Then its weight-$d$ component satisfies $C_{(k,\ell),d}\in \kappa^{d-k-\ell}\Phi_{3}(K_{3,d})$ and 
	\[
	\operatorname{span}_{\mathbb Q}
	\{\kappa^{k+\ell-d}C_{(k,\ell),d}\mid k,\ell\in 2\Z_{\ge0},\ k+\ell\le d+2\}
	=\Phi_3(\mathsf{K}_{3,d})\,.
	\]
Moreover, the weight-$d$ component $C_{k,d}$ of the coefficient of $J_k$ in \eqref{eqnlenththreesolution} satisfies $C_{k,d}=-(\kappa^2/4)C_{(k,2),d}$ for every even $0\le k\le d$.
	%Moreover, the coefficient $C_{k}$ of $J_{k}$ in  
    %\eqref{eqnlenththreesolution}
    %$C_k=-(\kappa^2/4)C_{(k,2)}$ for every even $0\le k\le d$.
    \end{enumerate}
\end{lem}
\begin{proof}
\begin{enumerate}[(i).]
\item 
By \eqref{eqnlenthtwosolution}, one has $C'_{k}=-c_{k}Z_{m}\varepsilon_{k}(X_{m})$ and thus $C'_{k,d}\in \kappa^{d-k}\Phi_{2}(\mathsf{K}_{2,d})$, with
the constraints on weights given by \eqref{eqndegreeoperatoronWN}.
Since $c_{k}Z_{m}\neq 0$, the desired result then follows from Lemma \ref{app:double} immediately.
    \item 
By \eqref{eqndegreeoperatoronWN}, we have
	$	C_{(k,\ell)}=c_{k}c_{\ell} Z_{m}\,\varepsilon_k\varepsilon_\ell X_m$ and thus $C_{(k,\ell),d}\in \kappa^{d-k-\ell}\Phi_{3}(\mathsf{K}_{3,d})$.
	Since the coefficient $c_{k}c_{\ell}Z_{m}$ is nonzero,  
	the spanning assertion follows from
	Proposition~\ref{app:algebraic} (ii).
	
	Now fix even $0\le k\le d$ and put $m=d-k$. The cusp formula
	for double values~\cite[Proposition~2.2, eq.~(2.12)]{Mat17} gives
	\begin{equation}\label{app:cusp12}
		[Z_\infty^{[2]}]_{m+1}
		=-\frac{\kappa}{4}Z_{m}(X_1X_m-X_mX_1)
		=\frac{\kappa}{4}\varepsilon_2[Z_\infty^{[1]}]_m \,,
	\end{equation}
%here we have used $[F]_{m}$ to denote the degree $m$ term of a series $F$.
where $[F]_m$ denotes the weight-$m$ component of a series $F$ and we have used $\varepsilon_2=-\operatorname{ad}_{X_1}$. From \eqref{eqnlenththreesolution} we thus obtain
	\[
 C_{k,d}
 =-c_k\varepsilon_k[Z_\infty^{[2]}]_{m+1}
 =-\frac{\kappa}{4}c_k\varepsilon_k\varepsilon_2[Z_\infty^{[1]}]_m
 =-\frac{\kappa}{4c_2}C_{(k,2),d}
 =-\frac{\kappa^2}{4}C_{(k,2),d}\,.
\]
        \end{enumerate}
\end{proof}

\subsection{eMZVs of length two}
\label{secconcreteeMZVslengthtwo}

We first discuss length two eMZVs. The notations and techniques introduced here will also be used in studying length three eMZVs later.

The even part is displayed in \eqref{app:short}.
We thus only need to focus on the odd part.
In this case, we have $L_{1,d}=0 $ when $d$ is odd.
By Lemma \ref{lemexplicitquotientforlinearizationsN=23} (i), we have 
	\begin{equation}
L_{2,d} /	L_{1,d}=L_{2,d} =\mathrm{Co}_{2,d}\,,\quad \text{if}~d\in 2\mathbb{N}+1\,.
	\end{equation}
By \eqref{eqnupperboundfrominclusion} and \eqref{eqnquotientforN=2} we have the upper bound 
	\begin{equation}
\dim 	L_{2,d} /	L_{1,d}\leq \dim \mathsf{K}_{2,d}\,,\quad \text{if}~d\in 2\mathbb{N}+1\,.
	\end{equation}
This gives 
\begin{equation}\label{eqnupperboundforL2dodd}
\dim  L_{2,d} \leq \dim \mathsf{K}_{2,d}=\lfloor {d\over 3} \rfloor+1\,,\quad \text{if}~d\in 2\mathbb{N}+1\,.
\end{equation}

\begin{rem}\label{remFayshuffleplacenolowerbound}
    The Fay-shuffle space $\mathsf{K}_{2}$ obtained by linearized shuffle, reflection and Fay relations, does not imply a lower bound on the odd weight space in general.
    For example, set $W_{1}(t_{1})=Z_{1}(t_{1}), W_{2}(t_{1},t_{2})={1\over 2}Z_{1}(t_{1})Z_{1}(t_{2}) $.
    The coefficients of them lie in $\mathbb{Q}[\zeta(2)]$.
      One can check that they also satisfy the shuffle, reflection, and corrected Fay relation \eqref{eqncorrectedFayrelation}.
   All of these generating series have even weights.
In this model, the space $\mathsf{K}_{2}$ does not yield a nontrivial lower bound for the dimension of the space of length two odd weight eMZVs.
\end{rem}

For positive odd $d$, the upper-bound \eqref{eqnupperboundforL2dodd} is in fact an equality, see \cite[Theorem~3.7 (i)]{Mat17}.
An explicit set of $\mathbb{Q}$-linearly independent values, which remains $\mathbb{Q}$-linearly independent after quotiented by $L_{1,d}$,
can be taken to be (cf. Lemma \ref{app:double})
\begin{equation}\label{eqnexplicitlinearindependenttermsN=2}
Z_{(k,n_{d}-k)}\,,\quad 0\leq k\leq n_{d}:=\lfloor {d\over 3} \rfloor\,.
\end{equation}
The linear independence was proved by relating them to iterated integrals of Eisenstein series and their linear independence.

Here we give a different proof of the dimension equality.
As a consequence, we also show that all rational linear relations among length two odd weight eMZVs are obtained from linearized shuffle and Fay relations, modulo shorter lengths. 

\begin{prop}\label{proplengthtwoexactdimresult}
Let the notation be as in Lemma \ref{lemexhaustcondition}.
\begin{enumerate}[(i).]
    \item 
    One has $\dim L_{2,d}/L_{1,d}=\dim \mathsf{K}_{2,d}$ when $d$ is odd.
    \item 
    One has the isomorphism $\phi^{*}:\pi_{N}(\mathrm{Co}_{N})^{*}\xrightarrow{\cong }  \mathsf{K}_{N}$ and the relation $\mathrm{ann}(\ker \phi)=\mathsf{K}_{N}$.
    In particular, the linearized shuffle and linearized Fay relations give all rational relations among length two odd weight eMZVs. 
  \end{enumerate}
\end{prop}
\begin{proof}
\begin{enumerate}[(i).]
\item 
We use the relation 
\eqref{eqnlenthtwosolution}, which now reads
\[
Z_{2,d}(\tau)=
Z^{[2]}_{\infty,d}
+\sum_k  J_{k}(\tau) C'_{k,d}\,.
\]
By Lemma \ref{app:cusp-coefficients} and Lemma \ref{lemcofficientsofJk} (i), we have  (under the identification map $\Phi_{N}$ in \eqref{eqnPhiN}) 
\[
Z^{[2]}_{\infty,d}\in \kappa^{d}
\mathbb{Q}[[t_{1},\cdots, t_{N}]]\,,\quad C_{k,d}'\in \kappa^{d-k}
\mathbb{Q}[[t_{1},\cdots, t_{N}]]\,.
\]
We then obtain the identity 
\begin{equation}\label{eqnkappanormalizedZ2}
\kappa^{-d}Z_{2,d}(\tau)=
\kappa^{-d}Z^{[2]}_{\infty,d}
+\sum_{k}  \kappa^{-k}J_{k}(\tau)\cdot \kappa^{k-d} C'_{k,d}\in\mathcal{O}(\mathbb{H}) \otimes_{\mathbb{Q}}\mathbb{Q}[t_{1},\cdots, t_{N}]_{d}\,.
\end{equation}
The functions $\{1, \kappa^{-k}J_{k}, k\in 2\mathbb{N}\}$ are linearly independent over $\mathbb{C}$  by Corollary~2.9 in~\cite{LMS21}. The proof uses only the Fourier expansions of Eisenstein series and the infinitude of primes. 

We now show that the map $\phi$ in \eqref{eqnmaponKNbydiagonal} is surjective. 
By Lemma \ref{lemcofficientsofJk} (i), it suffices to show that for any 
$\kappa^{k-d}C'_{k,d}\in \mathsf{K}_{2,d}$, 
there exists $\lambda_{k,d}\in L_{2}^{*}$ such that 
\[
\phi(\lambda_{k,d})=
\lambda_{k,d}(Z_{2,d})=\kappa^{k-d}C'_{k,d}\,.
\]
Indeed, by \eqref{eqnkappanormalizedZ2} and the linear independence of $\{1, \kappa^{-k}J_{k}, k\in 2\mathbb{N}\}$, any element $F=\sum_{k,\ell}b_{k,\ell}Z_{(k,\ell)}\in L_{2}, b_{k,\ell}\in \mathbb{Q}$ has a unique expansion satisfying
	\begin{equation}
\kappa^{-d}F=b_{\infty}(F)+\sum_{m} \kappa^{-m}J_{m}(\tau)\cdot a_{m}(F)\in\mathcal{O}(\mathbb{H}) \otimes_{\mathbb{Q}}\mathbb{Q}[t_{1},\cdots, t_{N}]_{d}\,,
	\end{equation}
where all coefficients $b_{\infty},b_{m}(F)$ are  elements in $\mathbb{Q}[t_{1},\cdots, t_{N}]_{d}$.
We now 
construct the desired element $\lambda_{k,d}\in \mathrm{Hom}_{\mathbb{Q}}(L_{2},\mathbb{Q})$  to be the linear map $F\mapsto b_{k}(F)$.
    \item 
    This follows from the fact in Lemma \ref{lemexplicitquotientforlinearizationsN=23} that the map $\pi_{2,d}$ is the identity map when $d$ is odd, and
    Lemma \ref{lemexhaustcondition}.
      \end{enumerate}
\end{proof}

\begin{rem}\label{remlengthtwooddcompleteness}
For length two odd weight eMZVs, thanks to the property that $\mathrm{Co}_{1,\mathrm{odd}}=0$, 
we see from Lemma \ref{lemexplicitquotientforlinearizationsN=23} (i) that linearized shuffle and linearized Fay relations are actually the full 
shuffle and Fay relations.  Thus Lemma \ref{proplengthtwoexactdimresult} (ii)  actually shows that the shuffle, reflection, and Fay relations exhaust all relations among such eMZVs, see \cite[Theorem~3.7 (ii)]{Mat17}.
 \end{rem}

\subsection{eMZVs of length three}
\label{secconcreteeMZVs}

Similar to the length two case, we separate the space by even and odd weights.

\subsubsection{Even weights}

By Lemma \ref{lemexplicitquotientforlinearizationsN=23} (i), we see that the projection is $\pi_{3,d}$ is the quotient map $L_{3,d}\rightarrow L_{3,d}/L_{2,d}$ when $d$ is even.
We now have the generalization of the results in Proposition \ref{proplengthtwoexactdimresult}.

\begin{thm}\label{thmlengththreeexactdimresult}
Let the notation be as above.
\begin{enumerate}[(i).]
    \item 
    One has $\dim L_{3,d}/L_{2,d}=\dim \mathsf{K}_{3,d}$ when $d$ is even.
    \item 
    At even weights, one has the isomorphism $\phi^{*}:\pi_{N}(\mathrm{Co}_{N})^{*}\xrightarrow{\cong }  \mathsf{K}_{N}$ and $\mathrm{ann}(\ker \phi)=\mathsf{K}_{N}$.
    In particular, the linearized shuffle and Fay relations give all rational relations among length three even weight eMZVs, modulo shorter lengths.
  \end{enumerate}
\end{thm}
\begin{proof}
\begin{enumerate}[(i).]
\item 
We repeat the same reasoning as in the length $N=2$ case with odd weight $d$ case.
The upper bound again follows from \eqref{eqnmaponKNbydiagonal}.
By \eqref{eqnlenththreesolution} we have 
\begin{equation}\label{eqnkappanormalizedZ3}
\kappa^{-d}Z_{3,d}(\tau)=
\kappa^{-d}Z^{[3]}_{\infty,d}
+\sum_{k}  \kappa^{-k}J_{k}(\tau)\cdot \kappa^{k-d} C_{k,d}
+\sum_{k,\ell}  \kappa^{-k-\ell}J_{(k,\ell)}(\tau)\cdot \kappa^{k+\ell-d} C_{(k,\ell),d}
\,.
\end{equation}
By Lemma \ref{app:cusp-coefficients} and Lemma \ref{lemcofficientsofJk} (ii), we have  (under the identification map $\Phi_{N}$ in \eqref{eqnPhiN}) 
\begin{equation}\label{eqnkappanormalizedcoefficientsinZ3}
\kappa^{-d} Z^{[3]}_{\infty,d}\,,  \kappa^{k-d} C_{k,d}\,, \kappa^{k+\ell-d} C_{(k,\ell),d}\in 
\mathbb{Q}[[t_{1},\cdots, t_{N}]]\,.
\end{equation}
 To prove the surjectivity of $\phi$, we use linear functionals constructed by extracting the coefficients of $\kappa^{-k-\ell}J_{(k,\ell)}(\tau)$.
 Here the additional linear independence of 
 $\{1, \kappa^{-k}J_{k}, \kappa^{-k-\ell}J_{(k,\ell)}, k,\ell\in 2\mathbb{N}\}$ follows from Corollary~2.9 in~\cite{LMS21}. 
 Note that the linear functional extracting the coefficients of $\kappa^{-k}J_{k}(\tau)$ are not needed, due to the relation $C_k=-(\kappa^2/4)C_{k,2}$ in Lemma \ref{lemcofficientsofJk} (ii).
 
\item 
    This follows from the fact in Lemma \ref{lemexplicitquotientforlinearizationsN=23} that the map $\pi_{3,d}$ is the projection $L_{3,d}
    \rightarrow L_{3,d}/L_{2,d}$ when $d$ is even, and
    Lemma \ref{lemexhaustcondition}.
    \end{enumerate}
\end{proof}

\subsubsection{Odd weights}

The Fay-shuffle space $\mathsf{K}_{3}$ consists of elements of even degrees.
Additional input is needed to obtain information on the space of eMZVs of odd weight.
We quote the following result.
\begin{thm} \cite[Theorem~4.7.1]{Mat16}\label{thmoddweightlengththree}
    One has $\dim L_{3,d}/L_{2,d}=\lfloor(d+1)/6\rfloor$ when $d\geq 1$ is odd.
Furthermore, one has  
\begin{equation}\label{eqnoddweightlengththree}
\sum_{\substack{d\ge1\\d\ \mathrm{odd}}}(\dim _{\mathbb{Q}} L_{3,d}/L_{2,d})q^d
=\sum_{j\ge1}\frac{q^{6j-1}}{1-q^2}
=\frac{q^5}{(1-q^2)(1-q^6)} .
\end{equation}
\end{thm}

\subsubsection{Proof of Corollary \ref{corintro:hilbert}}
We now give the proof of Corollary~\ref{corintro:hilbert}, 
based on the results in Theorem \ref{thmlengththreeexactdimresult} and Theorem \ref{thmoddweightlengththree}. Its statement is recalled below for reference.
\begin{cor}
\label{corintro:hilbertrecalled} One has 
\[
 \sum_{d\geq0}\dim_{\mathbb Q}(L_{3,d}/L_{2,d})q^d
 =
 \frac{2q^2+q^4}{(1-q^2)(1-q^4)(1-q^6)}
 +\frac{q^5}{(1-q^2)(1-q^6)}\,.
\]
\end{cor}
\begin{proof}
 This follows by adding the even weight series \eqref{app:tripleinput} and the odd one
 \eqref{eqnoddweightlengththree}.
\end{proof}

\section{Relations among eMZVs of length at most three}
\label{sec:relations}

The results established in Section \ref{secdimensions} give relations among eMZVs of length two and three, modulo short length terms.
Based on these results, we next describe linear relations among eMZVs of length at most three, without modulo short length terms. We shall show that all of them arise from the shuffle, reflection and Fay relations.

\begin{dfn}
    \label{dfnspaceofformalsymbols}
    For each tuple $\mathbf i=(i_1,\ldots,i_r)$ of nonnegative integers, with length 
$r$ and weight $|\mathbf i|=i_1+\cdots+i_r$,  denote  $I(\mathbf i)=Z_{(i_1,\ldots,i_r)}$ and assign a formal symbol  $\mathsf I(\mathbf i)$, with the convention $I(\emptyset)=\mathsf I(\emptyset)=1$.

Let $\mathsf P$ be the commutative polynomial algebra over
$\mathbb Q$ generated by the symbols $\mathsf I(\mathbf i)$
and the additional symbols $\mathsf A(k)$ for $k\ge2$,
where $\mathsf A(k)$ has both length and weight $k$.
We extend length and weight additively to monomials.

For $N\ge0$, similar to Definition \ref{dfnCoNLNonE}, put $\mathsf{Co}_0=\mathbb{Q}$ and 
\begin{equation}
  \mathsf{Co}_N
  =\operatorname{span}_{\mathbb Q}
    \{\mathsf I(\mathbf i)\mid \ell(\mathbf i)=N\},
  \qquad
  \mathsf L_N=\sum_{\ell=0}^N\mathsf{Co}_\ell\,.
\end{equation} 
\end{dfn}

\begin{dfn}\label{dfnevmap}
Define the $\mathbb Q$-algebra homomorphism
\begin{equation}
 \operatorname{ev}\colon\mathsf{P}\longrightarrow \mathcal{O}(\mathbb{H})\,,
 \qquad \mathsf{A}(k)\longmapsto A(k)\,,\quad
 \mathsf I(\mathbf i)\longmapsto I(\mathbf i)\,,
\end{equation} 
where the constants $A(k)$ for $k\geq 2$ are determined by
\eqref{eqnPhiYgapvsPhiY} via
\begin{equation}
 \frac{e^{-\gamma u}}{\Gamma(1+u)}
 =\sum_{k\geq 0}A(k)u^{k}\,.
\end{equation}
By definition, we have
\begin{equation} 
 \operatorname{ev}(\mathsf{Co}_N)=\mathrm{Co}_N\,,
 \qquad
 \operatorname{ev}(\mathsf L_N)=L_N\,.
\end{equation} 

Let $\mathsf{J}\subseteq\mathsf{P}$ be the ideal generated by the following polynomials in the formal symbols
$\mathsf I(\mathbf i)$ and $\mathsf A(k)$.

\begin{itemize}
\item The normalization relations
\begin{equation}
 \mathsf I(0)-1\,,\qquad
 4\mathsf A(2)-\mathsf I(2)\,.
\end{equation} 
Here the second relation follows from
$A(2)=-\zeta(2)/2$ and $I(2)=-2\zeta(2)$.

\item The polynomials corresponding to the shuffle relations,
that is, those of the form
\begin{equation}
  \mathsf I(\mathbf a)\mathsf I(\mathbf b)
  -\sum_{\sigma\in\operatorname{sh}(r,s)}
     \mathsf I(\mathbf i_\sigma)\,,
\end{equation}
where $\mathbf a,\mathbf b$ are tuples of positive lengths $r,s$,
respectively, and $\mathbf i_\sigma$ is the interleaving of
$\mathbf a$ and $\mathbf b$ determined by $\sigma$.

\item The polynomials corresponding to the reflection relations,
that is, those of the form
\begin{equation}\label{rel:reflection}
  \mathsf I(i_1,\ldots,i_r)
  -(-1)^{i_1+\cdots+i_r}\mathsf I(i_r,\ldots,i_1)\,,
  \qquad r\geq 1\,.
\end{equation}

\item The polynomials corresponding to the corrected Fay relations
in \eqref{eqncorrectedFayrelation}.
For $N\geq 1$, put
\begin{equation}
 \mathsf Z_N(t_1,\ldots,t_N)
 =\sum_{\mathrm m\in\mathbb N^N}
   \mathsf I(\mathrm m)t^{\mathrm m}\,,
 \qquad h_N=t_1\cdots t_N\,,
\end{equation}
with the conventions
\[
 \mathsf Z_0=1\,,\qquad
 \mathsf A(0)=1\,,\qquad
 \mathsf A(1)=0\,.
\]
For each tuple $\mathrm m$ of length $N$, the corresponding
generator is
\begin{equation}\label{eqnFayoperatorsintermsofformalsymbols}
\begin{aligned}
 [t^{\mathrm m}]\,h_N\widetilde{\mathfrak s}_{N+1}
 \Biggl(
 \frac{\mathsf Z_N(t_1,\ldots,t_N)}{t_{1}\cdots t_{N}}+\sum_{\substack{p,q\geq 0\\2\leq p+q\leq N}}
 (-1)^q\mathsf A(p)\mathsf A(q)
 \frac{\mathsf Z_{N-p-q}(t_{p+1},\ldots,t_{N-q})}
      {t_{p+1}\cdots t_{N-q}}
 \Biggr)\,.
\end{aligned}
\end{equation}
When $p+q=N$, the empty product in the denominator is
understood to be $1$.
\end{itemize}
\end{dfn}

The rest of this section is devoted to proving Theorem~\ref{intro:thmallrelations}, whose statement is recalled below for reference. 
\begin{thm}\label{rel:ideal-completeness}
The rational linear relations among $A$-elliptic multiple zeta
values of length three satisfy 
\[
 \ker\mathrm{ev} \cap \mathsf{L}_{3}= \mathsf{J}\cap \mathsf{L}_{3}\,.
\]
\end{thm}

By the construction of $\mathsf{J}$, we see that $\mathsf{J}$ is contained in the ideal $ \ker\operatorname{ev}\subseteq \mathsf{P}$.
Thus only the $ \ker\mathrm{ev} \cap \mathsf{L}_{3}\subseteq  \mathsf{J}\cap \mathsf{L}_{3}$ is nontrivial.
The rest of this section is devoted to proving this result.
We shall establish the proof in a few steps.

\subsection{Separation of weights}\label{sec:relations-weights}

We first show that any relation in $L_{3}$ respects the weight.

\begin{lem}\label{rel:weights}
Suppose a finite sum\footnote{Note that one can not assume without proof that the weight gives a grading on the space of eMZVs.} $f=\sum_{d}f_{d}\in L_{3}$, with $f_{d}\in L_{3,d}$,
satisfies 
\[
\sum_{d} f_{d}=0\,.
\]
Then  $f_d=0$ for each $d$.
\end{lem}
\begin{proof}
Put $\kappa=2\pi i$. 
Recall from \eqref{eqnkappanormalizedZ3} that 
\begin{equation}
\kappa^{-d}Z_{3,d}(\tau)=
\kappa^{-d}Z^{[3]}_{\infty,d}
+\sum_{k}  \kappa^{-k}J_{k}(\tau)\cdot \kappa^{k-d} C_{k,d}
+\sum_{k,\ell}  \kappa^{-k-\ell}J_{(k,\ell)}(\tau)\cdot \kappa^{k+\ell-d} C_{(k,\ell),d}
\,.
\end{equation} 
Since $I(0)=1$, the shuffle product expresses every eMZV of
length less than three as a rational linear combination of
eMZVs of length three and the same weight. By \eqref{eqnkappanormalizedcoefficientsinZ3},
this gives
\begin{equation}\label{rel:weight-expansion}
  \kappa^{-d}f_d\in\operatorname{span}_{\Q}
  \bigl\{1,\ \kappa^{-k}J_k,\ \kappa^{-k-\ell}J_{(k,\ell)}
       \mid k,\ell\in2\mathbb Z_{\ge0}\bigr\}.
\end{equation}
These functions are linearly independent over $\mathbb C$
by~\cite[Corollary~2.9]{LMS21}. Fix one of these functions and let $a_d\in\Q$ be its coefficient
in $\kappa^{-d}f_d$. Comparing its coefficients in the identity
$\sum_d f_d=0$ gives $\sum_d a_d\kappa^d=0$.
Since the sum is finite, the exponents $d$ are distinct, and
$\kappa$ is transcendental over $\Q$, every $a_d$ is zero.
Applying this argument to each function in
\eqref{rel:weight-expansion} gives $f_d=0$ for every $d$.
\end{proof}

Note that the proof of Lemma \ref{rel:weights} above uses the 
expansion for $\kappa^{-d}Z_{3,d}(\tau)$, and thus does not generalize directly to sums that involve products of eMZVs. 
Thanks to this separation property, to study linear relations among eMZVs it suffices to treat relations within a fixed weight.

\subsection{Even weights}\label{sec:relations-even}

The weight zero case is exceptional. We first discuss this case.
\begin{lem}
    \label{eqnweightzerolength3} 
One has \[
 \ker\mathrm{ev} \cap \mathsf{L}_{3,0}= \mathsf{J}\cap \mathsf{L}_{3,0}\,.
\]
\end{lem}
\begin{proof}
    A weight zero tuple $\mathbf{i}$
is of the form $\mathbf{i}=(0,0,\cdots, 0)$.
By shuffle and the normalization
$\mathsf I(0)\equiv1 \mod \mathsf{J}$, one has 
\[
  r!\cdot \mathsf I(\underbrace{0,\ldots,0}_{r})
  \equiv \mathsf I(0)^r\equiv1\mod \mathsf{J}\,,
  \qquad~1\le r\le3.
\]
Thus every $R\in \mathsf{L}_{3,0}$ is congruent to a rational
constant $c$ modulo $\mathsf{J}$. If $\operatorname{ev}(R)=0$, then $c=0$ and $R\in \mathsf{J}$ as desired.
\end{proof}

We next consider positive even weights.
We first establish some preparatory results.

\begin{lem}\label{rel:even-products}
Let the notation be as above.
\begin{enumerate}[(i).]
\item One has $\mathsf{I}(d)\equiv 0\mod\mathsf{J}$, if $d$ is odd.
    \item 
One has $2\mathsf I(i,j)\equiv\mathsf I(i)\mathsf I(j)\mod \mathsf{J}$, if $i+j$ is even.
\item 
There are nonzero rational numbers $b_n$, with $b_0=b_1=1$, such that
\begin{equation}\label{rel:one-products}
 \mathsf I(2r)\mathsf I(2s)
 \equiv\frac{b_rb_s}{b_{r+s}}\,\mathsf I(2r+2s) \mod \mathsf{J}\,,
 \qquad r,s\ge0\,.
\end{equation}
%In particular, every linear combination of symbols of weight $d$ and length at most two is congruent to a rational multiple of $\mathsf I(d)$.
%\item Suppose a rational polynomial $\sum_{i,j}a_{i,j}\mathsf{I}(2i)\mathsf{I}(2j)$ is mapped to zero under $\mathrm{ev}$, then it belongs to $\mathsf{J}$.
\end{enumerate}
\end{lem}

\begin{proof}
\begin{enumerate}[(i).]
\item  This follows from the reflection relation. 
    \item 
This follows from the reasoning using the shuffle and reflection relations, as in \eqref{eqnlengthtwoIA}.
Reflection gives 
$\mathsf I(j,i)\equiv\mathsf I(i,j)$ for $i+j$ even.
The shuffle product now gives
the assertion about $\mathsf I(i,j)$. 
\item 
In $(\mathsf{P}/\mathsf{J})(x)$, put
\[
 P(x)=x^{-1}+\sum_{n\ge1}\mathsf I(2n)x^{2n-1}\,,
\]
where we have used the same symbols to denote the residue classes. The even-weight
part of the length two generating series is then $P(x)P(y)/2$. Substituting
it into the length two Fay identity in \eqref{eqnFayoperatorsintermsofformalsymbols}
and using $P(-x)=-P(x)$ gives (see \cite[eqs.~(2.37)--(2.40)]{Mat17})
\[
 P(x)P(y)-(P(x)+P(y))P(x+y)=-3\mathsf I(2).
\]
Expand this relation at $y=0$. Since $P(y)=y^{-1}+O(y)$ and
$P(x+y)=P(x)+yP'(x)+O(y^2)$, collecting the constant term gives
$P'(x)+P(x)^2=3\mathsf I(2)$. 
For $n\ge2$, the coefficient of
$x^{2n-2}$ is therefore
\[
 (2n+1)\mathsf I(2n)
 =-\sum_{j=1}^{n-1}\mathsf I(2j)\mathsf I(2n-2j)\,.
\]

Induction gives $\mathsf I(2n)=b_n\mathsf I(2)^n$ in the quotient, for $n\geq 1$.
Under the evaluation map $\mathrm{ev}$, one has  $\mathrm{ev}(\mathsf I(2n))=I(2n)=-2\zeta(2n)\ne0$, thus 
$b_n\ne0$.
Together with $\mathsf I(0)\equiv1$, this proves
\eqref{rel:one-products}. 
\end{enumerate}
\end{proof}

\begin{prop}\label{rel:even-completeness}
Let $d\ge2$ be even. Then every rational linear relation among
$A$-elliptic multiple zeta values of weight $d$ and length at most
$3$ belongs to $\mathsf{J}$, that is,
\[
 \ker\mathrm{ev} \cap \mathsf{L}_{3,d}= \mathsf{J}\cap \mathsf{L}_{3,d}\,.
\]
\end{prop}
\begin{proof}
Write a formal relation as $R+S$, with
$R\in\mathsf{Co}_{3,d}$ and $S\in\mathsf L_{2,d}$.
Suppose that $\operatorname{ev}(R+S)=0$. Then
\begin{equation}
 \operatorname{ev}(R)=-\operatorname{ev}(S)\in L_{2,d}.
\end{equation}
By Lemma~\ref{lemexplicitquotientforlinearizationsN=23}(ii),
the map $\pi_{3,d}$ is the quotient map
$L_{3,d}\to L_{3,d}/L_{2,d}$.
Identifying each formal symbol $\mathsf I(a,b,c)$ with the
coefficient functional $f\mapsto[t_1^at_2^bt_3^c]f$,
we obtain
\begin{equation}\label{eqnphiisoinkerevdeven}
 \phi(R)=\pi_{3,d}(\operatorname{ev}(R))=0\,.
\end{equation}
By Theorem~\ref{thmlengththreeexactdimresult} (ii), we have
\begin{equation}\label{eqnevRinkerdeven}
 R\in\ker\phi=\operatorname{ann}(\mathsf K_{3,d}),
\end{equation}
where we write $\phi$ for its restriction to weight $d$.
Since $d$ is even, reflection in length three follows from
linearized shuffle. Thus $\mathsf K_{3,d}$ is the common kernel
of the linearized shuffle and Fay operators, and its annihilator
is spanned by these operators. Consequently, there exist
linearized shuffle operators $s_\alpha$ and linearized Fay
operators $f_\beta$ such that
\begin{equation}\label{eqnRindeven}
 R=\sum_\alpha \lambda_\alpha s_\alpha
    +\sum_\beta \mu_\beta f_\beta\,,
  \qquad \lambda_\alpha,\mu_\beta\in\Q.
\end{equation}

We now reduce each summand in \eqref{eqnRindeven} modulo
$\mathsf J$ to a rational multiple of $\mathsf I(d)$.
A linearized shuffle operator $s_{\alpha}$ takes the form
\[
 s_\alpha= \mathsf I(a,b,c)+\mathsf I(b,a,c)+\mathsf I(b,c,a)\,,\quad \qquad a+b+c=d\,.
\]
By the full shuffle relation, one has:
\[
 s_\alpha
  \equiv \mathsf I(a)\mathsf I(b,c)\mod \mathsf{J}\,.  
\]
By Lemma \ref{rel:even-products} (i), the right hand side vanishes modulo $\mathsf J$ if $a$ is odd.
If $a$ is even, then $b+c$ is also even.
Lemma~\ref{rel:even-products} (ii), (iii) reduces
$\mathsf I(b,c)$ to a rational multiple of $\mathsf I(b+c)$, and consequently 
$\mathsf I(a) \mathsf I(b,c)$ to a rational multiple of $\mathsf I(d)$.

Each linearized Fay operator $f_\beta$ is congruent modulo
$\mathsf J$ to the corresponding coefficient of the correction
term in \eqref{eqnFayoperatorsintermsofformalsymbols}.
At length three, this correction term is
\begin{equation}
 h_3\widetilde{\mathfrak s}_4\left(
 -\mathsf A(3)+\mathsf A(3)
 -\mathsf A(2)\frac{\mathsf Z_1(t_3)}{t_3}
 -\mathsf A(2)\frac{\mathsf Z_1(t_1)}{t_1}
 \right).
\end{equation}
The two terms involving $\mathsf A(3)$ cancel.
Thus each coefficient of weight $d$ is a rational multiple of
$\mathsf A(2)\mathsf I(d-2)$.
Since $4\mathsf A(2)\equiv\mathsf I(2)\pmod{\mathsf J}$,
Lemma~\ref{rel:even-products}(iii) shows that each $f_\beta$
is congruent modulo $\mathsf J$ to a rational multiple of
$\mathsf I(d)$.

Applying this procedure to each summand in \eqref{eqnRindeven},
we see that $R$ is congruent modulo $\mathsf J$ to a rational
multiple of $\mathsf I(d)$.
By Lemma~\ref{rel:even-products}(i)--(iii), the same holds for $S$.
We have thus proved that
\[
 R+S\equiv a_d\mathsf I(d)\pmod{\mathsf J}
\]
for some $a_d\in\mathbb Q$.
Since $\mathsf J\subseteq\ker\mathrm{ev}$, it follows that
$\mathrm{ev}(R+S)=a_d I(d)=0$.
As $I(d)=-2\zeta(d)\ne0$, we have $a_d=0$ and thus
$R+S\in\mathsf J$.

This proves $\ker\mathrm{ev}\cap\mathsf L_{3,d}
\subseteq\mathsf J\cap\mathsf L_{3,d}$.
The reverse inclusion follows from
$\mathsf J\subseteq\ker\mathrm{ev}$.
\end{proof}

%%%%%%%%%%
%%%%%%%%%

\subsection{Odd weights}
\label{sec:relations-odd}

We next consider relations in odd weights.

\begin{lem}\label{rel:odd-reduction}
Let the notation be as above.
\begin{enumerate}[(i).]
    \item 
For nonnegative $i,j,k$ with $i+j+k$ odd, one has 
\begin{equation}\label{rel:odd-triple}
  2\mathsf I(i,j,k)\equiv
  \mathsf I(i)\mathsf I(j,k)-\mathsf I(k)\mathsf I(j,i)\,.
\end{equation}
\item 
For fixed $i,j$ with $i+j$ odd and $j\ne1$, set 
\[
  c_{ab}=[x^iy^j]\,
   xy\bigl( (-x)^{a-1}(x+y)^{b-1}
           +y^{a-1}(-x-y)^{b-1}\bigr)\,,\quad 
a,b\ge0,\ a+b=i+j\,.
\]
Then one has 
\begin{equation}\label{rel:odd-double}
  \mathsf I(i,j)\equiv
  \mathsf I(i)\mathsf I(0,j)-\mathsf I(j)\mathsf I(0,i)
      +\sum_{a+b=i+j}c_{ab}\mathsf I(b)\mathsf I(0,a)\,.
\end{equation}
\end{enumerate}
\end{lem}

\begin{proof}
\begin{enumerate}[(i).]
    \item 
The shuffle expansions of $\mathsf I(i)\mathsf I(j,k)$ and
$\mathsf I(k)\mathsf I(j,i)$ have two terms in common. Their
difference is congruent to $\mathsf I(i,j,k)-\mathsf I(k,j,i)$,
which gives \eqref{rel:odd-triple} by reflection.
\item

Applying Proposition \ref{propPhiYgapvsPhiY} to $N=2,3$ (where the correction terms in odd weight are both zero by \eqref{eqnFaycorrectiontermN=3}), 
the coefficients at $(i,j)$ and $(i,0,j)$ give, respectively,
\begin{equation}\label{rel:odd-two-fay}
\begin{aligned}
  \mathsf I(i,j)&\equiv-\sum_{a+b=i+j}c_{ab}\mathsf I(a,b),\\
  \mathsf I(i,0,j)&\equiv-\sum_{a+b=i+j}c_{ab}\mathsf I(0,a,b)\,.
\end{aligned}
\end{equation}
 
This gives 
\[
\mathsf I(i,j)-2  \mathsf I(i,0,j)\equiv \sum_{a+b=i+j}c_{ab}(2\mathsf I(0,a,b)-\mathsf I(a,b))\,.
\]
By \eqref{rel:odd-triple} in (i), one has 
$ 2\mathsf I(0,a,b)-\mathsf I(a,b)
  \equiv- \mathsf I(b)\mathsf I(a,0)$.
Either $b$
is odd and $\mathsf I(b)\equiv0$, or $a$ is odd and
$\mathsf I(a,0)\equiv-\mathsf I(0,a)$.
This then leads to $2\mathsf I(0,a,b)-\mathsf I(a,b)\equiv  -\mathsf I(b)\mathsf I(a,0)\equiv \mathsf I(b)\mathsf I(0,a)$, and thus 
\[
\mathsf I(i,j)-2  \mathsf I(i,0,j)\equiv \sum_{a+b=i+j}c_{ab} \mathsf I(b)\mathsf I(0,a)\,.
\]
Applying
\eqref{rel:odd-triple} in (i) to the left hand side then yields the desired relation.
\end{enumerate}
\end{proof}

\begin{prop}\label{rel:odd-completeness}
Suppose $d\ge1$ is odd.
\begin{enumerate}[(i).]
    \item 
Modulo $\mathsf{J}$, every $R\in \mathsf{L}_{3,d}$ is congruent 
to a unique rational linear combination of the products
\begin{equation}\label{rel:odd-normal}
  \mathsf I(2r)\mathsf I(0,d-2r)\,,
  \qquad 0\le 2r<d\,.
\end{equation}
\item One has
$\ker\mathrm{ev}\cap \mathsf{L}_{3,d}=\mathsf{J}\cap \mathsf{L}_{3,d}$.
\end{enumerate}
\end{prop}

\begin{proof}
\begin{enumerate}[(i).]
    \item 
Recall from Lemma \ref{rel:even-products} (i) that $\mathsf I(d)\equiv 0$ by reflection.
The relation \eqref{rel:odd-double} in Lemma \ref{rel:odd-reduction} then reduces every odd-weight $ \mathsf I(i,j),j\neq 1$
to a linear combination of products of the form
\eqref{rel:odd-normal}.
For the term $\mathsf I(i,1)$ with $i$ even, one has 
$\mathsf I(i,1)\equiv-\mathsf I(1,i)$, so the same reduction applies.

Apply the reduction to \eqref{rel:odd-triple}, we see that each $\mathsf I(i,j,k)$ is a linear combination of the form $I(a)I(b)I(0,c)$, with $a,b$ even and $c$ odd.
Applying Lemma \ref{rel:even-products} (i), we finally reduce it to a linear combination of terms of the form in \eqref{rel:odd-normal}.
\item 
For any $R\in \mathsf{L}_{3,d}$,  by (i) one can reduce it to a linear combination 
\[
R\equiv \sum_{r}a_{r}\,\mathsf I(2r)\mathsf I(0,d-2r)\,,\quad a_{r}\in \mathbb{Q}\,.
\]
Suppose now $\mathrm{ev}(R)=0$, then
\[
\sum_{r}a_{r}\,\mathrm{ev}(\mathsf I(2r)\mathsf I(0,d-2r))=\sum_{r}\,a_{r}I(2r)I(0,d-2r)=0\,.
\]
By \cite[Theorem~4.7.1, eq.~(4.73)]{Mat16},
the functions $I(2r)I(0,d-2r)$ for $0\le2r<d$
are linearly independent over $\Q$.
This tells that $a_{r}=0$ for any $r$, and thus $R\in \mathsf{J}$.
This proves $ \ker\mathrm{ev} \cap \mathsf{L}_{3,d}\subseteq  \mathsf{J}\cap \mathsf{L}_{3,d}$. Combining the trivial reverse inclusion, we have thus proved the claim.
\end{enumerate}
\end{proof}

\begin{proof}[Proof of Theorem~\ref{rel:ideal-completeness}]
Write $R\in \mathsf{L}_{3}$ as $R=\sum_{d}R_{d}$.
If $\operatorname{ev}(R)=0$, then
$\operatorname{ev}(R_d)=0$ for each $d$ by Lemma~\ref{rel:weights}.
By Lemma  \ref{eqnweightzerolength3}, Propositions~\ref{rel:even-completeness}, and
Propositions~\ref{rel:odd-completeness}, one has $R_d\in \mathsf{J}_{d}$ for any $d$.
This proves that  $R\in \mathsf{J}$, and thus $ \ker\mathrm{ev} \cap \mathsf{L}_{3}\subseteq  \mathsf{J}\cap \mathsf{L}_{3}$. Combining the trivial reverse inclusion, we have thus proved the claim.
\end{proof}

\begin{ex}\label{sec:relations-example}
In this example we consider a relation in weights two and five.
For $\alpha,\beta\in\Q$, consider the formal expression
\begin{eqnarray}\label{rel:mixed-example}
 R_{\alpha,\beta}&=&
 -\mathsf I(0,2,0)+\mathsf I(1,0,1)+2\mathsf I(0,1,1)
 -2\mathsf I(0,0,2)+\alpha\mathsf I(2)\nonumber\\
 &&+\mathsf I(4,1)+\mathsf I(5,0)
     +2\mathsf I(3,0,2)+\beta\mathsf I(1,0,4)\,.
\end{eqnarray}
The two lines have weights two and five, respectively. We determine when
$\operatorname{ev}(R_{\alpha,\beta})=0$.

Computing $\mathsf{I}(1,0,1)$ via \eqref{rel:odd-two-fay}, we obtain 
\[
\mathsf I(1,0,1) -\mathsf I(0,2,0)+2\mathsf I(0,1,1)-2\mathsf I(0,0,2)
 \equiv -\tfrac12\mathsf I(2)\mod \mathsf{J}\,.
\]
From \eqref{rel:odd-double}, one also has 
$
 \mathsf I(4,1)\equiv\mathsf I(4)\mathsf I(0,1)
 +\mathsf I(0,5)+\mathsf I(2)\mathsf I(0,3)
                 \mod \mathsf{J}$.
Using \eqref{rel:odd-triple}, we have 
$
2\mathsf I(3,0,2)\equiv
-\mathsf I(2)\mathsf I(0,3)\,, 2\mathsf I(1,0,4)\equiv -\mathsf I(4)\mathsf I(0,1)\mod \mathsf{J}.$
Combining all these relations, we have 
\[
 R_{\alpha,\beta}\equiv
 (\alpha-\tfrac12)\mathsf I(2)
 +(\tfrac{\beta}{2}-1)\mathsf I(4)\mathsf I(1,0)\mod \mathsf{J}\,.
\]
By Lemma~\ref{rel:weights}, the two lines of \eqref{rel:mixed-example}
must evaluate to zero separately. Since $I(2)\ne0$ and the products
in \eqref{rel:odd-normal} have linearly independent evaluations, the
unique solution is $(\alpha,\beta)=({1\over 2},2)$.

This computation also determines a nonzero class in $L_{3,5}/L_{2,5}$.
The doubles $I(5,0)$ and $I(4,1)$ span $L_2$
\cite[Theorem~3.7(i) and eq.~(3.51)]{Mat17}. In their expressions
in the independent products \eqref{rel:odd-normal}, the coefficients
of $I(2)I(3,0)$ and $I(4)I(1,0)$ are equal. For
$2I(3,0,2)=I(2)I(3,0)$ these coefficients are $1$ and $0$.
Therefore $I(3,0,2)\notin L_{2,5}$.
\end{ex}

\begin{appendices}

\section{A rank calculation in characteristic two}
\label{app:finite}
We verify the ranks \eqref{eqndomainclassesforrankchecksn=3}, \eqref{eqnrankchecksn=3} used in Step 3 of the proof of Lemma~\ref{app:uniform}. For $0\le m\le12$, the columns are the classes
\[
M_e(u^kv^{m-k}) \bmod I,\qquad 0\le k\le m,\quad e=0,1,
\]
in $\mathbb{F}_2[t_{1},t_{2},t_{3}]/I$, $I=(R_4,R_6,R_7)\mathbb{F}_2[t_{1},t_{2},t_{3}]$.

Recall from Step 2 of the proof of Lemma~\ref{app:uniform} that the residue classes of $t_{1}^i t_{2}^j t_{3}^{\ell}$ with $0\le i<8$, $0\le j<12$ and $0\le \ell <14$ in \eqref{eqntargetbasisforrankchecksn=3} form an $\mathbb F_2$-basis of $\mathbb{F}_2[t_{1},t_{2},t_{3}]/I$.

To express each class in the above basis, we use the following identities in $\mathbb{F}_2[t_{1},t_{2},t_{3}]/I$.
\[
t_{3}^{14}=0,\qquad
t_{2}^{12}=\sum_{h=1}^{6}t_{2}^{12-2h}t_{3}^{2h},\qquad
t_{1}^8=\mathfrak{q}_{2}^2t_{1}^4+\mathfrak{q}_{6}t_{1}^2+\mathfrak{q}_{2}^4\,.
\]
We apply the argument in Step~2 of the proof of Lemma~\ref{app:uniform}
to the basis $(T_0,T_1,T_2)=(t_1,t_2,t_3)$ and write
$U(t_2,t_3)=t_2^2+t_2t_3+t_3^2$ and
$V(t_2,t_3)=t_2^2t_3^2(t_2+t_3)^2$.
Since $\Delta(t_{3}^2)=0$ in the polynomial ring $\mathbb{F}_2[t_{1},t_{2},t_{3}]$, cancellation of $t_{3}^2$ in \eqref{eqnDeltaXdfn} gives $t_{3}^{14}+R_4t_{3}^6+R_6t_{3}^2+R_7=0$. Reducing modulo $I$ gives $t_{3}^{14}=0$. For the other two, using \eqref{eqnDeltaplusX} and \eqref{eqnRinvariantfunctionintarget} we have 
\[
 R_4=U^4(t_{2},t_{3})+\Delta_{+}(t_{1}^2)\,,\qquad
R_6+U^2(t_{2},t_{3}) R_4=V^{2}(t_{2},t_{3}) +U^{6}(t_{2},t_{3})=\sum_{\ell=0}^6 t_{2}^{12-2\ell}t_{3}^{2\ell}.
\]
Reducing modulo $I$ gives the stated formulas for $t_{1}^8$ and $t_{2}^{12}$. Each substitution either removes a monomial or decreases its exponent tuple in lexicographic order. The reduction therefore terminates, and the basis property gives a unique expression of each class in the above basis.

The following Python code computes the columns from \eqref{app:three}. A polynomial over $\mathbb F_2$ is represented by its support, so addition is symmetric difference. The function \texttt{letter(p,n)} uses \eqref{app:oneletterrecurrence} to compute the exponents of $t_1$ in $\Phi_2^{-1}(\varepsilon_p X_n)$ modulo two. The total degree $p+n-1$ determines the exponent of $t_2$ in each term.

In \texttt{column(m,k,f)}, the argument \texttt{f} is $e\in\{0,1\}$. The Leibniz rule gives $B^{(e)}_{k,m-k,0}$ modulo two. The code adds its image under $(t_1,t_2,t_3)\mapsto(t_2,t_3,t_1+t_2+t_3)$ and reduces the result modulo $I$. Finally, \texttt{rank(m)} performs Gaussian elimination over $\mathbb F_2$. For example, when $m=0$, both columns equal the nonzero class of $(t_1+t_3)(t_2+t_3)$, so the rank is one.

\begingroup\footnotesize
\begin{verbatim}
from functools import cache, reduce
from operator import xor

def add(parts):
    return reduce(xor, parts, frozenset())

@cache
def letter(p,n):
    if n == 0:
        return frozenset(range(p))
    prev = letter(p,n-1)
    return prev ^ {i+1 for i in prev} ^ {p} ^ {n-1}

@cache
def trinomial(n):                    # support of (t1+t2+t3)^n
    if n == 0:
        return frozenset({(0,0,0)})
    prev = trinomial(n-1)
    return (frozenset((i+1,j,k) for i,j,k in prev)
            ^ {(i,j+1,k) for i,j,k in prev}
            ^ {(i,j,k+1) for i,j,k in prev})

a8 = [(4,4,0),(4,2,2),(4,0,4),(2,4,2),(2,2,4),
      (0,8,0),(0,4,4),(0,0,8)]

@cache
def normal(i,j,k):
    if k >= 14:
        return frozenset()
    if i >= 8:
        return add(normal(i-8+u,j+v,k+w) for u,v,w in a8)
    if j >= 12:
        return add(normal(i,j-2*h,k+2*h) for h in range(1,7))
    return frozenset({(i,j,k)})

def column(m,k,f):
    p, h = 2*k+2*(1-f), 2*(m-k)+1+2*f

    # Exponents of t1 in (t1*t2)^f (t1+t2) q2(t1,t2)^(m-k).
    indices = {f,f+1}
    for _ in range(m-k):
        indices = (indices ^ {i+1 for i in indices}
                   ^ {i+2 for i in indices})

    # Apply the derivation at each of the two positions.
    F = set()
    for i in indices:
        j = h-i
        F ^= {(r,p+i-1-r,j) for r in letter(p,i)}
        F ^= {(i,r,p+j-1-r) for r in letter(p,j)}

    # Add the image under (t1,t2,t3) -> (t2,t3,t1+t2+t3).
    G = F.copy()
    for i,j,n in F:
        G ^= {(u,v+i,w+j) for u,v,w in trinomial(n)}
    return add(normal(*e) for e in G)

def rank(m):
    pivots = {}
    for k in range(m+1):
        for f in (0,1):
            v = column(m,k,f)
            while v and max(v) in pivots:
                v = v ^ pivots[max(v)]
            if v:
                pivots[max(v)] = v
    return len(pivots)

expected = [1,2,3,5,6,7,8,7,6,5,3,2,1]
assert [rank(m) for m in range(13)] == expected
\end{verbatim}
\endgroup
\end{appendices}

%\providecommand{\bysame}{\leavevmode\hbox to3em{\hrulefill}\thinspace} \providecommand{\MR}{\relax\ifhmode\unskip\space MR }
%\providecommand{\MRhref}[2]{%
%  \href{http://www.ams.org/mathscinet-getitem?mr=#1}{#2}
%}
%\providecommand{\href}[2]{#2}

\bigskip

\noindent{\small School of Mathematics and Physics, University of Science and Technology Beijing, Beijing 100083, P. R. China}

\noindent{\small Email: \tt caojin@ustb.edu.cn}
\medskip 

\noindent{\small Qiuzhen College, Tsinghua University, Beijing 100084, P. R. China}

\noindent{\small Email: \tt liyizhou21@mails.tsinghua.edu.cn}
\medskip 

\noindent{\small Yau Mathematical Sciences Center, Tsinghua University, Beijing 100084, P. R. China}

\noindent{\small Email: \tt jzhou2018@mail.tsinghua.edu.cn}


\begin{thebibliography}{CLZ26}



\bibitem[BMS16]{BMS16}
J.~Broedel, N.~Matthes and O.~Schlotterer,
\emph{Relations between elliptic multiple zeta values and a special
derivation algebra}, J. Phys. A \textbf{49} (2016), 155203.
\href{https://arxiv.org/abs/1507.02254}{arXiv:1507.02254}.

\bibitem[Bro17]{Bro17}
F.~Brown,
\emph{Zeta elements in depth 3 and the fundamental Lie algebra of the
infinitesimal Tate curve},
Forum Math. Sigma \textbf{5} (2017), e1.

\bibitem[BroMMV]{BroMMV}
F.~Brown, \emph{Multiple modular values and the relative completion
of the fundamental group of $\mathcal M_{1,1}$},
\href{https://arxiv.org/abs/1407.5167v4}{arXiv:1407.5167v4} (2017).

\bibitem[BL11]{BL11}
F.~Brown and A.~Levin,
\emph{Multiple elliptic polylogarithms},
\href{https://arxiv.org/abs/1110.6917}{arXiv:1110.6917} (2011).

\bibitem[CEE09]{CEE09}
D.~Calaque, B.~Enriquez and P.~Etingof,
\emph{Universal KZB equations: the elliptic case},
in \emph{Algebra, Arithmetic, and Geometry: In Honor of Yu.\ I.\
Manin}, Vol.~I, Progr. Math. \textbf{269} (2009), 165--266.

\bibitem[CLZ26]{CLZ26} J.~Cao, Y.~Li, and J.~Zhou, \emph{On the linearized Fay relations satisfied by elliptic multiple zeta values}, \href{https://arxiv.org/abs/2612.04760}{arXiv:2612.04760} (2026).

\bibitem[Enr14]{Enr14}
B.~Enriquez,
\emph{Elliptic associators},
Selecta Math. (N.S.) \textbf{20} (2014), 491--584.


\bibitem[Enr16]{Enr16}
B.~Enriquez,
\emph{Analogues elliptiques des nombres multiz\'etas},
Bull. Soc. Math. France \textbf{144} (2016), no.~3, 395--427.




\bibitem[IKZ06]{Ihara06}
K.~Ihara, M.~Kaneko and D.~Zagier,
\emph{Derivation and double shuffle relations for multiple zeta values},
Compos. Math. \textbf{142} (2006), no.~2, 307--338.

\bibitem[Kat25]{Kat25}
T.~Katayama, \emph{Regularization of elliptic multiple zeta values},
\href{https://arxiv.org/abs/2504.15621v2}{arXiv:2504.15621v2} (2025).

\bibitem[LMS21]{LMS21}
P.~Lochak, N.~Matthes, and L.~Schneps,
\emph{Elliptic multizetas and the elliptic double shuffle relations},
Int. Math. Res. Not. IMRN (2021), no.~1, 695--753.

\bibitem[Mat16]{Mat16}
N.~Matthes,
\emph{Elliptic multiple zeta values},
doctoral thesis, Universit\"at Hamburg, 2016.

\bibitem[Mat17]{Mat17}
N.~Matthes,
\emph{Elliptic double zeta values},
J. Number Theory \textbf{171} (2017), 227--251.

\bibitem[Mat20]{Mat20}
N.~Matthes,
\emph{Overview on elliptic multiple zeta values},
in \emph{Periods in Quantum Field Theory and Arithmetic},
Springer Proc. Math. Stat. \textbf{314} (2020), 105--132.

\bibitem[Pol09]{Pol09}
A.~Pollack,
\emph{Relations between derivations arising from modular forms},
Undergraduate thesis, Duke University (2009).

\bibitem[Tsu95]{Tsu95}
H.~Tsunogai,
\emph{On some derivations of Lie algebras related to Galois representations},
Publ. Res. Inst. Math. Sci. \textbf{31} (1995), no.~1, 113--134.
\end{thebibliography}
\end{document}